\documentclass[12pt]{amsart}
\usepackage[margin=45pt]{geometry}
\usepackage{amsmath,amssymb,amsthm,times,mathrsfs}
\usepackage{xcolor,needspace,microtype}
\usepackage{enumitem}
\usepackage[foot]{amsaddr}
\usepackage{hyperref}
\hypersetup{
  colorlinks=true,
  linkcolor=purple,
  citecolor=purple,
  urlcolor=blue,
  pdftitle={Superdiffusive invariance principles for the three-dimensional Manhattan walk and Matheron--de Marsily model},
  pdfauthor={Tuan-Minh Nguyen}
}
\usepackage{tikz}
\usetikzlibrary{arrows.meta,decorations.markings}

\definecolor{lime}{HTML}{A6CE39}
\DeclareRobustCommand{\orcidicon}{%
	\begin{tikzpicture}
	\draw[lime, fill=lime] (0,0) 
	circle [radius=0.16] 
	node[white] {{\fontfamily{cmss}\selectfont \tiny ID}};
	\draw[white, fill=white] (-0.0625,0.095) 
	circle [radius=0.007];
	\end{tikzpicture}
	\hspace{-2mm}
}
\foreach \x in {A, ..., Z}{%
	\expandafter\xdef\csname orcid\x\endcsname{\noexpand\href{https://orcid.org/\csname orcidauthor\x\endcsname}{\noexpand\orcidicon}}
}

\newtheorem{theorem}{Theorem}[section]
\newtheorem{proposition}[theorem]{Proposition}
\newtheorem{lemma}[theorem]{Lemma}

\makeatletter
\renewcommand{\paragraph}{\@startsection{paragraph}{4}{\z@}{\z@}{-\fontdimen2\font}{\normalfont\bfseries}}
\makeatother

\newcommand{\E}{\mathbb E}
\newcommand{\Pp}{\mathbb P}
\newcommand{\Z}{\mathbb Z}
\newcommand{\R}{\mathbb R}
\newcommand{\bfA}{\mathbf A}
\renewcommand{\a}{\mathbf a}
\newcommand{\s}{\mathbf s}
\renewcommand{\k}{\mathbf k}
\newcommand{\g}{\mathbf g}
\newcommand{\bmat}{\mathbf b}
\newcommand{\shom}{\bar{\mathbf s}}

\newcommand{\Lpoto}{L^2_{\mathrm{pot},0}}
\newcommand{\Lsolo}{L^2_{\mathrm{sol},0}}
\newcommand{\Acal}{\mathcal A}
\newcommand{\diag}{\operatorname{diag}}
\newcommand{\tr}{\operatorname{tr}}
\newcommand{\one}{\mathbf 1}
\newcommand{\eps}{\varepsilon}
\renewcommand{\MR}[1]{
  \href{https://mathscinet.ams.org/mathscinet-getitem?mr=#1}{MR#1}
}
\newcommand{\arXiv}[1]{
  \href{https://arxiv.org/abs/#1}{arXiv:#1}
}

\title[Superdiffusive limits of the 3d Manhattan walk and Matheron--de Marsily model]{Superdiffusive invariance principles for the 3D Manhattan walk and the Matheron--de Marsily model}
\author{Tuan-Minh Nguyen\orcidA{}}
\address{School of Mathematics, Monash University, 9 Rainforest Walk, Clayton 3800, Victoria, Australia}
\email{tuanminh.nguyen@monash.edu}

\begin{document}
\begin{abstract}
We study continuous-time nearest-neighbor random walks in randomly oriented environments on $\Z^3$. Let $e_1,e_2,e_3$ be the standard basis vectors of $\R^3$ and fix $d_{\rm fix}\in\{1,2,3\}$. For $1\le i\le d_{\rm fix}$, we assign to each lattice line parallel to $e_i$ the orientation $e_i$ or $-e_i$ with equal probability, independently of all other lines. The lines parallel to the remaining axes are unoriented. The walker jumps at rate one in the prescribed direction along each oriented line and at rate $1/2$ in each direction along each unoriented line.
The case $d_{\rm fix}=1$ corresponds to a lattice version of the model proposed by Matheron and de Marsily (1980) to describe anomalous transport in porous media. For $d_{\rm fix}=3$, the model is known as the random walk on the randomly oriented Manhattan lattice introduced by Redner (1989).
We prove a joint quenched invariance principle for the three components of the walk and identify the covariance matrix of the limiting Brownian motion. Along the oriented axes, the walk is superdiffusive with normalizations  $\sqrt{t\log t}$, $\sqrt{t(\log t)^{2/3}}$ and $\sqrt{t(\log t)^{1/2}}$ for $d_{\rm fix}=1,2,3$, respectively. Along the remaining axes, the walk is diffusive with normalization $\sqrt t$. As a consequence, we obtain the exact asymptotics of the annealed mean square displacement, thereby confirming the growth rates conjectured by Ledger, T\'oth and Valk\'o (2018) for $d_{\rm fix}=2$ and $3$.
\end{abstract}
\maketitle

\tableofcontents
\section{Introduction}

Matheron and de Marsily~\cite{MdM1980} asked whether transport in porous media is necessarily diffusive at large times. They showed that the dispersion of a solute can be superdiffusive in the direction of the flow even when its transverse motion is diffusive. In their model, the flow is parallel to the layers of a stratified medium, with a velocity that varies randomly from one layer to another. As a solute particle diffuses across the layers, it encounters the same velocity on each return to a given layer.

We study how the order of superdiffusion changes when the transverse motion is itself affected by a random velocity field. Consider first a continuous-time lattice version of the Matheron--de Marsily model on $\Z^3$~\cite{LTV}. We independently orient the lines parallel to the first axis, choosing either direction with equal probability. Along the first axis, the walker jumps at rate one in the prescribed direction. Its transverse motion is a planar simple random walk independent of the orientations. Thus the annealed covariance of the longitudinal drift at times $0$ and $t$ equals the probability that the transverse walk is at its starting point at time $t$. This probability is of order $t^{-1}$, accounting for the logarithmic factor in the $t\log t$ growth of the annealed mean square displacement~\cite{LTV}. Suppose now that we also orient the lines parallel to the second axis. Each jump along one of the first two axes changes the line that determines the drift along the other. The transverse motion is therefore no longer independent of the longitudinal drift field. When all three families of lines are oriented, we recover the randomly oriented Manhattan walk of Redner~\cite{Redner}. Ledger, T\'oth and Valk\'o~\cite{LTV} predicted that the annealed mean square displacement grows more slowly as the number of oriented directions increases, with growth rates $t(\log t)^{2/3}$ for two oriented directions and $t\sqrt{\log t}$ for three. We confirm both predictions and determine the leading constants. We also determine the fluctuations of the walk for almost every realization of the orientations. Rescaling by the square root of the corresponding growth rate along each oriented axis and by $\sqrt t$ along the remaining axes, we prove a joint quenched invariance principle and derive the exact asymptotics of the annealed mean square displacement.

\subsection{The model and the main result}

Let $e_1,e_2,e_3$ be the standard basis of $\R^3$ and fix $d_{\rm fix}\in\{1,2,3\}$. We call the first $d_{\rm fix}$ directions \textbf{oriented} and the remaining directions \textbf{free}. For $1\le i\le d_{\rm fix}$, we orient each lattice line parallel to $e_i$ in one of the two directions $\pm e_i$. We write $\omega(x,i)e_i$ for the orientation of the line $x+\Z e_i$, where $\omega(x,i)\in\{-1,1\}$. For $d_{\rm fix}<i\le3$, we leave the lines parallel to $e_i$ unoriented and set $\omega(x,i)=0$.

For a fixed environment $\omega$, let $P_\omega$ be the law of the continuous-time nearest-neighbor random walk $X=(X_1,X_2,X_3)$ on $\Z^3$ starting at the origin. The walk jumps at rate three. At each jump, the walker chooses one of the three axes uniformly. Along an oriented axis it follows the prescribed orientation of the line through its current position, while along a free axis it chooses either neighbor with equal probability.

For $i\in\{1,2,3\}$ and $\sigma\in\{-1,1\}$, the probability of moving to $x+\sigma e_i$ at a jump from $x$ is $(1+\sigma\omega(x,i))/6$. Let $\mathcal F_t^X$ be the sigma-field generated by $X(s)$ for $0\le s\le t$. On the event $\{X(t)=x\}$, we have
\begin{align}\label{qtrans}
P_\omega\big(X(t+h)=x+\sigma e_i\mid\mathcal F_t^X\big)
&=\frac{1+\sigma\omega(x,i)}{2}\,h+O(h^2)\quad\text{as } h\downarrow0.
\end{align}

We now choose the orientations of distinct lines independently, with both orientations equally likely. For $i\in\{1,2,3\}$, let $\mathcal U_i:=\{x\in\Z^3:x_i=0\}$. Since the line $x+\Z e_i$ meets $\mathcal U_i$ at $x-x_ie_i$, we have $\omega(x,i)=\omega(x-x_ie_i,i)$. We define the space of environments and the law of the orientations by
$$
\Omega=\prod_{i=1}^{d_{\rm fix}}\{-1,1\}^{\mathcal U_i},\quad
\Pp=\bigotimes_{i=1}^{d_{\rm fix}}\ \bigotimes_{x\in\mathcal U_i}\tfrac12(\delta_{-1}+\delta_1),
$$
where $\delta_a$ denotes the unit point mass at $a$. We equip $\Omega$ with the product $\sigma$-algebra and denote expectation under $\Pp$ by $\E$.

We write $E_\omega$ for expectation under the \textbf{quenched law} $P_\omega$ and define the \textbf{annealed law} $\mathbf P$ and expectation $\mathbf E$ by
\begin{align}\label{annlaw}
\mathbf P(d\omega,dX)&=\Pp(d\omega)P_\omega(dX),\quad
\mathbf E F=\int_\Omega E_\omega[F(\omega,X)]\,\Pp(d\omega)
\end{align}
for every nonnegative measurable function $F$ of $\omega$ and $X$.

Using~\eqref{qtrans}, we can write the \textbf{generator} of the walk on bounded functions $f:\Z^3\to\R$ as
\begin{align}\label{rates}
(\mathcal{L}_{\omega} f)(x)
&=\frac12\sum_{i=1}^3\sum_{\sigma\in\{-1,1\}}
(1+\sigma\omega(x,i))\big(f(x+\sigma e_i)-f(x)\big).
\end{align}
For $x\in\Z^3$, let $\tau_x$ be the translation defined by $(\tau_x\omega)(y,i)=\omega(x+y,i)$. Each $\tau_x$ preserves $\Pp$. We write $\phi=(\phi_1,\phi_2,\phi_3)$ for the \textbf{drift} at the origin, where $\phi_i(\omega)=\omega(0,i)$. The drift at $x\in \Z^3$ is then defined by $\phi(\tau_x\omega)$.

We denote by $D([0,\infty),\R^3)$ the space of right-continuous functions from $[0,\infty)$ to $\R^3$ with left limits at every $t>0$, equipped with the Skorokhod $J_1$ topology.

\begin{theorem}\label{main}
Let $(B(t))_{t\ge0}:=\big((B_1(t),B_2(t),B_3(t))\big)_{t\ge0}$ be standard Brownian motion in $\R^3$. For each $d_{\rm fix}\in\{1,2,3\}$ and $\Pp$-almost every $\omega$, the following convergences in distribution hold under $P_\omega$ as $T\to\infty$ in $D([0,\infty),\R^3)$. When $d_{\rm fix}=1$, we have
\begin{align}\label{limits}
&\left(
\frac{X_1(Tt)}{\sqrt{T\log T}},
\frac{X_2(Tt)}{\sqrt T},
\frac{X_3(Tt)}{\sqrt T}
\right)_{t\ge0}
\stackrel{d}{\longrightarrow}
\left(
\frac{B_1(t)}{\sqrt\pi},B_2(t),B_3(t)
\right)_{t\ge0}.
\notag\\
\intertext{When $d_{\rm fix}=2$, we have}
&\left(
\frac{X_1(Tt)}{\sqrt{T(\log T)^{2/3}}},
\frac{X_2(Tt)}{\sqrt{T(\log T)^{2/3}}},
\frac{X_3(Tt)}{\sqrt T}
\right)_{t\ge0} \stackrel{d}{\longrightarrow}
\left(
\left(\frac{3}{2\pi}\right)^{1/3}B_1(t),
\left(\frac{3}{2\pi}\right)^{1/3}B_2(t),
B_3(t)
\right)_{t\ge0}.
\\
\intertext{When $d_{\rm fix}=3$, we have}
&\left(
\frac{X(Tt)}{\sqrt{T(\log T)^{1/2}}}
\right)_{t\ge0}
\stackrel{d}{\longrightarrow}
\left(
\left(\frac{2}{\pi}\right)^{1/4}B(t)
\right)_{t\ge0}.
\notag
\end{align}
The same convergences hold under the annealed law $\mathbf P$. Moreover, for the annealed mean square displacement, we have
$$
\mathbf E|X(t)|^2=\sum_{i=1}^3\mathbf E[X_i(t)^2]\sim
\begin{cases}
\displaystyle \frac{1}{\pi}\,t\log t, & \text{when } d_{\rm fix}=1,\\[5pt]
\displaystyle 2\left(\frac{3}{2\pi}\right)^{2/3}t(\log t)^{2/3}, & \text{when } d_{\rm fix}=2,\\[5pt]
\displaystyle 3\sqrt{\frac{2}{\pi}}\,t\sqrt{\log t}, & \text{when } d_{\rm fix}=3,
\end{cases}
\quad \text{as }t\to\infty.
$$
\end{theorem}

When $d_{\rm fix}=1$, Theorem~\ref{main} extends the quenched convergence of the first component, which follows from the result of Guillotin-Plantard, Poisat and Soares dos Santos~\cite[Theorem~2.1]{GPS2014}, to the joint convergence of all three components. When $d_{\rm fix}=3$, Theorem~\ref{main} strengthens our previous bounds on the Laplace transform of the annealed mean square displacement in~\cite[Theorem~1.1]{Nguyen}. For $d_{\rm fix}\in\{2,3\}$, our result confirms the growth rates of the annealed mean square displacement conjectured by Ledger, T\'oth and Valk\'o~\cite{LTV} and determines the exact leading constants in both cases. See also T\'oth~\cite[Example~1.4]{Toth2024} for the case $d_{\rm fix}=3$.

\subsection{Literature review}

Random walks in stationary doubly stochastic random environments provide a natural class of generally nonreversible Markov processes exhibiting both diffusive and superdiffusive behavior. For a random walk in a stationary doubly stochastic random environment, counting measure is invariant for the walk, and the environment seen from the particle is stationary under the annealed law. The study of such random walks goes back to Kozlov \cite{Kozlov}. For a discussion of martingale approximation in this setting, see Komorowski, Landim and Olla~\cite[Section~3.2]{KLO}. Under uniform ellipticity of the symmetric part and the $\mathcal H_{-1}$ condition on the drift, Kozma and T\'oth \cite{KT} established a central limit theorem with convergence in probability with respect to the environment. T\'oth \cite{TothQ} subsequently obtained a quenched central limit theorem under an additional $L^{2+\varepsilon}$ integrability assumption on a stationary stream tensor, for some $\varepsilon>0$. More recently, T\'oth \cite{Toth2024} gave a purely functional-analytic proof of the central limit theorem in~\cite{KT} without using the estimate on return probabilities, and further relaxed the ellipticity assumptions \cite{Toth2026}. For a broader overview of diffusive and superdiffusive limits for random walks and diffusions with long-range correlations, see \cite{Toth2018}.

The randomly oriented Manhattan lattice is a typical example of a divergence-free random environment with long-range correlations along lattice lines. Redner~\cite{Redner} introduced the model to describe transport in an isotropic random velocity field. Each lattice line parallel to one of the axes is independently assigned one of its two possible orientations, with equal probabilities. At each step, the walker chooses uniformly among the outgoing directed edges and moves in the prescribed direction. For the two-dimensional model, Redner predicted that the root mean square displacement grows on the scale $n^{2/3}$. The model was subsequently investigated by Ledger, T\'oth and Valk\'o \cite{LTV}. Since the orientation is constant along each line and depends only on its transverse position, the environment exhibits correlations extending along entire lattice lines, in contrast to models with independently assigned drifts at different vertices. Recent results concerning the two- and three-dimensional models include \cite{BP,Nguyen}.

A closely related model was introduced by Matheron and de Marsily~\cite{MdM1980} in their study of anomalous transport in porous media. In this model, the random velocity acts along a single fixed direction and depends only on the transverse position, while the particle undergoes independent diffusion in the transverse directions. The connection between this model and the randomly oriented Manhattan lattice was also discussed in~\cite{LTV}. For lattice versions of this model, see~\cite{CP2003,GPLN2007,GPLN2008,P2020}. In the continuous-time lattice models considered here, the walker jumps at rate one in the prescribed direction along each oriented line, whereas along an unoriented line it jumps to each neighboring vertex at rate $1/2$. The generators of these walks have the same symmetric part, corresponding to simple random walk, and differ only in their antisymmetric parts. In three dimensions, the correlations along entire lattice lines violate the $\mathcal H_{-1}$ condition on the drift required by the diffusive central limit theorems of Kozma and T\'oth~\cite{KT} and T\'oth~\cite{TothQ,Toth2024,Toth2026}.

For the randomly oriented Manhattan model, the $\mathcal H_{-1}$ condition holds in dimensions four and higher and fails in dimensions two and three. In dimension three, the square of the regularized $\mathcal H_{-1}$ norm diverges logarithmically as the regularization parameter tends to zero. Ledger, T\'oth and Valk\'o~\cite{LTV} established superdiffusive upper and lower bounds for the Laplace transform of the mean-square displacement in dimensions two and three. They also predicted that the mean-square displacement grows on the scale $t^{4/3}$ in dimension two and $t\sqrt{\log t}$ in dimension three. In~\cite[Theorem~1.1]{Nguyen}, we proved that in dimension three the annealed mean square displacement grows at the rate $t\sqrt{\log t}$ in the Tauberian sense as $t\to\infty$, up to multiplicative corrections of the form $(\log\log t)^{\pm(2+\eps)}$ for every $\eps>0$.   Bou-Rabee and Peres \cite{BP} recently proved that the fully oriented Manhattan walk in dimension two is almost surely transient. 

For the two-dimensional Matheron--de Marsily model, Campanino and Petritis~\cite{CP2003} proved almost-sure transience when the horizontal lines have independent symmetric orientations and the vertical motion is symmetric. Guillotin-Plantard and Le Ny~\cite{GPLN2007} extended this result to more general distributions of the orientations. For independent symmetric orientations, they proved in~\cite{GPLN2008} that the horizontal and vertical components, rescaled by $n^{3/4}$ and $n^{1/2}$, respectively, converge jointly to two dependent processes. For the connection with random walks in random scenery, see the survey by P\`ene~\cite{P2020}. Guillotin-Plantard, Poisat and Soares dos Santos~\cite[Theorem~2.1]{GPS2014} proved a quenched functional central limit theorem for planar random walks in random scenery with normalization $\sqrt{n\log n}$, from which we can deduce the convergence of the first component in~\eqref{limits} when $d_{\rm fix}=1$. Ledger, T\'oth and Valk\'o~\cite{LTV} also considered the three-dimensional model with two oriented directions and one unoriented direction, which they related to the Matheron--de Marsily setting. More recently, Guillotin-Plantard, P\`ene and Watbled~\cite{GPW2026} established a limit theorem for a different three-dimensional walk, which they described in terms of iterated random walks in random scenery. Collevecchio, Hamza and Tournier~\cite{CHT2019} investigated a deterministic walk on the randomly oriented Manhattan lattice which follows the orientations along all axes simultaneously. They showed that its trajectory is almost surely eventually periodic and that, in dimension two, it eventually alternates between two vertices.

Long-time correlations and anomalous transport also arise in fluid dynamics and interacting particle systems. Alder and Wainwright \cite{AW1967,AW1970} identified slowly decaying velocity autocorrelations in fluids, while Forster, Nelson and Stephen \cite{FNS1977} developed a renormalization group analysis of their large-scale behavior.

For the asymmetric simple exclusion process, Landim, Quastel, Salmhofer and Yau~\cite{LQSY2004} proved superdiffusive bounds in dimensions one and two. In dimension two at density $1/2$, Yau~\cite{Y2004} proved that the diffusion coefficient grows as $(\log t)^{2/3}$ in the Tauberian sense, up to factors of the form $\exp(\pm C(\log\log\log t)^2)$. For jumps of finite range with nonzero drift and asymmetry along one axis, Moulard~\cite{Moulard} determined the leading constant and proved an invariance principle for the fluctuations of the density. For one-dimensional asymmetric exclusion processes with jumps of finite range, see Quastel and Valk\'o~\cite{QV2007,QV2008}. For the two-dimensional stochastic Burgers equation, De Gaspari and Haunschmid-Sibitz~\cite{DH2024} obtained bounds on the diffusion coefficient with logarithmic exponent $2/3$ in the Tauberian sense. Cannizzaro, Moulard and Toninelli~\cite{CMT2024} subsequently determined the leading constant and proved convergence of the finite-dimensional distributions to those of a Gaussian process under superdiffusive scaling. We obtain the same logarithmic exponent $2/3$ for the annealed mean square displacement in Theorem~\ref{main} when $d_{\rm fix}=2$.

Another closely related example is diffusion in the curl of the two-dimensional Gaussian free field. T\'oth and Valk\'o \cite{TV2012} investigated superdiffusive bounds and the predicted diffusion coefficient of order $\sqrt{\log t}$. Cannizzaro, Haunschmid-Sibitz and Toninelli \cite{CHT2022} established this logarithmic exponent in the Tauberian sense, up to powers of $\log\log t$. Chatzigeorgiou, Morfe, Otto and Wang \cite{CMOW2025} studied the corresponding effective diffusivity with an infrared cutoff and established its asymptotic behavior. Armstrong, Bou-Rabee and Kuusi \cite{ABK} proved a quenched superdiffusive invariance principle for Brownian motion in a critically correlated incompressible random drift. Further related developments include logarithmic superdiffusivity for the stationary anisotropic KPZ equation and its weak coupling limit \cite{CET23,CET2023}, as well as an annealed invariance principle in the weak coupling regime for the two-dimensional self-repelling Brownian polymer \cite{CG2025}.

\subsection{Outline of the proof}

We prove Theorem~\ref{main} by a martingale approximation. Let $\eta_t=\tau_{X(t)}\omega$ be the environment seen from the walk and $G$ its generator. For each cutoff length $R\ge1$ and each square-integrable $\R^3$-valued function $u_R$ of the environment, the process
$$
M_R(t)=X(t)+u_R(\eta_t)-u_R(\eta_0)
-\int_0^t(\phi+Gu_R)(\eta_s)\,\mathrm ds
$$
is a square-integrable martingale under $P_\omega$ for $\Pp$-almost every $\omega$. For a given time $T$, we choose $R$ and the corrector $u_R$ so that $u_R(\eta_{Tt})-u_R(\eta_0)$ and the integral up to time $Tt$ are negligible under the rescaling in~\eqref{limits}, uniformly on compact time intervals. We then determine the growth of the predictable quadratic variations $\langle M_{R,i}\rangle_t$ and estimate the covariations between distinct components.

For each oriented direction $e_i$, we write $P_R\phi_i$ for the part of $\phi_i$ with frequencies $|\xi|\le R^{-1}$ in the plane perpendicular to $e_i$. We set $P_R\phi_i=0$ in each free direction. We estimate the time integral of $P_R\phi$ separately. To treat the remaining drift $\phi-P_R\phi$, we distinguish two cases.

\textbf{One oriented direction.}
When $d_{\rm fix}=1$, the transverse walk $(X_2,X_3)$ is symmetric and independent of the orientations. Since jumps along $e_1$ leave the environment unchanged, we solve $-Gu_{R,1}=\phi_1-P_R\phi_1$ by Fourier inversion. In Section~\ref{sec:one.direction} we estimate the fluctuations of $\langle M_{R,1}\rangle_t$ from the covariances of the squared differences of $u_{R,1}$.

\textbf{Two and three oriented directions.}
When $d_{\rm fix}\in\{2,3\}$, the motion transverse to each oriented direction depends on the orientations of lines in the other directions. To determine the effective diffusivity, we vary the symmetric part of the jump rates while keeping the drift fixed. For $\nu\ge1$, we let the walk jump from $x$ to $x\pm e_i$ at rates $(\nu\pm\omega(x,i))/2$. In Section~\ref{sec:variational} we write the operator with drift $\phi-P_R\phi$ in divergence form.

We give a discrete version of the variational formulation of Armstrong, Kuusi and Mourrat~\cite[(10.7) and~(10.15)]{AKM} (see also~\cite[Section~4.1]{AM}). We minimize a quadratic energy on a cube of side length $R$ with prescribed mean gradient $p$ and mean flux $q$. We add to $p$ the gradient of a function vanishing on the boundary and to $q$ a field orthogonal to all gradients on the cube.

For $(p,q)=(0,e_i)$ with $i\le d_{\rm fix}$, we write the expected minimum as $1/(2\bar s_{R,*})$. By Proposition~\ref{line}, the effective diffusivity $\bar s_{R,*}$ is the same in all oriented directions. For $(p,q)=(e_i,0)$, the expected minimum is at least $\bar s_{R,*}/2$ in an oriented direction and $\nu/2$ in a free direction. We write $\delta_R$ for the sum of the relative errors in these three lower bounds.

Inspired by the argument of Armstrong, Bou-Rabee and Kuusi~\cite[Section~5]{ABK}, we compare the effective diffusivities at two cutoff lengths $R<L$. To pass from $R$ to $L$, we add the Fourier modes with $L^{-1}<|\xi|\le R^{-1}$. Linear forms in the Rademacher random variables with disjoint Fourier supports are orthogonal but need not be independent. In joint moments with the minimizing fields at cutoff $R$, we replace the linear forms supported in this band by a centered Gaussian vector with the same covariance matrix. We take this vector independent of the orientations, so that the terms linear in it have mean zero. In Proposition~\ref{joint} we estimate the error in this replacement.

For large $\nu$, we first bound $\delta_R$ at a suitable initial length by testing with constant fields. Combining the concentration estimate for averages over rectangles in Proposition~\ref{concen} with the contraction estimate in Proposition~\ref{contract}, we reduce $\delta_R$ by a fixed factor up to an additive error. Once $\delta_R$ is sufficiently small, we compare the diffusivities over a larger range of cutoff lengths. In Proposition~\ref{steps}, writing $\bar s=\bar s_{R,*}$, we compare $\bar s_{L,*}-\bar s$ with
$$
\frac{2\log(L/R)}{\pi\sqrt{\nu\bar s}}\quad\text{when }d_{\rm fix}=2\,,\quad
\frac{2\log(L/R)}{\pi\bar s}\quad\text{when }d_{\rm fix}=3\,.
$$
The two transverse diffusivities are $\nu$ and $\bar s$ in the first case and both equal $\bar s$ in the second. To cancel the factor $\bar s^{-1/2}$ in the first case and $\bar s^{-1}$ in the second, we consider the increments of $\bar s_{R,*}^{3/2}$ and $\bar s_{R,*}^2$, respectively. We sum these increments, repeating the contraction between successive comparisons.

In Section~\ref{sec:iteration} we extend the expected minimum energies holomorphically in $\nu$, keeping the antisymmetric part of the coefficient matrix fixed at its value for $\nu=1$. Applying the two-constants principle~\cite[Theorem~4.3.7]{Ransford}, we pass from large $\nu$ to $\nu=1$. For the original walk, we obtain $\delta_R\le C(\log R)^{-a}$ for some $a>0$ and, as $R\to\infty$ through powers of two,
$$
\bar s_{R,*}^{3/2}\sim\frac3\pi\log R\quad\text{when }d_{\rm fix}=2\,,\quad
\bar s_{R,*}^2\sim\frac4\pi\log R\quad\text{when }d_{\rm fix}=3\,.
$$

\textbf{The quenched superdiffusive invariance principle.}
When $d_{\rm fix}\in\{2,3\}$, we partition the lattice into cubes of side length $R$ and shift the partition by a vector chosen uniformly from $\{0,\ldots,R-1\}^3$, independently of the orientations and the walk. We include the shift in $\eta_t$ and average over it under $P_\omega$.

In Section~\ref{sec:correctors}, for each oriented direction $e_i$, we minimize the energy on each cube with mean gradient $e_i$ and mean flux $\bar s_{R,*}e_i$. With this choice, the expected minimum is asymptotic to $\bar s_{R,*}$ as $R\to\infty$. We write the minimizing gradient as $e_i+\nabla u_{R,i}$, where $u_{R,i}$ vanishes on the boundary of each cube. We express $\phi_i+Gu_{R,i}$ as $P_R\phi_i$ plus the divergence of a stationary current and relate $\langle M_{R,i}\rangle_t$ to the time integral of the local energy density.

Using forward and backward martingales, we estimate the time integrals of the divergences in the drift and the local energy densities. We approximate the remaining parts of the densities by functions of the shift and the orientations of finitely many lines and apply a resolvent estimate to their centered time integrals.

For $T=2^n$, we choose a dyadic length $R$ of order $\sqrt T(\log T)^{-A}$, with $A=1$ when $d_{\rm fix}=1$ and $A$ sufficiently large otherwise. In Section~\ref{sec:invariance} we prove that for $\Pp$-almost every $\omega$, as $n\to\infty$,
\begin{align*}
\frac{\langle M_{R,1}\rangle_{Tt}}{T\log R}
&\longrightarrow\frac{2t}{\pi}
\quad\text{when }d_{\rm fix}=1\,,\\
\frac{\langle M_{R,i}\rangle_{Tt}}{T\bar s_{R,*}}
&\longrightarrow t
\quad\text{when }d_{\rm fix}\in\{2,3\}\text{ and }1\le i\le d_{\rm fix}\,,
\end{align*}
in $P_\omega$-probability, uniformly on compact time intervals. In each free direction we set $u_{R,j}=0$, so $M_{R,j}=X_j$ and $\langle M_{R,j}\rangle_t=t$. The rescaled predictable quadratic covariations between distinct components converge to zero. Since $\log R/\log T\to1/2$, we recover the constants in~\eqref{limits}.

In Lemma~\ref{lem:walk.approx}, by conditioning on $\omega$ and using the summability of the annealed error probabilities along $T=2^n$, we obtain the corresponding estimates for $\Pp$-almost every $\omega$. After estimating the martingale jumps, we apply the martingale functional central limit theorem of Whitt~\cite[Theorem~2.1(ii)]{Whitt}. We remove the corrector by estimating its maximum on a ball and stopping the walk at the first exit from the ball. We pass to arbitrary $T$ by Brownian scaling and obtain the annealed convergence by dominated convergence. Finally, we determine the asymptotics of the annealed mean square displacement by estimating the error of the martingale approximation in $L^2(\mathbf P)$ at time $T$ and applying the martingale isometry.

\subsection*{Use of AI and Lean formalisation}
ChatGPT Edu (GPT-6.1 Sol) was used to assist with proofreading, polishing the text, and sketching as well as improving proofs of technical lemmas. The author remains solely responsible for all mathematical content in this paper. The proof of Theorem~\ref{main} was formalised in Lean 4.33.1 with assistance from ChatGPT and Claude. The Lean formalisation is available at
\begin{center}{\small
\url{https://github.com/tuan-minh-nguyen/RWs-in-randomly-oriented-environments/}.}
\end{center}

\section{Discrete variational formulation}\label{sec:variational}

We first write the generator in divergence form for a class of doubly stochastic random environments. We then give a discrete version of the variational formula of Armstrong, Kuusi and Mourrat~\cite[(10.7) and~(10.15)]{AKM} and define the coarse-grained matrices on rectangular subsets of $\Z^d$.
 For the walk in~\eqref{rates}, we construct a stationary stream matrix by introducing a Fourier cutoff and determine the form of the mean coarse-grained matrix.

Throughout this paper, we write $|x|$ for the Euclidean norm, $|x|_\infty=\max_i|x_i|$ for the maximum norm, and $\|\cdot\|_{\rm op}$ for the operator norm. For a random variable $Z$, we write $\|Z\|_k:=(\E|Z|^k)^{1/k}$ for $1\le k<\infty$. 

For symmetric matrices, $A\le B$ means that $B-A$ is positive semidefinite.

We call a length \textbf{dyadic} if it is of the form $2^n$ for some $n\in\mathbb N_0:=\{0,1,\ldots\}$.
 
For nonnegative functions $f$ and $g$, we write $f\asymp g$ if $C^{-1}g\le f\le Cg$ for some constants $C\in [1,\infty)$. From now on, we use $c$ and $C$ for generic positive constants that may vary from line to line.

\subsection{Doubly stochastic random environments}\label{sec:ds}

Let $d\ge2$. Following~\cite{KT,Toth2018}, we consider an ergodic, measure-preserving $\Z^d$-action $(\tau_x)_{x\in\Z^d}$ on a probability space $(\Omega,\mathcal F,\Pp)$. We call each $\omega\in\Omega$ an \textbf{environment} and the maps $\tau_x$, $x\in\Z^d$, \textbf{translations}. We write $\E$ for expectation under $\Pp$. We denote by $e_1,\ldots,e_d$ the standard basis of $\R^d$ and set $\mathscr E=\{\pm e_1,\ldots,\pm e_d\}$.

For each $k\in\mathscr E$, let $p_k:\Omega\to[0,s^*]$ be measurable, where $s^*<\infty$. For a fixed environment $\omega$, we write $P_\omega$ for the law of the continuous-time nearest-neighbor random walk $X$ on $\Z^d$ starting at the origin. The walk jumps from $x$ to $x+k$ at rate $p_k(\tau_x\omega)$. In particular, the rate of a jump from $k$ to the origin is $p_{-k}(\tau_k\omega)$. We assume that the environment is \textbf{doubly stochastic}, that is,
\begin{align}
\label{ds}
\sum_{k\in\mathscr E}p_k=\sum_{k\in\mathscr E}p_{-k}\circ\tau_k
\quad \Pp\text{-almost surely}\,.
\end{align}
Since the translations preserve $\Pp$ and $\Z^d$ is countable, for $\Pp$-almost every $\omega$ the equality in~\eqref{ds} holds at $\tau_x\omega$ for every $x\in\Z^d$.
Since the total jump rate is at most $2ds^*$, the walk is nonexplosive. We retain the notation for expectations and the annealed law in~\eqref{annlaw}.
For bounded functions $h:\Z^d\to\R$, the generator of the walk is given by
\begin{align}
\label{gen}
(\mathcal{L}_{\omega} h)(x)=\sum_{k\in\mathscr E}p_k(\tau_x\omega)[h(x+k)-h(x)]\,.
\end{align}
We decompose the rates into their symmetric and antisymmetric parts,
\begin{align}
\label{sv}
s_k=\tfrac12(p_k+p_{-k}\circ\tau_k)\,,\quad
v_k=\tfrac12(p_k-p_{-k}\circ\tau_k)\,.
\end{align}
For some $s_*>0$ and every $k\in\mathscr E$, we assume that
\begin{align}
\label{ell}
s_k\ge s_*\quad \Pp\text{-almost surely}\,,\quad \E v_k=0\,.
\end{align}
By~\eqref{ds} and~\eqref{sv}, we have
\begin{align}
\label{flow}
s_{-k}\circ\tau_k=s_k\,,\quad v_{-k}\circ\tau_k=-v_k\,,\quad
\sum_{k\in\mathscr E}v_k=0\,.
\end{align}
The last identity in~\eqref{flow} means that the antisymmetric part is divergence-free. We write $\varphi=\sum_{k\in\mathscr E}kp_k$ for the drift at the origin. By translation invariance of $\Pp$ and~\eqref{ell}, we have $\E\varphi_i=\E(p_{e_i}-p_{-e_i})=2\E v_{e_i}=0$ for $1\le i\le d$.

We call $\eta_t:=\tau_{X(t)}\omega$, for $t\ge0$, the \textbf{environment seen from the walk}. Under $\mathbf P$, $(\eta_t)_{t\ge0}$ is a stationary and ergodic Markov process with invariant law $\Pp$ (see~\cite[Section~1.2]{KT} and~\cite[Section~1.1]{Toth2026}).

On the real Hilbert space $L^2(\Pp)$, we write $\tau_x f=f\circ\tau_x$ and $\langle f,g\rangle=\E[fg]$. We write $G$ for the generator of the environment process and $G^*$ for its adjoint. As in the proof of Lemma~3.3 in~\cite{KLO}, we have
\begin{align}
\label{Ggen}
Gf=\sum_{k\in\mathscr E}p_k(\tau_k f-f)\,,\quad
G^*f=\sum_{k\in\mathscr E}(p_{-k}\circ\tau_k)(\tau_k f-f)\,.
\end{align}

\subsection{Discrete gradients and stream matrices}\label{sec:stream}

For $x\in\Z^d$ and $1\le i\le d$, we call the edge $e=(x,i)$ joining $x$ to $x+e_i$ an $i$-edge with base point $x$. An edge field $F$ assigns a real number $F(e)=F_i(x)$ to each such edge. We interpret $F_i(x)$ as the current from $x$ to $x+e_i$ and $-F_i(x)$ as the current in the reverse direction.

For $h:\Z^d\to\R$ and an edge field $F$, we define the \textbf{gradient} $\nabla h=(\nabla_i h)_{i=1}^d$ and the negative \textbf{divergence} $\nabla^*F$ by
$$
\nabla_i h(x)=h(x+e_i)-h(x)\,,\quad
\nabla^*F(x)=\sum_{i=1}^d[F_i(x-e_i)-F_i(x)]\,.
$$
For $f\in L^2(\Pp)$, we set $\nabla_i f=\tau_{e_i}f-f$. In particular, if $h(x)=f(\tau_x\omega)$, then
$$
\nabla_i h(x)=f(\tau_{x+e_i}\omega)-f(\tau_x\omega)
=(\nabla_i f)(\tau_x\omega)\,.
$$
By translation invariance of $\Pp$, the adjoint of $\nabla_i$ on $L^2(\Pp)$ is $\nabla_i^*=\tau_{-e_i}-I$. For $F\in L^2(\Pp;\R^d)$, we write $\nabla^*F=\sum_{i=1}^d\nabla_i^*F_i$. We set $H=\tfrac12\nabla^*\nabla$ on $L^2(\Pp)$. In particular, $$\langle f,Hf\rangle=\tfrac12\sum_{i=1}^d\|\nabla_i f\|_2^2.$$

For the symmetric part of~\eqref{gen}, we define the diagonal operator $\s$ on edge fields by $$(\s F)_i(x)=2s_{e_i}(\tau_x\omega)F_i(x).$$ By~\eqref{sv} and~\eqref{ell}, we have $2s_*I\le\s\le2s^*I$ almost surely. Using~\eqref{flow}, we obtain
\begin{align}\label{sym}
    -\tfrac12(\nabla^*\s\nabla h)(x)=\sum_{k\in\mathscr E}s_k(\tau_x\omega)[h(x+k)-h(x)]\,.
\end{align}

To treat the antisymmetric part, we assign a coefficient to each unit square of $\Z^d$. We call such a square a \textbf{plaquette} and write $f=(x,i,j)$ if its vertices are $x,x+e_i,x+e_i+e_j,x+e_j$, where $1\le i<j\le d$. We call $x$ the base point of $f$. For the variational problem in Section~\ref{sec:coarse}, we consider \textbf{rectangular cells} $U=\prod_{i=1}^d\{a_i,\ldots,a_i+R_i\}$, where $a_i\in\Z$ and the side lengths $R_i$ are positive integers. We write $|U|=\prod_{i=1}^dR_i$ for the number of unit cubes $z+\{0,1\}^d$ in $U$, $\partial U$ for the set of vertices $x\in U$ with $x_i\in\{a_i,a_i+R_i\}$ for some $i$, and $U^\circ=U\setminus\partial U$. An edge or a plaquette is contained in $U$ if all its vertices belong to $U$.

We call a family $\mathcal{Q}$ of rectangular cells $Q\subseteq U$ a \textbf{rectangular partition} of $U$ if each unit cube in $U$ is contained in exactly one $Q\in\mathcal{Q}$. Since distinct cells in $\mathcal{Q}$ may share vertices, edges or plaquettes, we choose weights that are additive under such partitions. For a vertex, an edge or a plaquette $\zeta$ in $U$, we write $m$ for its dimension ($0$, $1$ or $2$, respectively) and define its \textbf{weight} by
\begin{align}
\label{weights}
w_U(\zeta)=2^{m-d}\#\{C\subseteq U:C\text{ is a unit cube containing }\zeta\}\,.
\end{align}
Counting the unit cubes containing $\zeta$ in each cell of $\mathcal{Q}$, we obtain
$$
w_U(\zeta)=\sum_{\substack{Q\in\mathcal{Q}\\Q\text{ contains }\zeta}}w_Q(\zeta)\,.
$$
For an $i$-edge $(x,i)\subset U$, we have $w_U(x,i)=\prod_{j\ne i}(1-\tfrac12\one_{\{x_j\in\{a_j,a_j+R_j\}\}})$. Each unit cube has $2^d$ vertices, $2^{d-1}$ edges in each direction and $2^{d-2}$ plaquettes for each pair of directions. Thus, for each $i$ and each pair $j<k$, we have
$$
\sum_{x\in U}w_U(x)=\sum_{x:\,(x,i)\subset U}w_U(x,i)
=\sum_{x:\,(x,j,k)\subset U}w_U(x,j,k)=|U|\,.
$$

For vertex functions $h,u$ and edge fields $F,F'$ on $U$, we define the inner products
\begin{align*}
\langle h,u\rangle_U&=\frac1{|U|}\sum_{x\in U}w_U(x)h(x)u(x)\,,\\
\langle F,F'\rangle_U&=\frac1{|U|}\sum_{e\subset U}w_U(e)F(e)F'(e)\,.
\end{align*}
We denote the corresponding norms by $\|\cdot\|_U$. Identifying $p\in\R^d$ with the constant edge field $p(x,i)=p_i$, we define the means of $h$ and $F$ by $\langle h\rangle_U=\langle h,\one\rangle_U$ and $(\langle F\rangle_U)_i=\langle F,e_i\rangle_U$. By a scalar density on the edges we mean a real-valued function $a$ on unoriented edges, such as $a(e)=F(e)F'(e)$. For such a density we sum over all directions and set
$$
\langle a\rangle_U=\frac1{|U|}\sum_{e\subset U}w_U(e)a(e)\,.
$$

For $h:U\to\R$, we define $\nabla h$ on the edges contained in $U$. We denote the adjoint of this gradient by $\nabla_U^*$. Collecting the coefficients of $h(x)$ in $\langle\nabla h,F\rangle_U=\langle h,\nabla_U^*F\rangle_U$, we obtain
\begin{align}
\label{adjoint}
(\nabla_U^*F)(x)=\frac1{w_U(x)}
\left(\sum_{i:\,x-e_i\in U}w_U(x-e_i,i)F_i(x-e_i)
-\sum_{i:\,x+e_i\in U}w_U(x,i)F_i(x)\right).
\end{align}
For $e=(x,i)$, we write $h_e=\tfrac12[h(x)+h(x+e_i)]$. We then have the discrete product rule
\begin{align}
\label{product}
\nabla_i(hu)(x)=h_e\nabla_i u(x)+u_e\nabla_i h(x)\,.
\end{align}

For a plaquette $f=(x,i,j)$, we average $F$ over each pair of opposite edges and set
\begin{align}
\label{faceavg}
a_f(F)=\tfrac12[F_i(x)+F_i(x+e_j)]\,,\quad
b_f(F)=\tfrac12[F_j(x)+F_j(x+e_i)]\,.
\end{align}
We write $\k(f)=\k_{ij}(x)$ for the real coefficient assigned to $f$ and set $\k_{ji}(x)=-\k_{ij}(x)$ and $\k_{ii}(x)=0$. We define the \textbf{stream matrix} $\k_U$ on edge fields by
\begin{align}
\label{stream}
\langle F,\k_U F'\rangle_U
=\frac1{|U|}\sum_{f\subset U}w_U(f)\k(f)
\big[a_f(F)b_f(F')-b_f(F)a_f(F')\big]\,.
\end{align}
Interchanging $F$ and $F'$, we obtain $\k_U^t=-\k_U$, where the transpose is taken with respect to $\langle\cdot,\cdot\rangle_U$. For $i<j$, $\langle e_i,\k_U e_j\rangle_U$ is the average of $\k_{ij}(x)$ over the plaquettes $(x,i,j)\subset U$ with weights $w_U(x,i,j)/|U|$.

Fix $e=(x,i)\subset U$ and $j\ne i$. Each unit cube containing $e$ has exactly one plaquette containing $e$ with sides parallel to $e_i$ and $e_j$. By~\eqref{weights}, we have $\sum_f w_U(f)=2w_U(e)$, where we sum over all such plaquettes in $U$. In particular, $w_U(f)\le2w_U(e)$ for $e\subset f\subset U$. For constant coefficients $\k_{ij}$ and a constant field $p$, by~\eqref{faceavg} and~\eqref{stream} we have $(\k_U p)_i(x)=\sum_{j=1}^d\k_{ij}p_j$.

For an edge field $F'$ on $\Z^d$, we define $\k F'$ by requiring that for every finitely supported edge field $F$,
$$
\sum_e F(e)(\k F')(e)=\sum_f\k(f)\big[a_f(F)b_f(F')-b_f(F)a_f(F')\big]\,.
$$
Only the plaquettes containing $e$ contribute to $(\k F')(e)$.

For each $f=(x,i,j)$, we write $(y_0,y_1,y_2,y_3)=(x,x+e_i,x+e_i+e_j,x+e_j)$, with indices taken modulo four. For every finitely supported vertex function $u$, summing by parts and expanding~\eqref{faceavg}, we obtain
$$
\sum_{x\in\Z^d}u(x)(\nabla^*\k\nabla h)(x)
=\tfrac12\sum_f\k(f)\sum_{r=0}^3u(y_r)[h(y_{r+1})-h(y_{r-1})]\,.
$$
Only nearest-neighbor pairs occur. For each $j\ne i$, the two plaquettes containing $(x,i)$ with sides parallel to $e_i$ and $e_j$ contribute $\k_{ij}(x)/2$ and $-\k_{ij}(x-e_j)/2$ to the coefficient of $u(x)h(x+e_i)$. Summing over $j$, we obtain the matrix entry
\begin{align}
\label{eq:stream.neighbor}
(\nabla^*\k\nabla)_{x,x+e_i}=\tfrac12\sum_{j=1}^d[\k_{ij}(x)-\k_{ij}(x-e_j)]\,.
\end{align}
For $x\in U^\circ$, all edges and plaquettes containing $x$ lie in $U$ and have weight one. By~\eqref{adjoint} and~\eqref{stream}, we then have $(\nabla_U^*\k_U\nabla h)(x)=(\nabla^*\k\nabla h)(x)$.

We now write the antisymmetric part of~\eqref{gen} as $-\tfrac12\nabla^*\k\nabla$. By~\eqref{eq:stream.neighbor}, the coefficient of $h(x+e_i)$ in $-\tfrac12(\nabla^*\k\nabla h)(x)$ equals $v_{e_i}(\tau_x\omega)$ if and only if
\begin{align}
\label{curl}
\sum_{j=1}^d[\k_{ij}(\omega,x)-\k_{ij}(\omega,x-e_j)]=-4v_{e_i}(\tau_x\omega)\,.
\end{align}
By the boundedness of the rates,~\eqref{ell} and~\eqref{flow}, the field $(v_k)_{k\in\mathscr E}$ is centered, square-integrable and divergence-free. By~\cite[Proposition~4(i)]{KT} (see also~\cite[Proposition~1(i)]{Toth2018}), we can choose an antisymmetric stream tensor $K$ with $K_{k,\ell}(\cdot,x)\in L^2(\Pp)$ for every $x\in\Z^d$ and $k,\ell\in\mathscr E$ such that, $\Pp$-almost surely,
$$
v_k(\tau_x\omega)=\sum_{\ell\in\mathscr E}K_{k,\ell}(\omega,x)\,,\quad
K_{k,-\ell}(\omega,x)=-K_{k,\ell}(\omega,x-\ell)\,.
$$
Moreover, $K$ has stationary increments in the sense that
$$
K(\omega,y)-K(\omega,x)=K(\tau_x\omega,y-x)-K(\tau_x\omega,0)\,,\quad x,y\in\Z^d\,.
$$
Taking $k=e_i$ and pairing the terms with $\ell=\pm e_j$, we obtain~\eqref{curl} with $\k_{ij}(\omega,x)=-4K_{e_i,e_j}(\omega,x)$.

By the antisymmetry of $\nabla^*\k\nabla$ and~\eqref{flow}, the coefficient of $h(x-e_i)$ in $-\tfrac12(\nabla^*\k\nabla h)(x)$ is $-v_{e_i}(\tau_{x-e_i}\omega)=v_{-e_i}(\tau_x\omega)$. Since $\sum_{k\in\mathscr E}v_k=0$, we obtain
\begin{align}\label{streameq}
    -\tfrac12(\nabla^*\k\nabla h)(x)=\sum_{k\in\mathscr E}v_k(\tau_x\omega)[h(x+k)-h(x)]\,.
\end{align}
Combining the two identities \eqref{sym}, \eqref{streameq} with~\eqref{sv}, we obtain for $\Pp$-almost every $\omega$
\begin{align}
\label{divform}
\mathcal{L}_{\omega}=-\tfrac12\nabla^*\a\nabla,\quad\text{where } \a:=\s+\k\,.
\end{align}

\subsection{Coarse-grained matrices}\label{sec:coarse}

Let $U$ be a rectangular cell in $\Z^d$. We define the coarse-grained matrix on $U$ by minimizing a quadratic energy for a prescribed mean gradient and mean flux. We first specify the boundary conditions.

We call an edge field $F$ on $U$ \textbf{potential} if $F=\nabla h$ for some $h:U\to\R$ and \textbf{solenoidal} if $\nabla_U^*F=0$ in $U^\circ$. In the notation of~\cite[(0.35) and~(0.36)]{AKM}, we define
\begin{align*}
\Lpoto(U)&=\{\nabla u:u:U\to\R,\ u|_{\partial U}=0\}\,,\\
\Lsolo(U)&=\{j:\langle j,\nabla h\rangle_U=0\text{ for every }h:U\to\R\}\,.
\end{align*}
By~\eqref{adjoint}, $j\in\Lsolo(U)$ if and only if $\nabla_U^*j=0$ on all of $U$. For a solenoidal field $j$, the additional condition on $\partial U$ is the discrete analogue of zero normal flux.

Every field in either space has mean zero. Indeed, taking $h(x)=x_i$ in the definition of $\Lsolo(U)$, we obtain $\langle j,e_i\rangle_U=0$. For $u|_{\partial U}=0$, we sum along each line parallel to $e_i$. Since $w_U(x,i)$ is constant along each such line, we obtain
$$
|U|(\langle\nabla u\rangle_U)_i
=\sum_{\substack{x\in U\\x_i=a_i}}w_U(x,i)[u(x+R_ie_i)-u(x)]=0\,.
$$

For pairs of edge fields we take the sum of the two inner products and the mean of each component separately. We identify $P=(p,q)\in\R^{2d}$ with the corresponding pair of constant edge fields. We call $Z=(F,\g)$ \textbf{admissible} for $P$ if
$$
F-p\in\Lpoto(U)\,,\quad \g-q\in\Lsolo(U)\,.
$$
Thus $F$ is the gradient of a function equal to $p\cdot x$ on $\partial U$. Since $\nabla_U^*q=0$ in $U^\circ$, the flux $\g$ is solenoidal. Moreover, $\langle Z\rangle_U=P$.

Let $\s$ be a positive diagonal operator on edge fields and let $\k_U$ be antisymmetric with respect to $\langle\cdot,\cdot\rangle_U$. We set $\a_U=\s+\k_U$. In this subsection we require~\eqref{stream} only in the proof of subadditivity. On pairs of edge fields we define $T=T_U$ by
$$
T(F,\g)=\big(\s^{1/2}F,\s^{-1/2}(\g-\k_U F)\big)\,.
$$
We define the \textbf{coarse-grained matrix} $\bfA(U)$ as the symmetric $2d\times2d$ matrix satisfying
\begin{align}
\label{energy}
\tfrac12P\cdot\bfA(U)P
=\min_{\substack{F-p\in\Lpoto(U)\\ \g-q\in\Lsolo(U)}}\tfrac12\|T(F,\g)\|_U^2\,.
\end{align}
Since $T$ is invertible, the energy is a positive definite quadratic form on a finite-dimensional space. Thus, for each $P$, there is a unique minimizer $Z_P=(F,\g)$. By the first variation, we have
$$
\langle TZ_P,T(\nabla h,j)\rangle_U=0
\quad\text{for every }(\nabla h,j)\in\Lpoto(U)\times\Lsolo(U)\,.
$$
Since $Z_P-P\in\Lpoto(U)\times\Lsolo(U)$, we conclude that $TZ_P$ is the orthogonal projection of $TP$ onto $[T(\Lpoto(U)\times\Lsolo(U))]^\perp$. Hence $Z_P$ depends linearly on $P$. By polarization, the minimum in~\eqref{energy} determines a unique symmetric matrix $\bfA(U)$. Since $\langle Z_P\rangle_U=P$, this matrix is positive definite.

We write $F=p+\nabla u$ with $u|_{\partial U}=0$. Varying only the flux, we obtain
$$
\s^{-1}(\g-\k_U F)\in\Lsolo(U)^\perp=\{\nabla h:h:U\to\R\}\,.
$$
Since $U$ is connected, there is a unique $\psi:U\to\R$ such that
\begin{align}
\label{psi}
\nabla\psi=\s^{-1}(\g-\k_U F)\,,\quad \langle\psi\rangle_U=0\,.
\end{align}
Since $\k_U^t=-\k_U$, we have $T^tTZ_P=(\s F+\k_U\nabla\psi,\nabla\psi)$. Varying $u$ and applying~\eqref{adjoint}, we obtain
\begin{align}
\label{euler}
\langle\s F+\k_U\nabla\psi,\nabla h\rangle_U=0\quad(h|_{\partial U}=0)\,,\quad
\nabla_U^*(\s F+\k_U\nabla\psi)=0\quad\text{in }U^\circ\,.
\end{align}
By polarization and the first variation with $Z_{P'}-P'$, for every $P'\in\R^{2d}$ we obtain
$$
P'\cdot\bfA(U)P=\langle TZ_{P'},TZ_P\rangle_U
=\langle P',T^tTZ_P\rangle_U\,.
$$
Since $P'$ is arbitrary, we have
\begin{align}
\label{eq:cell.mean.response}
\bfA(U)P=\langle T^tTZ_P\rangle_U
=\big(\langle\s F+\k_U\nabla\psi\rangle_U,\langle\nabla\psi\rangle_U\big)\,.
\end{align}
We write $\bmat(U)$ and $\s_*^{-1}(U)$ for the upper left and lower right $d\times d$ blocks of $\bfA(U)$, respectively.

\subsubsection{Duality}
We now minimize the same energy over potential and solenoidal fields with prescribed means, without imposing the boundary conditions in~\eqref{energy}. We write $S(p,q)=(q,p)$ and let $S$ act in the same way on pairs of edge fields. By antisymmetry of $\k_U$, for $Z=(F,\g)$ and $Z'=(F',\g')$ we have
$$
\langle TZ,STZ'\rangle_U
=\langle F,\g'-\k_U F'\rangle_U+\langle\g-\k_U F,F'\rangle_U
=\langle Z,SZ'\rangle_U\,.
$$
Thus $T^tST=S$. Since $S^2=I$, we also have $T^{-1}=ST^tS$ and $TST^t=S$.

We set $\bfA_*(U)=S\bfA(U)^{-1}S$ and claim that
\begin{align}
\label{freevar}
\tfrac12P\cdot\bfA_*(U)P
=\min_{\substack{F=\nabla h,\ h:U\to\R,\ \langle F\rangle_U=p\\
\nabla_U^*\g=0\ \text{in }U^\circ,\ \langle\g\rangle_U=q}}
\tfrac12\|T(F,\g)\|_U^2\,.
\end{align}
By~\eqref{adjoint}, $\Lpoto(U)^\perp$ consists of the solenoidal fields on $U$, and $\Lsolo(U)^\perp$ consists of the potential fields. Thus $Z$ is admissible in~\eqref{freevar} if and only if
$$
\langle Z\rangle_U=P\,,\quad SZ\perp\Lpoto(U)\times\Lsolo(U)\,.
$$
We take $P'=\bfA(U)^{-1}SP$ and $\widehat Z=ST^tTZ_{P'}$. By~\eqref{eq:cell.mean.response}, $\langle\widehat Z\rangle_U=S\bfA(U)P'=P$. By the first variation, $S\widehat Z=T^tTZ_{P'}$ is orthogonal to $\Lpoto(U)\times\Lsolo(U)$. Hence $\widehat Z$ is admissible in~\eqref{freevar}.

Using $T\widehat Z=STZ_{P'}$ and $Z_{P'}-P'\in\Lpoto(U)\times\Lsolo(U)$, we obtain for every $Z$ admissible in~\eqref{freevar}
$$
\langle TZ,T\widehat Z\rangle_U
=\langle SZ,Z_{P'}\rangle_U
=SP\cdot P'=P\cdot\bfA_*(U)P\,.
$$
In particular, $\|T\widehat Z\|_U^2=P\cdot\bfA_*(U)P$. Expanding $\|T(Z-\widehat Z)\|_U^2$, we obtain
$$
\|TZ\|_U^2=P\cdot\bfA_*(U)P+\|T(Z-\widehat Z)\|_U^2\,.
$$
This proves~\eqref{freevar}. Since every pair admissible in~\eqref{energy} is also admissible in~\eqref{freevar}, we conclude that
\begin{align}
\label{dual}
S\bfA(U)^{-1}S=\bfA_*(U)\le\bfA(U)\,.
\end{align}

More generally, let $M,B$ be symmetric positive definite $2d\times2d$ matrices such that $SM^{-1}S\le M$, $SB^{-1}S=B$ and $M\le B+\eps I$ for some $\eps\ge0$. Then
\begin{align}
\label{matlower}
B-\eps\|B^{-1}\|_{\rm op}^2I\le S(B+\eps I)^{-1}S\le M\le B+\eps I\,.
\end{align}
Indeed, since $M\le B+\eps I$, we have $S(B+\eps I)^{-1}S\le SM^{-1}S\le M$. For the lower bound we use $SB^{-1}S=B$ and
$$
0\le B^{-1}-(B+\eps I)^{-1}
=\eps B^{-1}(B+\eps I)^{-1}\le\eps\|B^{-1}\|_{\rm op}^2I\,.
$$
In particular, for $B=I$ we have $\|M-I\|_{\rm op}\le\eps$.

\subsubsection{The adjoint equation}
We next express the minimum in~\eqref{energy} in terms of solutions of the adjoint equation. For the corresponding variational formulas in the continuum, see~\cite[(2.4), (2.6) and~(2.9)]{ABK}.

We denote by $\Acal^*(U)$ the space of functions $h:U\to\R$ satisfying the adjoint equation
$$
\nabla_U^*\a_U^t\nabla h=0\quad\text{in }U^\circ\,.
$$
For $p,q\in\R^d$, we define
\begin{align}
\label{Jdef}
J^*(U,p,q)=\sup_{h\in\Acal^*(U)}
\left\{-\tfrac12\langle\nabla h,\s\nabla h\rangle_U
-\langle p,\a_U^t\nabla h\rangle_U+\langle q,\nabla h\rangle_U\right\}.
\end{align}
For the minimizer $Z_P=(p+\nabla u,\g)$ in~\eqref{energy} and the function $\psi$ in~\eqref{psi}, we set $v^*(x)=\psi(x)-p\cdot x-u(x)$. Using $\nabla v^*=\nabla\psi-F$, we obtain
$$
\a_U^t\nabla v^*=\g-(\s F+\k_U\nabla\psi)\,,\quad
\s\nabla v^*=\g-\a_U F\,.
$$
By~\eqref{euler} and $\nabla_U^*\g=0$ in $U^\circ$, we have $v^*\in\Acal^*(U)$. For $h\in\Acal^*(U)$, we have
\begin{align*}
\langle\s\nabla v^*,\nabla h\rangle_U
&=\langle\g,\nabla h\rangle_U-\langle F,\a_U^t\nabla h\rangle_U\\
&=\langle q,\nabla h\rangle_U-\langle p,\a_U^t\nabla h\rangle_U\,,
\end{align*}
since $\g-q\in\Lsolo(U)$ and $\langle\nabla u,\a_U^t\nabla h\rangle_U=\langle u,\nabla_U^*\a_U^t\nabla h\rangle_U=0$. Completing the square, we may therefore write the expression in braces in~\eqref{Jdef} as
$$
\tfrac12\langle\nabla v^*,\s\nabla v^*\rangle_U
-\tfrac12\langle\nabla(h-v^*),\s\nabla(h-v^*)\rangle_U\,.
$$
Since $\s$ is positive definite and $U$ is connected, $v^*$ is the unique maximizer up to an additive constant. By antisymmetry of $\k_U$ and orthogonality of $\g-q$ to all gradients, we have
$$
\langle F,\s\nabla\psi\rangle_U=\langle F,\g-\k_U F\rangle_U
=\langle F,q\rangle_U=p\cdot q\,.
$$
Expanding the squared norm of $\s^{1/2}(\nabla\psi-F)$, we conclude that
\begin{align}
\label{Jid}
J^*(U,p,q)=\tfrac12\langle\nabla v^*,\s\nabla v^*\rangle_U
=\tfrac12P\cdot\bfA(U)P-p\cdot q\,.
\end{align}

\subsubsection{Subadditivity}
Let $\mathcal{Q}$ be a rectangular partition of $U$. We restrict $\s$ and the plaquette coefficients to each rectangular cell $Q\in\mathcal{Q}$. We define $\k_U$ and $\k_Q$ by~\eqref{stream} with the weights $w_U$ and $w_Q$, respectively. By additivity of the plaquette weights, for all edge fields $F,F'$ on $U$ we have
$$
|U|\langle F',\k_U F\rangle_U
=\sum_{Q\in\mathcal{Q}}|Q|\langle F'|_Q,\k_Q(F|_Q)\rangle_Q\,.
$$
Taking $F'$ to be the indicator of an edge $e$, we obtain
\begin{align}
\label{eq:stream.partition}
w_U(e)(\k_U F)(e)
=\sum_{\substack{Q\in\mathcal{Q}\\e\subset Q}}
w_Q(e)\big(\k_Q(F|_Q)\big)(e)\,.
\end{align}
For fixed $P=(p,q)$, we write $(F_U,\g_U)$ for the minimizer in~\eqref{energy} and $u_U,\psi_U$ for the corresponding potentials. We set
$$
Y_U=T_U(F_U,\g_U)=(\s^{1/2}F_U,\s^{1/2}\nabla\psi_U)\,.
$$
We use the same notation on each $Q\in\mathcal{Q}$. In inner products and norms on $Q$, we restrict fields on $U$ to $Q$.

\begin{proposition}[Subadditivity]\label{gluing}
For every rectangular partition $\mathcal{Q}$ of $U$ and every $P\in\R^{2d}$, we have
\begin{align}
\label{strict}
P\cdot\left(\sum_{Q\in\mathcal{Q}}\frac{|Q|}{|U|}\bfA(Q)-\bfA(U)\right)P
=\sum_{Q\in\mathcal{Q}}\frac{|Q|}{|U|}\|Y_Q-Y_U\|_Q^2\,.
\end{align}
\end{proposition}

\begin{proof}
Every vertex shared by two distinct cells of $\mathcal{Q}$ belongs to the boundary of both. Since $u_Q=0$ on $\partial Q$, we may define $\widetilde u$ on $U$ by $\widetilde u|_Q=u_Q$ for each $Q\in\mathcal{Q}$. Then $\widetilde u=0$ on $\partial U$ and $\widetilde F=p+\nabla\widetilde u$ agrees with $F_Q$ on every $Q\in\mathcal{Q}$. For each edge $e$ of $U$, we set
$$
\widetilde\g(e)=\frac1{w_U(e)}
\sum_{\substack{Q\in\mathcal{Q}\\e\subset Q}}w_Q(e)\g_Q(e)\,.
$$
By additivity of the edge weights, for every $h:U\to\R$ we have
$$
\langle\widetilde\g-q,\nabla h\rangle_U
=\sum_{Q\in\mathcal{Q}}\frac{|Q|}{|U|}
\langle\g_Q-q,\nabla(h|_Q)\rangle_Q=0\,.
$$
Thus $(\widetilde F,\widetilde\g)$ is admissible in~\eqref{energy}. Since $\s$ is diagonal, by~\eqref{eq:stream.partition} we have
$$
w_U(e)T_U(\widetilde F,\widetilde\g)(e)
=\sum_{\substack{Q\in\mathcal{Q}\\e\subset Q}}w_Q(e)Y_Q(e)\,.
$$
Taking the inner product with $Y_U$ and using the first variation on $U$, we obtain
$$
\sum_{Q\in\mathcal{Q}}\frac{|Q|}{|U|}\langle Y_U,Y_Q\rangle_Q
=\langle Y_U,T_U(\widetilde F,\widetilde\g)\rangle_U
=\|Y_U\|_U^2\,.
$$
Expanding the squares and using additivity of the edge weights, we obtain
$$
\sum_{Q\in\mathcal{Q}}\frac{|Q|}{|U|}\|Y_Q-Y_U\|_Q^2
=\sum_{Q\in\mathcal{Q}}\frac{|Q|}{|U|}\|Y_Q\|_Q^2
-\|Y_U\|_U^2\,.
$$
Applying~\eqref{energy} on $U$ and on each $Q\in\mathcal{Q}$, we obtain~\eqref{strict}.
\end{proof}

In particular, we have
$$
\bfA(U)\le\sum_{Q\in\mathcal{Q}}\frac{|Q|}{|U|}\bfA(Q)\,.
$$
For the corresponding inequality in the continuum, see~\cite[(2.17)]{ABK}.

\begin{lemma}[Invariance of $\s_*^{-1}(U)$]\label{lem:flux.block.invariance}
Let $\ell_U$ be an antisymmetric operator on edge fields such that $\nabla_U^*\ell_U\nabla h=0$ in $U^\circ$ for every $h:U\to\R$. Then $\ell_U\Lpoto(U)\subseteq\Lsolo(U)$ and, for fixed $\s$, the matrix $\s_*^{-1}(U)$ is unchanged when we replace $\k_U$ by $\k_U+\ell_U$.
\end{lemma}

\begin{proof}
For $u,h:U\to\R$ with $u|_{\partial U}=0$, we have
$$
\langle\ell_U\nabla u,\nabla h\rangle_U
=-\langle u,\nabla_U^*\ell_U\nabla h\rangle_U=0\,.
$$
Hence $\ell_U\nabla u\in\Lsolo(U)$. For $P=(0,q)$, the change $\g\mapsto\g+\ell_U\nabla u$ is a bijection of the admissible fluxes for each fixed $F=\nabla u$. Since
$$
\g+\ell_U\nabla u-(\k_U+\ell_U)\nabla u=\g-\k_U\nabla u\,,
$$
the two minima in~\eqref{energy} coincide for every $q$. Since the minimum at $P=(0,q)$ is $\tfrac12 q\cdot\s_*^{-1}(U)q$, we conclude by polarization.
\end{proof}

\subsection{Application to randomly oriented lattices}\label{sec:lines}

We return to the model in~\eqref{rates} and vary the symmetric part of the jump rates while keeping the drift fixed. For $\nu\ge1$, the walk jumps from $x$ to $x\pm e_i$ at rate $(\nu\pm\omega(x,i))/2$. Its generator is
\begin{align}
\label{auxrates}
(\mathcal{L}_{\omega}^\nu h)(x)=\tfrac12\sum_{i=1}^3\sum_{\sigma=\pm1}
(\nu+\sigma\omega(x,i))[h(x+\sigma e_i)-h(x)]\,.
\end{align}
The total jump rate is $3\nu$. When $\nu=1$, we recover~\eqref{rates}. For $d_{\rm fix}\in\{2,3\}$, we first estimate the effective diffusivity for large $\nu$ and then pass to $\nu=1$ in Section~\ref{sec:iteration}.

Since $\tau_{e_i}\phi_i=\phi_i$, by~\eqref{sv} we have
\begin{align}
\label{linesv}
p_{\pm e_i}=\tfrac12(\nu\pm\phi_i)\,,\quad
s_{\pm e_i}=\tfrac\nu2\,,\quad
v_{\pm e_i}=\pm\tfrac12\phi_i\,,\quad \varphi_i=\phi_i\,.
\end{align}
In particular, $\sum_{k\in\mathscr E}v_k=0$ and $\E v_k=0$ for each $k\in\mathscr E$. Thus~\eqref{ds} and~\eqref{ell} hold with $s_*=\nu/2$, and $\s=\nu I$ in~\eqref{divform}.

To check ergodicity of the translations, let $x_m=m(e_1+e_2+e_3)$. If $f,g$ depend only on the orientations of finitely many lines, then for all sufficiently large $m$, $f$ and $\tau_{x_m}g$ depend on the orientations of disjoint sets of lines. By independence and the density of such functions in $L^2(\Pp)$, we obtain
$$
\lim_{m\to\infty}\E[f\,\tau_{x_m}g]=\E f\,\E g
\quad\text{for all }f,g\in L^2(\Pp)\,.
$$
Taking $f=g=\one_A$ for a translation-invariant event $A$, we obtain $\Pp(A)=\Pp(A)^2$. By Section~\ref{sec:ds}, the environment seen from the walk is stationary and ergodic under the annealed law. By~\eqref{Ggen} and~\eqref{linesv}, its generator $G_\nu$ satisfies
\begin{align}
\label{envgen}
G_\nu=-\nu H+\tfrac12\sum_{i=1}^3\phi_i(\tau_{e_i}-\tau_{-e_i})\,,\quad
G_\nu+G_\nu^*=-2\nu H\,.
\end{align}
When $\nu=1$ and $d_{\rm fix}=3$, we recover the decomposition in~\cite[Section~2]{Nguyen}.

For the original walk $(\nu=1)$, we have $p_{e_j}=p_{-e_j}=1/2$ for $j>d_{\rm fix}$. Thus $X_j$ is a square-integrable martingale under $P_\omega$ with respect to $(\mathcal F_t^X)_{t\ge0}$. For $j,\ell>d_{\rm fix}$, its predictable quadratic covariation with $X_\ell$ is
$$
\langle X_j,X_\ell\rangle_t
=\int_0^t\sum_{k\in\mathscr E}k_jk_\ell p_k(\tau_{X(s-)}\omega)\,\mathrm ds
=t\one_{\{j=\ell\}}\,.
$$

\subsubsection{Fourier cutoff}
We now construct a stationary stream matrix for the high-frequency part of the drift.

For $i\le d_{\rm fix}$, the orientations $\omega(z,i)$, $z\in\mathcal U_i$, form an orthonormal family in $L^2(\Pp)$. We represent the \textbf{transverse torus} $\mathbb T^2$ by $\{\theta\in[-\pi,\pi]^3:\theta_i=0\}$ with opposite sides identified. We equip it with the normalized measure $\mathrm d\theta/(2\pi)^2$ in the two remaining variables and write $|\theta|$ for the distance to the origin. For $Z$ in the closed linear span of this family, we define its Fourier transform by
$$
\widehat Z(\theta)=\sum_{z\in\mathcal U_i}\E[Z\omega(z,i)]e^{\mathrm i\theta\cdot z}
\quad\text{in }L^2(\mathbb T^2)\,.
$$
By Fourier inversion and Parseval's identity, we have
\begin{align*}
Z&=\sum_{z\in\mathcal U_i}
\left(\int_{\mathbb T^2}\widehat Z(\theta)e^{-\mathrm i\theta\cdot z}
\frac{\mathrm d\theta}{(2\pi)^2}\right)\omega(z,i)
\quad\text{in }L^2(\Pp)\,,\\
\E Z^2&=\int_{\mathbb T^2}|\widehat Z(\theta)|^2\frac{\mathrm d\theta}{(2\pi)^2}\,.
\end{align*}
Conversely, every $\widehat Z\in L^2(\mathbb T^2)$ satisfying $\widehat Z(-\theta)=\overline{\widehat Z(\theta)}$ is the Fourier transform of a real $Z$ in this subspace. Reindexing the sum and using $(\tau_x\omega)(z,i)=\omega(z+x-x_ie_i,i)$ and $\theta_i=0$, we obtain
$$
\widehat{\tau_x Z}(\theta)=e^{\mathrm i\theta\cdot x}\widehat Z(\theta)\,,\quad
\widehat{\phi_i}(\theta)=1\,.
$$

By independence, the subspaces corresponding to distinct oriented directions are mutually orthogonal. For a \textbf{cutoff length} $R\ge1$, we define the orthogonal projection $P_R$ on their direct sum by $\widehat{P_R Z}(\theta)=\one_{\{|\theta|\le R^{-1}\}}\widehat Z(\theta)$ on each transverse torus. We write $v_i=P_R\phi_i$ for the low-frequency part of the drift in direction $e_i$. In particular, $v_i=0$ for $i>d_{\rm fix}$.

Let $\shom$ be a deterministic positive diagonal $3\times3$ matrix. We set $U_{i,j}=0$ if $i=j$ or $i>d_{\rm fix}$. For $i\le d_{\rm fix}$ and $j\ne i$, we define $U_{i,j}$ by its Fourier transform on the transverse torus corresponding to $e_i$. We set
\begin{align}
\label{fourier}
\widehat U_{i,j}(\theta)
&=\one_{\{|\theta|>R^{-1}\}}
\frac{\shom_{jj}(1-e^{\mathrm i\theta_j})}{\sum_{\ell\ne i}\shom_{\ell\ell}|1-e^{\mathrm i\theta_\ell}|^2}
\quad\text{for }i\le d_{\rm fix},\ j\ne i,\\
\k_{R,ij}&=2(U_{j,i}-U_{i,j})\quad\text{for }1\le i,j\le3.\notag
\end{align}
Here the denominator is the Fourier multiplier of $2H_{\shom}$, where $H_{\shom}=\tfrac12\nabla^*\shom\nabla$ on $L^2(\Pp)$. We take the quotient to be zero at $\theta=0$. Using $2|t|/\pi\le|1-e^{\mathrm i t}|\le|t|$ for $|t|\le\pi$, we obtain for $i\le d_{\rm fix}$ and $|\theta|>R^{-1}$
$$
\sum_{j\ne i}\frac{|\widehat U_{i,j}(\theta)|^2}{\shom_{jj}}
=\frac1{\sum_{\ell\ne i}\shom_{\ell\ell}|1-e^{\mathrm i\theta_\ell}|^2}
\asymp|\theta|^{-2}\,,
$$
where the constants depend only on $\shom$. Thus $U_{i,j}\in L^2(\Pp)$ for each $R$. Without the cutoff, the integral on the transverse torus would diverge logarithmically at the origin.

We write $\k_R$ and $\k_{R,U}$ for the stream matrices on $\Z^3$ and $U$, respectively, with plaquette coefficients $\k_{R,ij}(\tau_x\omega)$. Since $\theta_i=0$ on the transverse torus corresponding to $e_i$, we have $\nabla_i U_{i,j}=\nabla_i v_i=0$. In particular, $\nabla_j^*U_{j,i}=0$. The Fourier multiplier of $\nabla_j^*$ is $e^{-\mathrm i\theta_j}-1$. Using $(e^{-\mathrm i\theta_j}-1)(1-e^{\mathrm i\theta_j})=-|1-e^{\mathrm i\theta_j}|^2$ in~\eqref{fourier}, we obtain
$$
\sum_{j=1}^3(\k_{R,ij}-\tau_{-e_j}\k_{R,ij})
=2\sum_{j\ne i}\nabla_j^*U_{i,j}=-2(\phi_i-v_i)\,.
$$
By~\eqref{eq:stream.neighbor}, antisymmetry and $\tau_{e_i}(\phi_i-v_i)=\phi_i-v_i$, the coefficients of $h(x\pm e_i)$ in $(\nabla^*\k_R\nabla h)(x)$ are $\mp(\phi_i-v_i)(\tau_x\omega)$. Taking also $h(x)=x_i$, we obtain
\begin{align}
\label{rep}
(\nabla^*\k_R\nabla h)(x)
&=-\sum_{i=1}^3(\phi_i-v_i)(\tau_x\omega)[h(x+e_i)-h(x-e_i)]\,,\\
(\nabla^*\k_R e_i)(x)&=-2(\phi_i-v_i)(\tau_x\omega)\,.\notag
\end{align}
Combining~\eqref{auxrates} and~\eqref{rep}, we obtain
\begin{align}
\label{cutgen}
(\mathcal{L}_{\omega}^\nu h)(x)
=-\tfrac12\big(\nabla^*(\nu I+\k_R)\nabla h\big)(x)
+\tfrac12\sum_{i=1}^3v_i(\tau_x\omega)[h(x+e_i)-h(x-e_i)]\,.
\end{align}
For fixed $R$ and $\shom$, these identities hold almost surely for all $x\in\Z^3$. At $x\in U^\circ$, we may replace $\nabla^*,\k_R$ by $\nabla_U^*,\k_{R,U}$. For a stationary field $h(x,\omega)=h(0,\tau_x\omega)$, we evaluate them at the origin.

\subsubsection{The mean coarse-grained matrix}
For a rectangular cell $U\subseteq\Z^3$, we take $\s=\nu I$ and $\k_U=\k_{R,U}$ in~\eqref{energy}. We write $\bfA_R(U)$ for the corresponding coarse-grained matrix and $\bmat_R(U)$ and $\s_{R,*}^{-1}(U)$ for its upper left and lower right blocks, respectively. We omit the subscript $R$ when the cutoff is fixed.

Taking the constant pair $(F,\g)=P=(p,q)$ in~\eqref{energy}, we obtain
$$
0\le P\cdot\bfA_R(U)P\le\nu|p|^2+\nu^{-1}\|q-\k_{R,U}p\|_U^2\,.
$$
The right-hand side is integrable by~\eqref{stream} and~\eqref{fourier}. By polarization, each entry of $\bfA_R(U)$ is integrable. For an integer $R\ge1$, we set $D_R=\{0,\ldots,R\}^3$ and $\bar{\bmat}_R=\E[\bmat_R(D_R)]$. We leave the dependence of $\bar{\bmat}_R$ on $\shom$ implicit.

We now show that $\E[\s_{R,*}^{-1}(D_R)]$ is independent of $\shom$ in~\eqref{fourier}. We can then choose $\shom$ to be its inverse.

\begin{proposition}\label{line}
Fix $\nu\ge1$ and an integer $R\ge1$. For any two choices of $\shom$ in~\eqref{fourier}, the corresponding matrices $\s_{R,*}^{-1}(U)$ agree almost surely on every rectangular cell $U$. For $j>d_{\rm fix}$, we have $\s_{R,*}^{-1}(U)e_j=\nu^{-1}e_j$.

There exists $\bar s_{R,*}\ge\nu$ such that, with $\shom_R=\diag(\bar s_{R,*}I_{d_{\rm fix}},\nu I_{3-d_{\rm fix}})$, we have for every choice of $\shom$ in~\eqref{fourier}
\begin{align}
\label{canon}
\E[\bfA_R(D_R)]=\diag(\bar{\bmat}_R,\shom_R^{-1})\,,\quad \bar{\bmat}_R\ge\shom_R\,.
\end{align}
\end{proposition}

\begin{proof}
\emph{Step 1. Invariance of $\s_{R,*}^{-1}(U)$.}
The functions $v_i=P_R\phi_i$ do not depend on $\shom$. Subtracting~\eqref{rep} for the two choices of $\shom$, we find that the difference $\ell_U$ of the stream matrices satisfies $\nabla_U^*\ell_U\nabla h=0$ in $U^\circ$ for every $h:U\to\R$. Since there are countably many rectangular cells, we obtain the first assertion by Lemma~\ref{lem:flux.block.invariance}.

Taking $p=0$ in~\eqref{Jdef} and~\eqref{Jid} and completing the square, we obtain
\begin{align}
\label{eq:flux.variational}
q\cdot\s_{R,*}^{-1}(U)q
&=\sup_{h\in\Acal^*(U)}\{2q\cdot\langle\nabla h\rangle_U-\nu\|\nabla h\|_U^2\}\notag\\
&=\nu^{-1}|q|^2-\nu\inf_{h\in\Acal^*(U)}\|\nabla h-\nu^{-1}q\|_U^2\,.
\end{align}
By~\eqref{energy} and~\eqref{eq:flux.variational}, we have $0<\s_{R,*}^{-1}(U)\le\nu^{-1}I$. For $j>d_{\rm fix}$, we have $\phi_j=v_j=0$. Thus, by~\eqref{rep}, $\nabla_U^*(\nu I-\k_{R,U})e_j=0$ in $U^\circ$. Hence $h(x)=x_j/\nu$ belongs to $\Acal^*(U)$ and the infimum vanishes for $q=e_j$. Since $\nu^{-1}I-\s_{R,*}^{-1}(U)$ is positive semidefinite, we obtain $\s_{R,*}^{-1}(U)e_j=\nu^{-1}e_j$.

\emph{Step 2. Symmetries of the cube.}
Let $U=D_R$ and let $\rho$ be an affine symmetry of $U$ with linear part $O$, where $Oe_i=\varepsilon_i e_{\sigma(i)}$, $\varepsilon_i\in\{-1,1\}$ and $\sigma$ is a permutation preserving the set of oriented directions. The environment $\omega^\rho(x,i)=\varepsilon_i\omega(\rho(x),\sigma(i))$ has law $\Pp$, since we permute the lines and change the signs of independent symmetric variables. For $i\le d_{\rm fix}$, by Fourier inversion we have in $L^2(\Pp)$
$$
v_i(\tau_x\omega)=\sum_{z\in\mathcal U_i}
\left(\int_{|\theta|\le R^{-1}}e^{-\mathrm i\theta\cdot z}\frac{\mathrm d\theta}{(2\pi)^2}\right)\omega(x+z,i)\,.
$$
Since $O\mathcal U_i=\mathcal U_{\sigma(i)}$ and $|O\theta|=|\theta|$, changing variables from $(z,\theta)$ to $(Oz,O\theta)$, we obtain
$$
(\phi_i-v_i)(\tau_x\omega^\rho)
=\varepsilon_i(\phi_{\sigma(i)}-v_{\sigma(i)})(\tau_{\rho(x)}\omega)\,.
$$
For $i>d_{\rm fix}$ both sides vanish. Using $\rho(x\pm e_i)=\rho(x)\pm\varepsilon_i e_{\sigma(i)}$ in~\eqref{rep}, we obtain for $x\in U^\circ$
$$
\big(\nabla_U^*(\nu I-\k_{R,U}(\omega^\rho))\nabla(h\circ\rho)\big)(x)
=\big(\nabla_U^*(\nu I-\k_{R,U}(\omega))\nabla h\big)(\rho(x))\,.
$$
Thus $h\mapsto h\circ\rho$ is a bijection between the spaces of solutions of the adjoint equation in $\omega$ and $\omega^\rho$.

For each edge $(x,i)\subset U$, we have
$$
\nabla_i(h\circ\rho)(x)=\varepsilon_i\nabla_{\sigma(i)}h
\big(\rho(x)+\tfrac{\varepsilon_i-1}{2}e_{\sigma(i)}\big)\,.
$$
Since $\rho$ preserves the weights in~\eqref{weights}, we obtain
$$
\|\nabla(h\circ\rho)\|_U=\|\nabla h\|_U\,,\quad
\langle\nabla(h\circ\rho)\rangle_U=O^t\langle\nabla h\rangle_U\,.
$$
Changing variables in~\eqref{eq:flux.variational} and taking expectations, we obtain
$$
q\cdot\E[\s_{R,*}^{-1}(D_R)]q
=(Oq)\cdot\E[\s_{R,*}^{-1}(D_R)](Oq)\,.
$$
Taking reflections in each direction, we find that the off-diagonal entries vanish. Interchanging any two oriented directions, we find that the corresponding diagonal entries coincide. By Step~1, their common value belongs to $(0,\nu^{-1}]$ and is independent of $\shom$. Denoting its reciprocal by $\bar s_{R,*}$ and using Step~1 for the free directions, we obtain $\E[\s_{R,*}^{-1}(D_R)]=\shom_R^{-1}$.

\emph{Step 3. The remaining blocks.}
Under $\omega\mapsto-\omega$, the law $\Pp$ is unchanged and $\k_{R,U}$ changes sign for every rectangular cell $U$. Replacing $\g$ by $-\g$ in~\eqref{energy}, we obtain
$$
(p,q)\cdot\bfA_R(U;-\omega)(p,q)=(p,-q)\cdot\bfA_R(U;\omega)(p,-q)\,.
$$
Taking expectations, we conclude that the off-diagonal blocks of $\E[\bfA_R(U)]$ vanish. Finally, by~\eqref{Jid} and Step~2,
$$
0\le 2\E J^*(D_R,p,\shom_R p)=p\cdot(\bar{\bmat}_R-\shom_R)p\,.
$$
Since $p\in\R^3$ is arbitrary, we conclude that $\bar{\bmat}_R\ge\shom_R$.
\end{proof}

We call $\bar s_{R,*}$ the \textbf{effective diffusivity} in the oriented directions at cutoff length $R$. When $d_{\rm fix}=3$, we omit the second block in the definition of $\shom_R$.

For a positive diagonal $d\times d$ matrix $\shom$, we write $\bfA_1$ for the reference matrix and $c=(p,q)\in\R^{2d}$ for the normalized data corresponding to $P$ in~\eqref{energy}. For the model in~\eqref{auxrates}, we take $\shom=\shom_R$ in~\eqref{fourier} unless otherwise specified. With this choice we define the trace difference $\delta_R$ by
\begin{align}
\label{delta}
\bfA_1&=\diag(\shom,\shom^{-1})\,,\quad
P=\bfA_1^{-1/2}c=(\shom^{-1/2}p,\shom^{1/2}q)\,,\notag\\
\delta_R&=\tr\big(\bfA_1^{-1/2}\E[\bfA_R(D_R)]\bfA_1^{-1/2}-I\big)
=\tr\big(\shom^{-1/2}\bar{\bmat}_R\shom^{-1/2}-I\big)\ge0\,.
\end{align}
By~\eqref{canon}, $\delta_R$ is the sum of the relative errors in the three lower bounds $(\bar{\bmat}_R)_{ii}\ge(\shom_R)_{ii}$. When comparing cutoffs $R\le L$, we may keep $\shom=\shom_R$ in both Fourier multipliers. By Proposition~\ref{line}, we still have $\E[\s_{L,*}^{-1}(D_L)]=\shom_L^{-1}$.

\section{Moment and concentration estimates}\label{sec:moments}

To compare the coarse-grained matrices at different cutoff lengths, we consider joint moments of the fields $Y_U$ at cutoff $R$ and linear forms in the random variables $\omega(z,i)$ with Fourier support in $|\theta|\le R^{-1}$. By~\eqref{fourier} and Parseval's identity, each such linear form is uncorrelated with every plaquette coefficient at cutoff $R$. For Rademacher random variables, however, zero covariance alone does not ensure independence. In Proposition~\ref{joint} we estimate the error in these joint moments when we replace the vector of linear forms by a centered Gaussian vector with the same covariance matrix, independent of the orientations. In Proposition~\ref{concen} we combine this comparison with Lemma~\ref{lem:line.restriction} to prove concentration of averages over rectangles.

\subsection{Fourier estimates and moment bounds}\label{sec:fourier.estimates}

In this section we consider the model in~\eqref{auxrates} with $d_{\rm fix}\in\{2,3\}$ and
$$
\shom=\diag(\bar s I_{d_{\rm fix}},\nu I_{3-d_{\rm fix}})\,,\quad
\bar s\ge\nu\ge1\,.
$$
We allow $\shom$ in~\eqref{fourier} to differ from $\shom_R$ in Proposition~\ref{line}. For fixed $c_0,C_0>0$, we consider dyadic lengths $R$ satisfying
\begin{align}
\label{range}
c_0\bar s^{3/2}\le 1+\log R\le C_0\sqrt{\nu}\,\bar s^{3/2}
&\quad\text{when }d_{\rm fix}=2\,,\\
c_0\bar s^{3/2}\le 1+\log R\le C_0\bar s^2 &\quad\text{when }d_{\rm fix}=3\,.\notag
\end{align}
The constants in the estimates may depend on $c_0$ and $C_0$.

For each dyadic length $\rho$, we define $U_{i,j}^{(\rho)}$ and $\k_{ij}^{(\rho)}$ by replacing the indicator in~\eqref{fourier} by
$$
\one_{\{|\theta|>1\}}\quad\text{when }\rho=1\,,\quad
\one_{\{\rho^{-1}<|\theta|\le2\rho^{-1}\}}\quad\text{when }\rho\ge2\,.
$$
We call the corresponding set of frequencies the \textbf{Fourier band} associated with $\rho$. Thus $\k_{R,ij}=\sum_{\rho\le R}\k_{ij}^{(\rho)}$, where we sum over dyadic lengths. We claim that
\begin{align}
\label{varband}
\E|\k_{12}^{(\rho)}|^2&\le C\sqrt{\bar s/\nu}\,,\quad
\E\big[|\k_{13}^{(\rho)}|^2+|\k_{23}^{(\rho)}|^2\big]\le C\sqrt{\nu/\bar s}
\quad\text{when }d_{\rm fix}=2\,,\\
\E|\k_{ij}^{(\rho)}|^2&\le C
\quad\text{when }d_{\rm fix}=3\text{ and }1\le i<j\le3\,.\notag
\end{align}

Fix $i\le d_{\rm fix}$ and let $\{i,j,\ell\}=\{1,2,3\}$. We write $a_j=\shom_{jj}$ and $a_\ell=\shom_{\ell\ell}$ and set $\theta_j=r\cos t$, $\theta_\ell=r\sin t$. Using Parseval's identity,~\eqref{fourier} and the bounds $2|u|/\pi\le|1-e^{\mathrm i u}|\le|u|$ for $|u|\le\pi$, we obtain
$$
\E|U_{i,j}^{(\rho)}|^2
\le C\int_0^{2\pi}\frac{a_j^2\cos^2t}{(a_j\cos^2t+a_\ell\sin^2t)^2}\,\mathrm dt
\le C\sqrt{a_j/a_\ell}\,.
$$
Indeed, we bound the radial integral by $\int_{\rho^{-1}}^{2\rho^{-1}}\mathrm dr/r$ when $\rho\ge2$ and by $\int_1^{\sqrt2\pi}\mathrm dr/r$ when $\rho=1$. For the angular integral, we use the identity
$$
\int_0^{2\pi}\frac{\mathrm dt}{a_j\cos^2t+a_\ell\sin^2t}
=4\int_0^\infty\frac{\mathrm du}{a_j+a_\ell u^2}
=\frac{2\pi}{\sqrt{a_ja_\ell}}\,.
$$
Differentiating with respect to $a_j$ and multiplying by $-a_j^2$, we find that the angular integral equals $\pi\sqrt{a_j/a_\ell}$. By independence of the orientations of lines parallel to different axes, we have
$$
\E|\k_{ij}^{(\rho)}|^2
=4\big(\E|U_{j,i}^{(\rho)}|^2+\E|U_{i,j}^{(\rho)}|^2\big)
\quad\text{for }1\le i<j\le3\,.
$$
Substituting the diagonal entries of $\shom$ and recalling that $U_{i,j}^{(\rho)}=0$ for $i>d_{\rm fix}$, we obtain~\eqref{varband}.

By Parseval's identity, the contributions from distinct Fourier bands are orthogonal in $L^2(\Pp)$. Summing~\eqref{varband} over the $1+\log_2R$ bands and using~\eqref{range}, we obtain
\begin{align}
\label{eq:plaquette.variance}
\E|\k_{R,ij}|^2=\sum_{\rho\le R}\E|\k_{ij}^{(\rho)}|^2
\le C\bar s\min\{\shom_{ii},\shom_{jj}\}
\quad\text{for }1\le i<j\le3\,.
\end{align}
Indeed, when $d_{\rm fix}=2$, we have $1+\log_2R\le C\sqrt\nu\,\bar s^{3/2}$. Multiplying the two bounds in~\eqref{varband} by this quantity, we obtain $C\bar s^2$ and $C\nu\bar s$, respectively. When $d_{\rm fix}=3$, we obtain $C\bar s^2$ for all three pairs.

\subsubsection{Linear forms}

We enumerate the random variables $\omega(z,i)$, $z\in\mathcal U_i$, $1\le i\le d_{\rm fix}$, by $(\xi_b)_{b\ge1}$. For the following estimates we only require that the random variables $\xi_b$ be independent, centered and bounded in absolute value by one. For real square-summable sequences $(a_b)_b$ and $(c_b)_b$, we set
$$
Z=\sum_ba_b\xi_b\,,\quad W=\sum_bc_b\xi_b\,,\quad
v=\left(\sum_ba_b^2\right)^{1/2}\,.
$$
Both series converge in $L^2(\Pp)$. We have
\begin{align}
\label{signmom}
\E e^{tZ}&\le e^{t^2v^2/2}\quad\text{for }t\in\R\,,\notag\\
\|Z\|_k&\le Cv\sqrt{k}\quad\text{for }k\ge2\,,\\
\E[Z^2W^2]&\le Cv^2\sum_bc_b^2\,.\notag
\end{align}
By convexity and centering, $\E e^{t\xi_b}\le\cosh t\le e^{t^2/2}$. Using independence for finite sums and applying Fatou's lemma along an almost surely convergent subsequence, we obtain the first bound in~\eqref{signmom}. When $v=0$, we have $Z=0$ almost surely. When $v>0$, applying the exponential Markov inequality with $t=\pm u/v^2$, we obtain
$$
\Pp(|Z|\ge u)\le2e^{-u^2/(2v^2)}\quad\text{for }u>0\,.
$$
Integrating this bound and using $u^{k-2}e^{-u^2/(4v^2)}\le(2kv^2)^{(k-2)/2}$ for $u>0$, we obtain
$$
\E|Z|^k\le 2k\int_0^\infty u^{k-1}e^{-u^2/(2v^2)}\,\mathrm du
\le (Cv\sqrt{k})^k\quad\text{for }k\ge2\,.
$$
Applying the Cauchy--Schwarz inequality and the fourth moment bound to $Z$ and $W$, we obtain the last inequality in~\eqref{signmom}. When the $\xi_b$ are Rademacher random variables, we have $\E Z^2=v^2$.

Let $Z_1,\ldots,Z_J$ be linear forms in the random variables $\xi_b$ such that the sum of the squared coefficients of each form is at most $v^2$. Taking $r=k+\log J$ and using $J^{1/r}\le e$, we obtain
\begin{align}
\label{eq:line.max}
\left\|\max_{1\le j\le J}|Z_j|\right\|_k
\le\left(\sum_{j=1}^J\|Z_j\|_r^r\right)^{1/r}
\le Cv\sqrt{k+\log J}\quad\text{for }k\ge2\,.
\end{align}

\subsubsection{Bounds on the plaquette coefficients and the minimum energy}

Let $U\subseteq\Z^d$ be a rectangular cell and let $F$ be an edge field on $U$. Testing~\eqref{stream} against the indicator of an edge $e\subset U$, we obtain
$$
w_U(e)|(\k_U F)(e)|
\le\tfrac14\sum_{f\supset e}w_U(f)|\k(f)|\sum_{e'\subset f}|F(e')|\,,
$$
where we sum over the plaquettes in $U$ containing $e$. By~\eqref{weights}, $\sum_{f\supset e}w_U(f)=2(d-1)w_U(e)$. Applying the Cauchy--Schwarz inequality and summing over the edges of $U$, we obtain
\begin{align}
\label{eq:stream.local.bound}
\|\k_U F\|_U^2
&\le\frac C{|U|}\sum_{f\subset U}w_U(f)|\k(f)|^2\sum_{e\subset f}|F(e)|^2\,,\quad
\|\k_U\|_{\rm op}\le C\max_{f\subset U}|\k(f)|\,.
\end{align}
Here $C$ depends only on $d$. For the second inequality, we bound $|\k(f)|$ by its maximum and sum the weights over the plaquettes containing each edge.

We now return to the model in~\eqref{auxrates} with $U\subseteq\Z^3$. We fix the cutoff length $R$ and write $\k_U$ and $\bfA(U)$ for $\k_{R,U}$ and $\bfA_R(U)$, respectively. For deterministic normalized data $c=(p,q)\in\R^6$ and $P=\bfA_1^{-1/2}c$ as in~\eqref{delta}, we have
\begin{align}
\label{rough}
\|P\cdot\bfA(U)P\|_k&\le Ck\bar s|c|^2\,,\quad
\left\|\max_{f\subset U}|\k(f)|\right\|_k
\le C\bar s\sqrt{k+\log(2+|U|)}\quad\text{for }k\ge2\,.
\end{align}
Indeed, taking the constant pair $(F,\g)=P$ in~\eqref{energy}, we obtain
$$
P\cdot\bfA(U)P\le\nu|\shom^{-1/2}p|^2+
\nu^{-1}\|\shom^{1/2}q-\k_U\shom^{-1/2}p\|_U^2\,.
$$
For each plaquette $f=(x,i,j)\subset U$, by~\eqref{eq:plaquette.variance} and~\eqref{signmom} we have
$$
\|\k(f)\|_{2k}^2\left(\frac{p_i^2}{\shom_{ii}}+\frac{p_j^2}{\shom_{jj}}\right)
\le Ck\bar s(p_i^2+p_j^2)\,.
$$
Applying Minkowski's inequality in~\eqref{eq:stream.local.bound} and summing the weights separately for each pair $i<j$, we obtain
$$
\big\|\|\k_U\shom^{-1/2}p\|_U^2\big\|_k
\le\frac{Ck\bar s}{|U|}\sum_{i<j}(p_i^2+p_j^2)
\sum_{x:\,(x,i,j)\subset U}w_U(x,i,j)
\le Ck\bar s|p|^2\,.
$$
Since $I\le\nu I\le\shom\le\bar s I$, we obtain the first bound in~\eqref{rough}. By~\eqref{eq:plaquette.variance}, we have $\E|\k(f)|^2\le C\bar s^2$ for every plaquette $f$. Since $U$ contains at most $C|U|$ plaquettes, we obtain the second bound in~\eqref{rough} by applying~\eqref{eq:line.max} with $v=C\bar s$.

Both bounds in~\eqref{rough} remain valid if, in each linear form $\k(f)$, we set any deterministic subset of its coefficients equal to zero. Indeed, this can only decrease the sum of the squared coefficients.
\subsection{Comparison of joint moments}\label{sec:joint}

We consider rectangular cells $U$ in $\Z^d$ with $\s=\nu I$ and a deterministic diagonal matrix $\nu I\le\shom\le\bar s I$, where $\nu\ge1$. Let $\xi=(\xi_b)_{b\ge1}$ be a sequence of independent random variables with a common symmetric law on $[-1,1]$ and variance $\varsigma^2>0$. For each plaquette $f$, we assume that
$$
\k(f)=\sum_b\partial_b\k(f)\,\xi_b\,,\quad
\sum_b|\partial_b\k(f)|^2<\infty\,,
$$
where $\partial_b\k(f)$ is the deterministic coefficient of $\xi_b$. We write $\partial_b\k_U$ for the operator in~\eqref{stream} with plaquette coefficients $\partial_b\k(f)$. For the transformation $T_U$ in~\eqref{energy}, we have
$$
T_U(F,\g)=\left(I+\sum_b\xi_bL_b\right)(\sqrt\nu F,\nu^{-1/2}\g)\,,\quad
L_b=\begin{pmatrix}0&0\\-\nu^{-1}\partial_b\k_U&0\end{pmatrix}\,.
$$
In particular, $L_bL_{b'}=0$ for all $b,b'$. We assume that for every pair $z$ of edge fields on $U$,
\begin{align}
\label{Lb}
\sum_b\big(\|L_bz\|_U^2+\|L_b^tz\|_U^2\big)\le C\bar s^C\|z\|_U^2\,,
\end{align}
where $C$ is independent of $U$ and the transpose is taken with respect to $\langle\cdot,\cdot\rangle_U$.

For the model in~\eqref{auxrates}, the $\xi_b$ are Rademacher random variables, so by~\eqref{eq:plaquette.variance} we have $\sum_b|\partial_b\k(f)|^2=\E|\k(f)|^2\le C\bar s^2$. Applying~\eqref{eq:stream.local.bound} to $\partial_b\k_U$, summing over $b$ and using $(\partial_b\k_U)^t=-\partial_b\k_U$, we obtain~\eqref{Lb}.

We write $Y_U(c)$ for the field $Y_U$ defined before Proposition~\ref{gluing} with $P=\bfA_1^{-1/2}c$ as in~\eqref{delta}. For deterministic cells $U_j$ and data $c_j\in\R^{2d}$, we consider a finite direct sum
$$
Y=\bigoplus_jY_{U_j}(c_j)\,,\quad \sum_j|c_j|^2\le1\,.
$$
The cells may coincide. We take the sum of the inner products on the cells and let $L_b$ act separately on each component. We may adjoin a constant component $1$ to $Y$, extending $L_b$ by zero on this component. We omit the subscripts on the resulting inner product and norm. By summing over the cells, we obtain~\eqref{Lb} on the direct sum.

We consider random variables of the form
\begin{align}
\label{eq:cell.quadratic}
O=\langle Y,BY\rangle\,,\quad B=B^t\,,\quad \|B\|_{\rm op}\le1\,,
\end{align}
where $B$ is deterministic. By adjoining the constant component $1$, we may include constants of absolute value at most one and linear functionals of norm at most one. By polarization of~\eqref{energy}, we have
$$
c\cdot\bfA_1^{-1/2}\bfA(U)\bfA_1^{-1/2}c'
=\langle Y_U(c),Y_U(c')\rangle_U\,.
$$
For $|c|,|c'|\le1$, we take $Y=2^{-1/2}(Y_U(c),Y_U(c'))$ and let $B$ interchange the two components. In particular, we can write each entry of $\bfA_1^{-1/2}\bfA(U)\bfA_1^{-1/2}$ in the form~\eqref{eq:cell.quadratic}.

Let $\zeta$ be a finite vector of linear forms $\zeta_\ell=\sum_ba_{\ell b}\xi_b$ with real square-summable coefficients. Let $\gamma$ be a centered Gaussian vector independent of $\xi$ with
$$
\E[\gamma_\ell\gamma_j]=\E[\zeta_\ell\zeta_j]=\varsigma^2\sum_b a_{\ell b}a_{jb}\,.
$$

\begin{proposition}[Comparison of joint moments]\label{joint}
Let $n\ge1$ and $m\ge0$ be integers and let $O_1,\ldots,O_n$ be of the form~\eqref{eq:cell.quadratic}. Assume~\eqref{Lb} and suppose that for some $R\ge1$,
\begin{align}
\label{eq:joint.forms}
\sum_ba_{\ell b}^2\le1\,,\quad
\sup_b|a_{\ell b}|\le C\bar s^C/R\,,\quad
\E[\zeta_\ell\k(f)]=0
\end{align}
for every $\ell$ and every plaquette $f$ in the cells defining $O_1,\ldots,O_n$. For every polynomial $Q$ of degree at most $m$ such that the sum of the absolute values of its coefficients is at most one, we have
\begin{align}
\label{replace}
\left|\E\left[\left(\prod_{j=1}^nO_j\right)Q(\zeta)\right]
-\E\left[\prod_{j=1}^nO_j\right]\E Q(\gamma)\right|
\le (C(n+m+1)\bar s)^{C(n+m+1)}R^{-1/(n+1)}\,.
\end{align}
When each $O_j$ is an entry of a normalized matrix $\bfA_1^{-1/2}\bfA(U)\bfA_1^{-1/2}$, we may replace $R^{-1/(n+1)}$ by $R^{-1}$.
\end{proposition}

\begin{proof}
We first prove~\eqref{replace} with $R^{-1}$ for products of minimum energies. We then approximate each quadratic form by a difference quotient of minimum energies. The constants below depend only on $d$ and the constants in~\eqref{Lb} and~\eqref{eq:joint.forms}.

\emph{Step 1. Derivatives of the minimum energy.}
We write $\mathcal E=\|Y\|^2$, omitting the factor $1/2$ in~\eqref{energy}. For deterministic $z$ in the direct sum, expanding in an orthonormal basis $(e_j)_j$ and applying Minkowski's inequality and~\eqref{signmom}, we obtain
\begin{align*}
\left\|\left\|\sum_b\xi_bL_bz\right\|^2\right\|_k
&\le\sum_j\left\|\sum_b\xi_b\langle e_j,L_bz\rangle\right\|_{2k}^2
\le Ck\sum_b\|L_bz\|^2
\le Ck\bar s^C\|z\|^2
\quad\text{for }k\ge2\,.
\end{align*}
For the constant fields in~\eqref{energy}, the component of $z$ corresponding to $c_j=(p_j,q_j)$ is $(\sqrt\nu\,\shom^{-1/2}p_j,\nu^{-1/2}\shom^{1/2}q_j)$. Thus $\|z\|^2\le1+\bar s/\nu$, including the possible constant component $1$. By minimality, $\mathcal E\le\|(I+\sum_b\xi_bL_b)z\|^2$, so $\|\mathcal E\|_k\le Ck\bar s^C$ for $k\ge2$.

We write $\xi^b(s)$ for the sequence obtained from $\xi$ by replacing $\xi_b$ by $s\in\R$. We write $\partial_b$ for differentiation in this real argument, so $\partial_b\mathcal E=\frac{\mathrm d}{\mathrm ds}\mathcal E(\xi^b(s))|_{s=\xi_b}$.

Let $\Pi$ be the orthogonal projection onto the direct sum of the spaces $T_{U_j}(\Lpoto(U_j)\times\Lsolo(U_j))$, with zero in the constant component when present. The set of transformed admissible fields is $Y+\operatorname{ran}\Pi$, and by the first variation we have $\Pi Y=0$. When we replace $\xi_b$ by $\xi_b+s$, this set becomes $(I+sL_b)(Y+\operatorname{ran}\Pi)$, since
$$
(I+sL_b)\left(I+\sum_{b'}\xi_{b'}L_{b'}\right)
=I+\sum_{b'}\xi_{b'}L_{b'}+sL_b\,.
$$
We write $\mathcal E_b(s)=\mathcal E(\xi^b(\xi_b+s))$ for the new minimum energy and set
$$
D_s=s(L_b+L_b^t)+s^2L_b^tL_b\,,\quad
A_s=I+\Pi D_s\Pi\quad\text{on }\operatorname{ran}\Pi\,.
$$
Since $(I+sL_b)^{-1}=I-sL_b$, we have
$$
\langle v,A_sv\rangle=\|(I+sL_b)v\|^2
\ge(1+|s|\|L_b\|_{\rm op})^{-2}\|v\|^2
\quad\text{for }v\in\operatorname{ran}\Pi\,.
$$
Minimizing $\|(I+sL_b)(Y+v)\|^2$ over $v\in\operatorname{ran}\Pi$, we obtain $v=-A_s^{-1}\Pi D_sY$ and
\begin{align}
\label{perturb}
\mathcal E_b(s)=\mathcal E+\langle Y,D_sY\rangle
-\langle\Pi D_sY,A_s^{-1}\Pi D_sY\rangle\,.
\end{align}
In particular, $\partial_b\mathcal E=\mathcal E_b'(0)=2\langle Y,L_bY\rangle$.

For $|s|\le2$, by~\eqref{Lb} we have $\|A_s^{-1}\|_{\rm op}\le C\bar s^C$. Differentiating $A_sA_s^{-1}=I$, we obtain
$$
(A_s^{-1})^{(j)}
=-A_s^{-1}\sum_{r=1}^{\min(j,2)}\binom jr\Pi D_s^{(r)}\Pi(A_s^{-1})^{(j-r)}
\quad\text{for }1\le j\le3\,.
$$
By induction, $\|(A_s^{-1})^{(j)}\|_{\rm op}\le C\bar s^C$ for $1\le j\le3$. We also have
$$
\|D_s^{(j)}Y\|\le C\bar s^C(\|L_bY\|+\|L_b^tY\|)
\quad\text{for }0\le j\le2\,.
$$
The second derivative of $\langle Y,D_sY\rangle$ is $2\|L_bY\|^2$ and its third derivative is zero. Taking $v=0$ for the upper bound on $\mathcal E_b(s)$ and differentiating~\eqref{perturb}, we obtain, uniformly for $|s|\le2$,
\begin{align*}
\mathcal E_b(s)&\le C\bar s^C\mathcal E\,,\\
|\mathcal E_b'(s)|&\le C\bar s^C\mathcal E^{1/2}(\|L_bY\|+\|L_b^tY\|)\,,\\
|\mathcal E_b^{(j)}(s)|&\le C\bar s^C(\|L_bY\|^2+\|L_b^tY\|^2)
\quad\text{for }j=2,3\,.
\end{align*}

For a product $F=\prod_{i=1}^n\mathcal E_i$ of minimum energies, we set
$$
F_b^{(j)}=\sup_{|s|\le1}|\partial_b^j F(\xi^b(s))|
\quad\text{for }0\le j\le3\,.
$$
We claim that
\begin{align}
\label{eq:energy.products}
\sup_b &F_b^{(0)}+\left(\sum_b(F_b^{(1)})^2\right)^{1/2}
+\sum_b(F_b^{(2)}+F_b^{(3)})\le(Cn\bar s)^{Cn}F\,,\\
&\|F\|_k\le\prod_{i=1}^n\|\mathcal E_i\|_{kn}
\le(Ckn\bar s)^{Cn}\quad\text{for }k\ge2\,.\notag
\end{align}
For $n=1$, we obtain the first bound by~\eqref{Lb} and $|s-\xi_b|\le2$ for $|s|\le1$. For $n>1$, we apply the product rule. In each term of the second or third derivative, we sum a derivative of order at least two in $\ell^1$ or apply the Cauchy--Schwarz inequality to two first derivatives. We bound the remaining factors in $\ell^\infty$. For the second bound, we apply H\"older's inequality.

\emph{Step 2. Gaussian comparison for products of minimum energies.}
By~\eqref{eq:joint.forms}, for every $\ell$ and every plaquette $f$ in the cells defining $F$, we have
$$
0=\E[\zeta_\ell\k(f)]=\varsigma^2\sum_ba_{\ell b}\partial_b\k(f)\,.
$$
By the Cauchy--Schwarz inequality, the series converges absolutely for each $f$. Since $\varsigma^2>0$ and each direct sum involves only finitely many plaquettes, by~\eqref{stream} we obtain $\sum_ba_{\ell b}L_b=0$ in operator norm. By Step~1 and the product rule, we obtain
\begin{align}
\label{eq:joint.cancellation}
\sum_ba_{\ell b}\partial_b\mathcal E
=2\left\langle Y,\left(\sum_ba_{\ell b}L_b\right)Y\right\rangle=0\,,\quad
\sum_ba_{\ell b}\partial_b F=0\,.
\end{align}

We use a Taylor expansion similar to that in Chatterjee~\cite[Section~2]{Chatterjee}. For $a\in C^3([-1,1])$, expanding $a$ and $a'$ at zero and using the symmetry of the law of $\xi_b$, we obtain
\begin{align*}
|\E[\xi_b a(\xi_b)]-\varsigma^2a'(0)|&\le\tfrac16\E[\xi_b^4]\|a^{(3)}\|_\infty\,,\\
|\E a'(\xi_b)-a'(0)|&\le\tfrac12\varsigma^2\|a^{(3)}\|_\infty\,.
\end{align*}
Since $\varsigma^4\le\E[\xi_b^4]$, we obtain
\begin{align}
\label{ibp}
|\E[\xi_b a(\xi_b)]-\varsigma^2\E a'(\xi_b)|
\le\tfrac23\E[\xi_b^4]\|a^{(3)}\|_\infty\,.
\end{align}

By linearity it suffices to consider a monomial $Q(w)=\prod_{i=1}^r w_{\ell_i}$ with $1\le r\le m$, since the comparison is exact for constants. For $0\le t\le1$, we set
$$
W(t)=\sqrt t\,\zeta+\sqrt{1-t}\,\gamma\,,\quad
W_b(t,s)=W(t)+\sqrt t\,(s-\xi_b)(a_{jb})_j\,.
$$
Thus $W_b(t,s)$ is obtained from $W(t)$ by replacing $\xi_b$ by $s$. Differentiating the polynomial in $\sqrt t$ and $\sqrt{1-t}$ term by term, we obtain for $0<t<1$
\begin{align}
\label{eq:joint.interpolation}
\frac{\mathrm d}{\mathrm dt}\E[FQ(W(t))]
=\frac12\sum_\ell\E\left[
F\partial_\ell Q(W(t))
\left(\frac{\zeta_\ell}{\sqrt t}-\frac{\gamma_\ell}{\sqrt{1-t}}\right)\right]\,.
\end{align}

For the term involving $\zeta_\ell$, we expand $\zeta_\ell=\sum_ba_{\ell b}\xi_b$. Conditionally on $\gamma$ and $(\xi_{b'})_{b'\ne b}$, we apply~\eqref{ibp} to
$$
a(s)=F(\xi^b(s))\partial_\ell Q(W_b(t,s))\,.
$$
By the product rule, we have
$$
a'(\xi_b)=\partial_bF\,\partial_\ell Q(W(t))
+\sqrt t\,F\sum_j a_{jb}\partial_{\ell j}Q(W(t))\,.
$$
After multiplication by $a_{\ell b}$ and summation over $b$, the first term vanishes by~\eqref{eq:joint.cancellation}. Applying Gaussian integration by parts conditionally on $\xi$, we obtain
$$
\frac{\E[\gamma_\ell F\partial_\ell Q(W(t))]}{\sqrt{1-t}}
=\varsigma^2\sum_j\left(\sum_ba_{\ell b}a_{jb}\right)
\E[F\partial_{\ell j}Q(W(t))]\,.
$$
Thus the terms involving the second derivatives of $Q$ cancel in~\eqref{eq:joint.interpolation}. By~\eqref{ibp}, we obtain
\begin{align}
\label{eq:joint.remainder}
\left|\frac{\mathrm d}{\mathrm dt}\E[FQ(W(t))]\right|
\le\frac C{\sqrt t}\sum_{\ell,b}|a_{\ell b}|
\E\sup_{|s|\le1}\left|\partial_s^3\big[F(\xi^b(s))\partial_\ell Q(W_b(t,s))\big]\right|\,.
\end{align}

For countably many random variables, we first sum over $b\le J$, keeping $F$ and $W(t)$ unchanged. As $J\to\infty$, the partial sums for $\zeta_\ell$ converge in $L^2(\Pp)$, and the sums involving the derivatives converge in $L^1$ by~\eqref{eq:energy.products}, the Cauchy--Schwarz inequality and $\sum_ba_{\ell b}^2\le1$. We now estimate the remainder in~\eqref{eq:joint.remainder}.

We set $d_b=\max_{1\le i\le r}|a_{\ell_i b}|$. By~\eqref{eq:joint.forms}, $\sum_b d_b^2\le r$ and $d_b\le\min\{1,C\bar s^C/R\}$. For $|s|\le1$ and $1\le i\le r$, we have
$$
|(W_b(t,s))_{\ell_i}|\le2+|W_{\ell_i}(t)|\,,\quad
|\partial_s(W_b(t,s))_{\ell_i}|=\sqrt t\,|a_{\ell_i b}|\le d_b\,.
$$
Applying the product rule, we obtain
\begin{align*}
&\sum_\ell |a_{\ell b}|\sup_{|s|\le1}
\left|\partial_s^3\big[F(\xi^b(s))\partial_\ell Q(W_b(t,s))\big]\right|\\
&\quad\le Cr^4\prod_{i=1}^r(2+|W_{\ell_i}(t)|)
\sum_{j=0}^3d_b^{4-j}F_b^{(j)}\,.
\end{align*}
Indeed, when $j$ derivatives act on $F$, we differentiate $4-j$ factors of the monomial, with at most $r$ choices at each differentiation. Using the bounds on $d_b$ and the Cauchy--Schwarz inequality, we obtain
\begin{align*}
\sum_b\sum_{j=0}^3d_b^{4-j}F_b^{(j)}
&\le\frac{C\bar s^C}{R}\left(r\sup_bF_b^{(0)}
+\sqrt r\left(\sum_b(F_b^{(1)})^2\right)^{1/2}
+\sum_b(F_b^{(2)}+F_b^{(3)})\right).
\end{align*}
By~\eqref{signmom}, the Gaussian moment bounds and H\"older's inequality, we have
$$
\left\|\prod_{i=1}^r(2+|W_{\ell_i}(t)|)\right\|_2
\le\prod_{i=1}^r(2+\|W_{\ell_i}(t)\|_{2r})\le(C\sqrt r)^r\,.
$$
Combining these estimates with~\eqref{eq:energy.products} and applying the Cauchy--Schwarz inequality in~\eqref{eq:joint.remainder}, we obtain
$$
\left|\frac{\mathrm d}{\mathrm dt}\E[FQ(W(t))]\right|
\le(C(n+m+1)\bar s)^{C(n+m+1)}R^{-1}t^{-1/2}\,.
$$
Integrating over $(0,1)$ and using the independence of $\gamma$ and $\xi$, we obtain~\eqref{replace} with $R^{-1}$ for products of minimum energies. For entries of the normalized matrices, we use the polarization identity
$$
\langle Y_U(c),Y_U(c')\rangle_U
=\|Y_U((c+c')/2)\|_U^2-\|Y_U((c-c')/2)\|_U^2\,.
$$
Since $|(c\pm c')/2|\le1$ for $|c|,|c'|\le1$, we may apply the preceding bound to each of the $2^n$ terms in the expansion of the product.

\emph{Step 3. Quadratic forms in the minimizing fields.}
For $O=\langle Y,BY\rangle$ as in~\eqref{eq:cell.quadratic} and $|h|\le1/4$, we set
$$
\mathcal E(h)=\min_{v\in\operatorname{ran}\Pi}\langle Y+v,(I+hB)(Y+v)\rangle\,.
$$
Since $\|B\|_{\rm op}\le1$, we have $\tfrac34 I\le I+hB\le\tfrac54 I$. We write $Y_h$ for the unique minimizing field in $Y+\operatorname{ran}\Pi$. By the first variation and $\Pi Y=0$, we have
$$
\langle (I+hB)(Y_h-Y),v\rangle=-h\langle BY,v\rangle
\quad\text{for }v\in\operatorname{ran}\Pi\,.
$$
Taking $v=Y_h-Y$ and expanding the energy, we obtain
\begin{align*}
\|Y_h-Y\|&\le\tfrac43|h|\|Y\|\,,\\
\mathcal E(h)-\mathcal E(0)-hO
&=-\langle Y_h-Y,(I+hB)(Y_h-Y)\rangle\,.
\end{align*}
In particular,
$$
\left|\frac{\mathcal E(h)-\mathcal E(0)}h-O\right|
\le C|h|\mathcal E(0)\quad\text{for }0<|h|\le1/4\,.
$$

Setting $S_h=(I+hB)^{1/2}$, we may write $\mathcal E(h)$ as the minimum squared norm on $S_h(Y+\operatorname{ran}\Pi)$. Replacing $\xi_b$ by $\xi_b+s$ amounts to applying $I+sS_hL_bS_h^{-1}$ to this set. Since $S_h$ and $S_h^{-1}$ are uniformly bounded, the operators $S_hL_bS_h^{-1}$ satisfy~\eqref{Lb} and their pairwise products vanish. Moreover,
$$
\sum_ba_{\ell b}S_hL_bS_h^{-1}=0\,,\quad
\mathcal E(h)\le(1+|h|)\mathcal E(0)\,.
$$
We may therefore apply Steps~1 and~2 to any product of perturbed and unperturbed energies.

For each $O_i$, let $\mathcal E_i(h)$ be the corresponding perturbed energy. We bound $|O_i|$ and the absolute value of the difference quotient by $C\mathcal E_i(0)$. Telescoping the product, we obtain
$$
\left|\prod_{i=1}^nO_i-
\prod_{i=1}^n\frac{\mathcal E_i(h)-\mathcal E_i(0)}h\right|
\le nC^n|h|\prod_{i=1}^n\mathcal E_i(0)\,.
$$
Expanding the product of difference quotients and applying Step~2 to the $2^n$ terms, we bound the left-hand side of~\eqref{replace} by
$$
(C(n+m+1)\bar s)^{C(n+m+1)}\big(|h|+R^{-1}|h|^{-n}\big)\,.
$$
Here we used~\eqref{eq:energy.products}, the Cauchy--Schwarz inequality and the bounds on $\|Q(\zeta)\|_2$ and $\|Q(\gamma)\|_2$ from Step~2. Taking $h=\tfrac14R^{-1/(n+1)}$, we obtain~\eqref{replace}.
\end{proof}

\subsubsection{Estimates for the potentials and Gaussian moments}

We explain how to apply Proposition~\ref{joint} to the potentials $u,\psi$ in Section~\ref{sec:coarse}. Let $r$ be the largest side length of $U$ and write $Y_U(c)=(Y_1,Y_2)$. By~\eqref{psi} and the orthogonality of constant fields to $\Lpoto(U)$, we have
$$
\nabla u=\nu^{-1/2}\operatorname{proj}_{\Lpoto(U)}Y_1\,,\quad
\nabla\psi=\nu^{-1/2}Y_2\,.
$$
Since $u|_{\partial U}=0$ and $\langle\psi\rangle_U=0$, we have
\begin{align}
\label{eq:scaled.potentials}
\|u/r\|_U+\|\psi/r\|_U
\le C(\|\nabla u\|_U+\|\nabla\psi\|_U)\le C\|Y_U(c)\|_U\,.
\end{align}
Indeed, by~\eqref{weights}, the sum of the vertex weights along the line in $U$ through $(z,i)$ is $R_iw_U(z,i)$. Summing the differences of $u$ from the face $x_1=a_1$ and applying the Cauchy--Schwarz inequality, we obtain
$$
\|u\|_U^2\le\frac{R_1^2}{|U|}\sum_{z:\,(z,1)\subset U}w_U(z,1)|\nabla_1u(z)|^2\,.
$$
For $\psi$, we join $x$ to $y$ by replacing $x_i$ by $y_i$ successively for $i=1,\ldots,d$. Applying the Cauchy--Schwarz inequality first to the $d$ differences and then along each segment, we obtain
\begin{align*}
2\|\psi\|_U^2
&=\frac1{|U|^2}\sum_{x,y\in U}w_U(x)w_U(y)|\psi(x)-\psi(y)|^2\\
&\le\frac d{|U|}\sum_{i=1}^d R_i^2
\sum_{z:\,(z,i)\subset U}w_U(z,i)|\nabla_i\psi(z)|^2\,.
\end{align*}
Indeed, the $i$th segment has length at most $R_i$. Since $w_U/|U|$ is a product measure, the probability that this segment lies on the line through $(z,i)$ is $R_iw_U(z,i)/|U|$ when $x,y$ are chosen independently with this law.

Thus $u/r$ and $\psi/r$ depend linearly on $Y_U(c)$ through deterministic operators of norm at most $C$. After division by a constant, we may therefore include bounded bilinear forms in these potentials and the minimizing fields in~\eqref{eq:cell.quadratic}.

Finally, for a linear form $Z$ and a polynomial $Q_2$ of degree at most two in the same centered Gaussian vector, we have
\begin{align}
\label{gaussquad}
\|Q_2\|_4\le C\|Q_2\|_2\,,\quad
\E[Z^2Q_2^2]\le C\E[Z^2]\,\E[Q_2^2]\,.
\end{align}
Representing the Gaussian vector as a linear image of a standard Gaussian vector $g$ and diagonalizing the quadratic part, we may write $Q_2=a+b\cdot g+\sum_i\lambda_i(g_i^2-1)$. By orthogonality, $\E[Q_2^2]=a^2+|b|^2+2\sum_i\lambda_i^2$. Since the $g_i$ are independent standard Gaussian random variables, we have
$$
\E\left[\left(\sum_i\lambda_i(g_i^2-1)\right)^4\right]
=12\left(\sum_i\lambda_i^2\right)^2+48\sum_i\lambda_i^4
\le60\left(\sum_i\lambda_i^2\right)^2\,.
$$
Applying Minkowski's inequality and using $\E[(b\cdot g)^4]=3|b|^4$, we obtain the first bound in~\eqref{gaussquad}. For the second, we apply the Cauchy--Schwarz inequality and use $\E[Z^4]=3(\E[Z^2])^2$. For a vector $c$ of such polynomials, taking $Q_2=v\cdot c$ for every deterministic vector $v$, we obtain $\E[Z^2cc^t]\le C\E[Z^2]\,\E[cc^t]$.

\subsection{Concentration of averages over rectangles}\label{sec:rectangles}

We return to the model of Section~\ref{sec:fourier.estimates} with independent Rademacher random variables. The minimizing fields on two distant cubes may depend on the orientation of the same line. We approximate these fields using only the orientations of lines within distance $D$ of each cube and group the cubes into classes so that the approximations within each class are independent.

To estimate the error, we first bound the sum of the squares of the Fourier coefficients outside a disk. For $m\in L^2(\mathbb T^2)$ with Fourier coefficients $(a_z)_{z\in\Z^2}$ and $D\ge1$, applying Parseval's identity and integrating in $t$, we obtain
\begin{align*}
\frac{D^2}{4}\int_{[-D^{-1},D^{-1}]^2}
\|m(\cdot+t)-m\|_{L^2(\mathbb T^2)}^2\,\mathrm dt
=2\sum_{z\in\Z^2}|a_z|^2
\left(1-\prod_{j=1}^2\frac{\sin(z_j/D)}{z_j/D}\right)\,,
\end{align*}
where we take the quotient at zero to be one. When $|z|>D$, we have $|z_j|/D>1/\sqrt2$ for some $j$. Since $\sup_{|u|\ge1/\sqrt2}|\sin u/u|<1$, we obtain
\begin{align}
\label{eq:fourier.coefficient.tail}
\sum_{|z|>D}|a_z|^2
\le CD^2\int_{[-D^{-1},D^{-1}]^2}
\|m(\cdot+t)-m\|_{L^2(\mathbb T^2)}^2\,\mathrm dt\,.
\end{align}
For $m(\theta)=\one_{\{|\theta|\le R^{-1}\}}$ and $|t|\le(4R)^{-1}$, the symmetric difference of the disk and its translate is contained in $\{\theta:\big||\theta|-R^{-1}\big|\le|t|\}$. Bounding the integrand in~\eqref{eq:fourier.coefficient.tail} by $C|t|/R$, we obtain $\sum_{|z|>D}|a_z|^2\le C/(RD)$ for $D\ge CR$.

Let $Q$ be a cube of side length $R$. For $1\le i\le d_{\rm fix}$, we write $\pi_i x=x-x_ie_i$ for the projection of $x$ onto $\mathcal U_i$. In the expansion of each plaquette coefficient in $Q$, we retain only the random variables
$$
\omega(z,i)\quad\text{for }z\in\mathcal U_i\text{ such that }
\min_{x\in Q}|z-\pi_i x|_\infty\le D\,.
$$
We write $\k_Q^{[D]}$ for the resulting stream matrix and $Y_Q^{[D]}(c)$ for the transformed minimizer obtained by replacing $\k_Q$ by $\k_Q^{[D]}$ in~\eqref{energy}.

\begin{lemma}[Approximation using finitely many orientations]\label{lem:line.restriction}
Assume~\eqref{range}. For every cube $Q$ of side length $R$, $D\ge CR$, $|c|\le1$ and $k\ge2$, we have
\begin{align}
\label{eq:stream.restriction}
\big\|\|\k_Q-\k_Q^{[D]}\|_{\rm op}\big\|_k
&\le C\bar s^C\sqrt{(k+\log(2+R))R/D}\,,\\
\label{stable}
\big\|\|Y_Q^{[D]}(c)-Y_Q(c)\|_Q\big\|_k
&\le(Ck\bar s)^C(R/D)^{1/2}\,.
\end{align}
\end{lemma}

\begin{proof}
For $i\le d_{\rm fix}$ and $j\ne i$, we write $m=\widehat U_{i,j}=\one_{\{|\theta|>R^{-1}\}}m_0$ as in~\eqref{fourier}. We bound the numerator of $m_0$ in absolute value by $C\bar s|\theta|$ and the denominator from below by $c\nu|\theta|^2$. The norms of their gradients are at most $C\bar s$ and $C\bar s|\theta|$, respectively. Differentiating the quotient and using $\nu\ge1$, we obtain
$$
|m_0(\theta)|\le C\bar s|\theta|^{-1}\,,\quad
|\nabla_\theta m_0(\theta)|\le C\bar s^2|\theta|^{-2}
\quad\text{for }\theta\ne0\,.
$$
For $|t|\le(4R)^{-1}$, the set on which the indicators at $\theta$ and $\theta+t$ differ has area at most $C|t|/R$. When both points lie outside the disk, we have $|\theta+ut|\ge3|\theta|/4$ for $0\le u\le1$, with distances taken on the torus. Using the bounds on $m_0$ and $\nabla_\theta m_0$ on the two sets, respectively, we obtain
\begin{align*}
\|m(\cdot+t)-m\|_{L^2(\mathbb T^2)}^2
&\le C\bar s^C\left(R^2\frac{|t|}{R}
+|t|^2\int_{|\theta|>R^{-1}}|\theta|^{-4}\,\mathrm d\theta\right)\\
&\le C\bar s^C(R|t|+R^2|t|^2)\,.
\end{align*}
By~\eqref{eq:fourier.coefficient.tail}, we obtain $\sum_{|z|>D}|a_z|^2\le C\bar s^C R/D$ for $D\ge CR$. By Fourier inversion, the coefficient of $\omega(z,i)$ in $U_{i,j}(\tau_x\omega)$ is $a_{z-\pi_i x}$. For every omitted orientation, $|z-\pi_i x|\ge|z-\pi_i x|_\infty>D$ for all $x\in Q$. Thus, by~\eqref{fourier}, the variance of the omitted part of each plaquette coefficient is at most $C\bar s^C R/D$. Applying~\eqref{eq:line.max} and~\eqref{eq:stream.local.bound}, we obtain~\eqref{eq:stream.restriction}, since $Q$ contains at most $CR^3$ plaquettes.

For fixed $c$, we write $Y=Y_Q(c)$, $Y^{[D]}=Y_Q^{[D]}(c)$ and set
$$
\Delta=\begin{pmatrix}0&0\\-\nu^{-1}(\k_Q^{[D]}-\k_Q)&0\end{pmatrix}\,.
$$
By the definition of $T_Q$, the map $I+\Delta$ takes the original set of transformed admissible fields onto the corresponding set for $\k_Q^{[D]}$. Since $(I+\Delta)^{-1}=I-\Delta$, by the first variation in the two minimization problems we have
\begin{align*}
\langle Y^{[D]},Y^{[D]}-(I+\Delta)Y\rangle_Q&=0\,,\\
\langle Y,Y-(I-\Delta)Y^{[D]}\rangle_Q&=0\,.
\end{align*}
Adding these identities and using $\langle Y,(\Delta-\Delta^t)Y\rangle_Q=0$, we obtain
\begin{align*}
\|Y^{[D]}-Y\|_Q^2
&=\langle Y^{[D]}-Y,(\Delta-\Delta^t)Y\rangle_Q\\
&\le\frac2\nu\|\k_Q^{[D]}-\k_Q\|_{\rm op}\|Y^{[D]}-Y\|_Q\|Y\|_Q\,.
\end{align*}
For $P=\bfA_1^{-1/2}c$, we have $\|Y\|_Q^2=P\cdot\bfA(Q)P$. Applying H\"older's inequality,~\eqref{eq:stream.restriction} and~\eqref{rough}, we obtain~\eqref{stable}, since $1+\log R\le C\bar s^2$ by~\eqref{range}.
\end{proof}

Let $U$ be a rectangular cell of side lengths $\ell,\ell,\ell/\beta$, where $\ell/\beta$ is a positive integer multiple of $R$. We take $\beta$ dyadic with
$$
1\le\beta\le2\sqrt{\bar s/\nu}\quad\text{when }d_{\rm fix}=2\,,\quad
\beta=1\quad\text{when }d_{\rm fix}=3\,.
$$
Let $\mathcal{Q}$ be the partition of $U$ into cubes of side length $R$ and set $M=\#\mathcal{Q}=\ell^3/(\beta R^3)$. For each $Q\in\mathcal{Q}$, let $O_Q$ be of the form~\eqref{eq:cell.quadratic}, with all the fields in the direct sum computed on $Q$. For a family of deterministic polynomials $(\mathcal P_Q)_{Q\in\mathcal{Q}}$, we set
$$
S_U(w)=\frac1M\sum_{Q\in\mathcal{Q}}(O_Q-\E O_Q)\mathcal P_Q(w)\,.
$$

\begin{proposition}[Concentration of averages over rectangles]\label{concen}
Assume~\eqref{range}. Let $\gamma$ be a centered Gaussian vector independent of $(O_Q)_{Q\in\mathcal{Q}}$ and suppose that
$$
\sup_{Q\in\mathcal{Q}}\|\mathcal P_Q(\gamma)\|_k\le(Ck\bar s)^C
\quad\text{for }k\ge2\,.
$$
For every $N,K>0$, there exists $B<\infty$ such that, for all sufficiently large $\bar s$ and $\ell/R\ge\bar s^B$, we have
\begin{align}
\label{eq:rectangle.concentration}
\|S_U(\gamma)\|_k\le\bar s^{-N}\quad\text{for }2\le k\le K\log\bar s\,.
\end{align}
Let $\zeta$ be a vector of linear forms in the orientations satisfying~\eqref{eq:joint.forms} on every cube in $\mathcal{Q}$. Suppose that $\zeta$ and $\gamma$ have the same covariance matrix. The same bound holds for $S_U(\zeta)$ when the degrees of the polynomials $\mathcal P_Q$ are uniformly bounded and the sum of the absolute values of the coefficients of each $\mathcal P_Q$ is at most $C\bar s^C$.
\end{proposition}

\begin{proof}
\emph{Step 1. Independent Gaussian vector.}
Since $\gamma$ and $(O_Q)_{Q\in\mathcal{Q}}$ are independent, we may take $\gamma$ independent of the orientations without changing the law of $S_U(\gamma)$. For $O_Q=\langle Y,B_QY\rangle$ and $D\ge CR$, we set $O_Q^{[D]}=\langle Y^{[D]},B_QY^{[D]}\rangle$, replacing each $Y_Q(c_j)$ by $Y_Q^{[D]}(c_j)$ and keeping the constant component unchanged. Since $\|B_Q\|_{\rm op}\le1$, we have
$$
|O_Q-O_Q^{[D]}|\le\|Y-Y^{[D]}\|(\|Y\|+\|Y^{[D]}\|)\,.
$$
Applying Minkowski's inequality and~\eqref{stable}, we obtain
$$
\big\|\|Y-Y^{[D]}\|\big\|_{2k}^2
\le\sum_j\big\|\|Y_Q(c_j)-Y_Q^{[D]}(c_j)\|_Q\big\|_{2k}^2
\le(Ck\bar s)^C R/D\,,
$$
where we used linearity in the data and $\sum_j|c_j|^2\le1$. Applying~\eqref{rough} to both minimization problems and using H\"older's inequality, we obtain
$$
\|O_Q-O_Q^{[D]}\|_k\le(Ck\bar s)^C(R/D)^{1/2}\,,\quad
\|O_Q^{[D]}\|_k\le(Ck\bar s)^C\quad\text{for }k\ge2\,.
$$
We set $Z_Q=(O_Q^{[D]}-\E O_Q^{[D]})\mathcal P_Q(\gamma)$. By independence and the assumed moment bounds on $\mathcal P_Q(\gamma)$, we have
$$
\left\|S_U(\gamma)-\frac1M\sum_{Q\in\mathcal{Q}}Z_Q\right\|_k
\le(Ck\bar s)^C(R/D)^{1/2}\,,\quad
\sup_{Q\in\mathcal{Q}}\|Z_Q\|_k\le(Ck\bar s)^C\,.
$$

We join two cubes by an edge if we retain the orientation of the same line in both cubes. When this line is parallel to $e_i$, the projections of the cubes onto $\mathcal U_i$ are at distance at most $2D$ in the maximum norm. For each cube and each oriented direction, there are at most $C(D/R)^2$ possible transverse positions of a neighbor and at most $\ell/R$ positions along the line. We color the cubes successively, choosing the first color not used by any neighbor already colored. In this way we obtain classes $\mathcal C_1,\ldots,\mathcal C_J$ with
$$
J\le1+C(\ell/R)(D/R)^2\,,\quad
\frac JM\le C\beta D^2/\ell^2\,.
$$

Conditionally on $\gamma$, the random variables $Z_Q$ within each class $\mathcal C_a$ are independent and centered. Given $\gamma$, let $(Z'_Q)_{Q\in\mathcal C_a}$ be an independent copy of $(Z_Q)_{Q\in\mathcal C_a}$. We also take independent Rademacher random variables $(\varepsilon_Q)_{Q\in\mathcal C_a}$, independent of both families and $\gamma$. By conditional Jensen's inequality and symmetry, we have
\begin{align*}
\left\|\sum_{Q\in\mathcal C_a}Z_Q\right\|_k
&\le\left\|\sum_{Q\in\mathcal C_a}(Z_Q-Z'_Q)\right\|_k
=\left\|\sum_{Q\in\mathcal C_a}\varepsilon_Q(Z_Q-Z'_Q)\right\|_k\\
&\le C\sqrt k\left(\sum_{Q\in\mathcal C_a}\|Z_Q\|_k^2\right)^{1/2}\,.
\end{align*}
For the last inequality, we condition on the two families, apply~\eqref{signmom} and then use Minkowski's inequality in $L^{k/2}$. Summing over the classes and applying the Cauchy--Schwarz inequality, we obtain
\begin{align*}
\left\|\frac1M\sum_{Q\in\mathcal{Q}}Z_Q\right\|_k
&\le\frac{C\sqrt k}M\sum_{a=1}^J
\left(\sum_{Q\in\mathcal C_a}\|Z_Q\|_k^2\right)^{1/2}\\
&\le(Ck\bar s)^C\sqrt{kJ/M}
\le(Ck\bar s)^C\sqrt{k\beta}\,D/\ell\,.
\end{align*}
Since $\beta\le2\sqrt{\bar s}$, we obtain
$$
\|S_U(\gamma)\|_k\le(Ck\bar s)^C\big((R/D)^{1/2}+D/\ell\big)\,.
$$
Taking $D=(R\ell^2)^{1/3}$, we have $(R/D)^{1/2}=D/\ell=(R/\ell)^{1/3}$. For $\ell/R\ge\bar s^B$ and all sufficiently large $\bar s$, we then have $D\ge CR$ and
$$
\|S_U(\gamma)\|_k\le(Ck\bar s)^C\bar s^{-B/3}
\le\tfrac12\bar s^{-N}\quad\text{for }2\le k\le2K\log\bar s\,,
$$
where we choose $B$ sufficiently large in terms of $N,K$ and the constants in the moment bounds.

\emph{Step 2. Linear forms in the Rademacher random variables.}
We now use the original quadratic forms $O_Q$, since the covariance condition in~\eqref{eq:joint.forms} need not hold after restricting the orientations. For even $k$, we expand $S_U(w)^k$. For each $(Q_1,\ldots,Q_k)\in\mathcal{Q}^k$, the polynomial $\prod_{j=1}^k\mathcal P_{Q_j}$ has degree at most $Ck$, and the sum of the absolute values of its coefficients is at most $(C\bar s^C)^k$.

We expand $\prod_{j=1}^k(O_{Q_j}-\E O_{Q_j})$ and apply Proposition~\ref{joint} with $n=k$ to each term after dividing the polynomial by $(C\bar s^C)^k$. For each factor $-\E O_{Q_j}$, we take the corresponding quadratic form to be $1$ and keep $-\E O_{Q_j}$ outside the expectation. Using $|\E O_Q|\le C\bar s^C$ by~\eqref{rough}, summing the $2^k$ terms and averaging over the $M^k$ tuples, we obtain
$$
\left|\E|S_U(\zeta)|^k-\E|S_U(\gamma)|^k\right|
\le(Ck\bar s)^{Ck}R^{-1/(k+1)}\,.
$$
Taking $k$th roots and using Step~1 and~\eqref{range}, we obtain
\begin{align*}
\|S_U(\zeta)\|_k
&\le\|S_U(\gamma)\|_k+(Ck\bar s)^C R^{-1/[k(k+1)]}\\
&\le\tfrac12\bar s^{-N}+(Ck\bar s)^C
\exp\left(-\frac{c_0\bar s^{3/2}-1}{k(k+1)}\right)
\le\bar s^{-N}
\end{align*}
for every even integer $2\le k\le2K\log\bar s$ and all sufficiently large $\bar s$. For $2\le k\le K\log\bar s$, we take the least even integer $k'\ge k$. Since $k'\le2k$, we have $\|S_U(\zeta)\|_k\le\|S_U(\zeta)\|_{k'}\le\bar s^{-N}$.
\end{proof}

\subsubsection{Linear forms with Fourier support in $|\theta|\le R^{-1}$}

We explain how to apply Propositions~\ref{joint} and~\ref{concen} to linear forms that depend on $x\in Q$. Fix $i\le d_{\rm fix}$ and let $Z$ be a linear form in the random variables $\omega(z,i)$, $z\in\mathcal U_i$, with square-summable coefficients and Fourier support in $|\theta|\le R^{-1}$. For a corner $x_Q$ of $Q$ and $\alpha\in\mathbb N_0^3$, we define $Z_{Q,\alpha}$ by
$$
\widehat Z_{Q,\alpha}(\theta)
=e^{\mathrm i\theta\cdot x_Q}\frac{(\mathrm iR\theta)^\alpha}{\alpha!}\widehat Z(\theta)\,,
$$
where $v^\alpha=\prod_{j=1}^3v_j^{\alpha_j}$ and $\alpha!=\prod_{j=1}^3\alpha_j!$. Expanding $e^{\mathrm i\theta\cdot(x-x_Q)}$ and applying Parseval's identity, we obtain for $x\in Q$
$$
\tau_x Z=\sum_{\alpha\in\mathbb N_0^3}
\left(\frac{x-x_Q}{R}\right)^\alpha Z_{Q,\alpha}\,,\quad
\|Z_{Q,\alpha}\|_2\le\frac{\|Z\|_2}{\alpha!}\,.
$$
The series converges absolutely in $L^2(\Pp)$, uniformly in $x\in Q$. Since the disk $|\theta|\le R^{-1}$ has normalized measure $1/(4\pi R^2)$ on the transverse torus, by Fourier inversion and the Cauchy--Schwarz inequality we have
$$
|\E[Z_{Q,\alpha}\omega(z,i)]|
\le\frac{\|Z_{Q,\alpha}\|_2}{2\sqrt\pi R}
\quad\text{for }z\in\mathcal U_i\,.
$$
By~\eqref{fourier} and disjointness of the Fourier supports, $\E[Z_{Q,\alpha}\k(f)]=0$ for every plaquette $f$ at cutoff $R$. Omitting the zero terms and dividing each remaining linear form by its $L^2(\Pp)$ norm, we obtain~\eqref{eq:joint.forms}.

Since $\left|((x-x_Q)/R)^\alpha\right|\le1$ on $Q$, multiplication by this factor has operator norm at most one with respect to $\|\cdot\|_Q$. By~\eqref{eq:scaled.potentials}, we may therefore include these factors in quadratic forms in $u/R$ and $\psi/R$. Writing $|\alpha|_1=\sum_{j=1}^3\alpha_j$ and applying Minkowski's inequality and~\eqref{signmom}, we obtain for $A\in\mathbb N_0$ and $k\ge2$
$$
\left\|\max_{x\in Q}
\left|\sum_{|\alpha|_1>A}
\left(\frac{x-x_Q}{R}\right)^\alpha Z_{Q,\alpha}\right|\right\|_k
\le C\sqrt k\,\|Z\|_2
\sum_{|\alpha|_1>A}\frac1{\alpha!}\,.
$$
The same estimate holds for centered jointly Gaussian random variables with the same covariance matrix.

Consider a product of $r$ such expansions, where $r$ is fixed and each linear form has $L^2(\Pp)$ norm at most $C\bar s^C$, uniformly in $Q$. After normalizing the nonzero terms in each expansion, we bound the absolute value of the coefficient corresponding to $\alpha_1,\ldots,\alpha_r$ by
$$
\frac{(C\bar s^C)^r}{\prod_{j=1}^r\alpha_j!}\,,\quad
\sum_{\alpha_1,\ldots,\alpha_r\in\mathbb N_0^3}
\frac1{\prod_{j=1}^r\alpha_j!}=e^{3r}\,.
$$
By H\"older's inequality, the $L^k$ norm of the product of the $r$ normalized Gaussian random variables is at most $(C\sqrt{kr})^r$. For each tuple $\alpha_1,\ldots,\alpha_r$, we divide by the above coefficient bound and apply~\eqref{eq:rectangle.concentration} with $N$ increased to absorb $(C\bar s^C)^re^{3r}$. Applying Minkowski's inequality and using the preceding estimate for the tails of the series, we obtain~\eqref{eq:rectangle.concentration} for the full expansions.

\section{Multiscale analysis of the effective diffusivity}\label{sec:effective}

For $d_{\rm fix}\in\{2,3\}$, we study how the effective diffusivity in the oriented directions and the trace difference $\delta_R$ change as we increase the cutoff length from $R$ to $L$. To make the dependence on the cube explicit, we write $\bar s=\bar s_{R,*}(D_R)$ for the effective diffusivity $\bar s_{R,*}$ in Proposition~\ref{line}. Taking $\shom=\shom_R$ in~\eqref{fourier} and using~\eqref{canon} and~\eqref{delta}, we obtain
$$
\bar s^{-1}=e_i\cdot\E[\s_{R,*}^{-1}(D_R)]e_i
\quad\text{for }1\le i\le d_{\rm fix}\,,\quad
\delta_R=\sum_{i=1}^3\left(\frac{(\bar{\bmat}_R)_{ii}}{(\shom_R)_{ii}}-1\right)\,.
$$

We first show that, for a suitable choice of $L$, we can reduce $\delta_R$ by a fixed factor up to an additive error while controlling the change in the effective diffusivity. For $\bar s\ge\nu\ge1$, we set
$$
f(\bar s,\nu)=\left(1+\frac{\nu\log\bar s}{\bar s}\right)
\begin{cases}
\bar s^{-1/2}\nu^{-3/2}&\text{when }d_{\rm fix}=2\,,\\
(\nu\bar s)^{-1}&\text{when }d_{\rm fix}=3\,.
\end{cases}
$$
In Proposition~\ref{steps} we prove that there exist $\nu_0\ge3$, $M>0$ and $\theta\in(0,1)$ with the following property. Let $\nu\ge\nu_0$ and let $R$ be a dyadic length satisfying~\eqref{range} and $\delta_R\le\bar s^{-1/8}$. For every dyadic length $L\ge R$ such that $|\log(L/R)-M\log\bar s|\le\log 2$, we have
$$
\delta_L\le\theta\delta_R+C f(\bar s,\nu)\,,\quad
\frac{|\bar s_{L,*}(D_L)-\bar s|}{\bar s}\le C\big(\delta_R+f(\bar s,\nu)\big)\,.
$$
When $\delta_R\le C_*f(\bar s,\nu)$ for some fixed $C_*>0$ and $\nu$ is sufficiently large, we consider a larger range of $L$. We compare the increment $\bar s_{L,*}(D_L)-\bar s$ with
$$
\frac{2\log(L/R)}{\pi\sqrt{\nu\bar s}}\quad\text{when }d_{\rm fix}=2\,,\quad
\frac{2\log(L/R)}{\pi\bar s}\quad\text{when }d_{\rm fix}=3\,.
$$
In Proposition~\ref{steps} we specify the range of $L$ and the error in each case.

In Section~\ref{sec:boundary} we estimate the effect of changing $\shom$ in~\eqref{fourier} at fixed $R$. In Section~\ref{sec:contraction} we compare the expectations of $J^*$ on $D_R$ and $D_L$ for the same field of plaquette coefficients. In Section~\ref{sec:cutoffs} we compare the two cutoffs and prove Proposition~\ref{steps}. Finally, in Section~\ref{sec:iteration} we iterate these estimates for large $\nu$ and pass to $\nu=1$.

\subsection{Estimates at a fixed cutoff}\label{sec:boundary}

In this subsection we take $\shom=\diag(\bar s I_{d_{\rm fix}},\nu I_{3-d_{\rm fix}})$ in~\eqref{fourier} for any $\bar s\ge\nu\ge1$. In particular, we allow $\shom$ to differ from $\shom_R$. By~\eqref{rep}, changing $\shom$ does not affect the operator $\nabla_U^*\k_{R,U}\nabla$ in $U^\circ$. To estimate the change in the minimum energy, we must control the contribution from the boundary.

\subsubsection{Approximation by solenoidal fields with zero normal flux}

Let $\rho$ be a dyadic length and let $V_\rho$ be a stationary edge field on $\Z^3$ with $\nabla^*V_\rho=0$. We write $V_\rho(x,\omega)=V_\rho(0,\tau_x\omega)$ and omit the spatial argument at the origin. We assume that each component of $V_\rho$ at the origin belongs to the closed linear span in $L^2(\Pp)$ of the random variables $\omega(z,i)$, $z\in\mathcal U_i$, $1\le i\le d_{\rm fix}$. On each transverse torus, we assume that the Fourier transform of each component is supported in the Fourier band associated with $\rho$ in Section~\ref{sec:fourier.estimates}.

On this band, the Fourier multiplier $\sum_{i=1}^3|1-e^{\mathrm i\theta_i}|^2$ of $\nabla^*\nabla$ lies between $c\rho^{-2}$ and $C\rho^{-2}$. Restricting the inverse to this band, we define the stationary antisymmetric matrix field $B$ by
$$
B_{ij}=\nabla_i(\nabla^*\nabla)^{-1}(V_\rho)_j
-\nabla_j(\nabla^*\nabla)^{-1}(V_\rho)_i\,.
$$
Since the difference operators commute and $\nabla^*V_\rho=0$, we have
$$
\sum_{j=1}^3\nabla_j^*B_{ji}
=(V_\rho)_i-\nabla_i(\nabla^*\nabla)^{-1}\nabla^*V_\rho
=(V_\rho)_i\,.
$$
Using $|1-e^{\mathrm i\theta_i}|\le C/\rho$ on the band and applying Parseval's identity, we obtain
\begin{align}
\label{eq:bdry.plaquette}
\rho^{-2}\|B\|_2^2+\|\nabla B\|_2^2+\rho^2\|\nabla V_\rho\|_2^2
\le C\|V_\rho\|_2^2\,,
\end{align}
where we sum the squared $L^2(\Pp)$ norms at the origin over all entries and all directions of the discrete differences.

Let $U=b+D_n$ be a cube of side length $n\ge\rho$. We measure distances in the maximum norm and take the distance of an edge to a set to be the smaller of the distances of its endpoints to that set. We fix a smooth function $\eta:\R\to[0,1]$ equal to zero on $(-\infty,2]$ and to one on $[3,\infty)$. For $x\in\Z^3$, we set
$$
\eta_\rho(x)=\prod_{i=1}^3\eta\left(\frac{x_i-b_i}{\rho}\right)
\eta\left(\frac{b_i+n-x_i}{\rho}\right)\,.
$$
Thus $\eta_\rho$ vanishes outside $U$ and within distance $2\rho$ of $\partial U$. It equals one at every vertex of $U$ at distance at least $3\rho$ from $\partial U$. By the mean value theorem, we have
$$
\|\nabla_i\eta_\rho\|_\infty\le C/\rho\,,\quad
\|\nabla_i\nabla_j\eta_\rho\|_\infty\le C/\rho^2
\quad\text{for }1\le i,j\le3\,.
$$

We write $B_{ij}(x)=B_{ij}(\tau_x\omega)$ and define the edge field $j_\rho$ on $U$ by
$$
(j_\rho)_i(x)=\sum_{j=1}^3
\big[\eta_\rho(x-e_j)B_{ji}(x-e_j)-\eta_\rho(x)B_{ji}(x)\big]\,.
$$
By~\eqref{weights}, whenever $\eta_\rho(x)\ne0$, every plaquette with base point $x$ and all its edges lie in $U$ and have weight one. Summing by parts and using $B_{ij}=-B_{ji}$, we obtain for every $h:U\to\R$
$$
\langle j_\rho,\nabla h\rangle_U
=\frac1{|U|}\sum_{f=(x,i,j)\subset U}
\eta_\rho(x)B_{ij}(x)
\big[\nabla_i\nabla_j h(x)-\nabla_j\nabla_i h(x)\big]=0\,.
$$
Thus $j_\rho\in\Lsolo(U)$. Using the representation of $V_\rho$ in terms of $B$, we obtain
\begin{align}
\label{eq:bdry.product}
(j_\rho-V_\rho)_i(x)
&=(\eta_\rho(x)-1)(V_\rho)_i(x)
+\sum_{j=1}^3[\eta_\rho(x-e_j)-\eta_\rho(x)]B_{ji}(x-e_j)\,.
\end{align}
Both terms vanish on edges at distance at least $4\rho$ from $\partial U$. By stationarity and~\eqref{eq:bdry.plaquette}, we have
\begin{align}
\label{eq:bdry.value}
\|(j_\rho-V_\rho)_i(x)\|_2
\le C\big(\|V_\rho\|_2+\rho^{-1}\|B\|_2\big)
\le C\|V_\rho\|_2\,.
\end{align}
Applying the product rule~\eqref{product} to~\eqref{eq:bdry.product} and using~\eqref{eq:bdry.plaquette}, we obtain for $(x,i),(x+e_k,i)\subset U$
\begin{align}
\label{eq:bdry.diff}
\|\nabla_k(j_\rho-V_\rho)_i(x)\|_2
&\le C\big(\|\nabla V_\rho\|_2+\rho^{-1}\|V_\rho\|_2
+\rho^{-1}\|\nabla B\|_2+\rho^{-2}\|B\|_2\big)\notag\\
&\le C\rho^{-1}\|V_\rho\|_2\,.
\end{align}
Summing~\eqref{eq:bdry.diff} along a shortest lattice path from $x$ to $y$ through the base points of $i$-edges in $U$, we obtain
$$
\E\big|(j_\rho-V_\rho)_i(x)-(j_\rho-V_\rho)_i(y)\big|^2
\le C|x-y|^2\rho^{-2}\|V_\rho\|_2^2\,.
$$

We write $\Pi_U$ for the orthogonal projection onto $\{\nabla h:h:U\to\R\}$ with respect to $\langle\cdot,\cdot\rangle_U$. By the definition of $\Lsolo(U)$, $I-\Pi_U$ is the orthogonal projection onto $\Lsolo(U)$. Since $\Pi_U j_\rho=0$ and the sum of the weights of the edges within distance $4\rho$ of $\partial U$ is at most $C\rho n^2$, by~\eqref{eq:bdry.value} we obtain
\begin{align}
\label{bdry}
\E\|\Pi_U V_\rho\|_U^2
\le\E\|V_\rho-j_\rho\|_U^2
\le C\frac{\rho}{n}\|V_\rho\|_2^2\,.
\end{align}

\subsubsection{Boundary estimate for the stream matrix}

Let $\k^{(\rho)}$ and $\k_U^{(\rho)}$ be the stream matrices on $\Z^3$ and $U$, respectively, with plaquette coefficients $\k_{ij}^{(\rho)}$ from Section~\ref{sec:fourier.estimates}. We write $\k_{ij}^{(\rho)}(x)=\k_{ij}^{(\rho)}(\tau_x\omega)$. For a constant field $p_0\in\R^3$, by~\eqref{faceavg} and~\eqref{stream} we have
$$
(\k^{(\rho)}p_0)_i(x)
=\tfrac12\sum_{j\ne i}
\big[\k_{ij}^{(\rho)}(x)+\k_{ij}^{(\rho)}(x-e_j)\big](p_0)_j\,.
$$
For $(\k_U^{(\rho)}p_0)_i(x)$, we retain only the plaquettes $f\subset U$ containing $e=(x,i)$ and multiply each contribution by $w_U(f)/w_U(e)$. This ratio is at most two and equals one when $e$ is at distance greater than one from $\partial U$. By the Cauchy--Schwarz inequality and stationarity, we obtain
\begin{align*}
\E|(\k^{(\rho)}p_0)_i(x)|^2
&\le C\sum_{j\ne i}|(p_0)_j|^2\E|\k_{ij}^{(\rho)}|^2\,,\\
\E\big|[(\k_U^{(\rho)}-\k^{(\rho)})p_0](e)\big|^2
&\le C\one_{\{\operatorname{dist}(e,\partial U)\le1\}}
\sum_{j\ne i}|(p_0)_j|^2\E|\k_{ij}^{(\rho)}|^2\,.
\end{align*}
In the second line, we restrict $\k^{(\rho)}p_0$ to the edges of $U$.

Let $R$ be a dyadic length with $R\le n$ and suppose that $\nabla^*(\k^{(\rho)}p_0)=0$ for every dyadic length $\rho\le R$. We set $V_\rho=\k^{(\rho)}p_0$. Since the sum of the weights of the edges within distance one of $\partial U$ is at most $Cn^2$, applying the triangle inequality and~\eqref{bdry}, we obtain
\begin{align}
\label{eq:bdry.stream}
\left(\E\|\Pi_U\k_{R,U}p_0\|_U^2\right)^{1/2}
&\le\sum_{\rho\le R}\left[
\left(\E\|\Pi_U V_\rho\|_U^2\right)^{1/2}
+\left(\E\|(\k_U^{(\rho)}-\k^{(\rho)})p_0\|_U^2\right)^{1/2}\right]\notag\\
&\le C\sum_{\rho\le R}\sqrt{\frac{\rho}{n}}
\left(\sum_{i,j}|(p_0)_j|^2\E|\k_{ij}^{(\rho)}|^2\right)^{1/2}\,.
\end{align}
Here and below we sum over dyadic lengths $\rho$. We may also apply~\eqref{eq:bdry.stream} to the difference of two stream matrices, provided that their difference applied to $p_0$ is divergence-free on each Fourier band.

\subsubsection{The energy in the free direction}

Suppose that $d_{\rm fix}=2$. When $\shom=\shom_R$, the contribution of the free direction to $\delta_R$ is $\nu^{-1}(\bar{\bmat}_R)_{33}-1$. We estimate this quantity for every $\bar s\ge\nu$ and every dyadic length $R$, since the proof of~\eqref{varband} does not require~\eqref{range}.

We set $p_0=\nu^{-1/2}e_3$. Since $\phi_3=v_3=0$, by~\eqref{rep} we have $\nabla^*(\k_Rp_0)=0$ at every cutoff. Keeping $\shom$ fixed, we have
$$
\k^{(\rho)}=\k_1\quad\text{when }\rho=1\,,\quad
\k^{(\rho)}=\k_\rho-\k_{\rho/2}\quad\text{when }\rho\ge2\,.
$$
Thus $\nabla^*(\k^{(\rho)}p_0)=0$ for every dyadic length $\rho$.

For $P=(p_0,0)$, every admissible pair in~\eqref{energy} satisfies
$$
\nu\|F\|_{D_R}^2\ge\nu|\langle F\rangle_{D_R}|^2=\nu|p_0|^2=1\,.
$$
For the upper bound we take the admissible pair
$$
F=p_0\,,\quad \g=(I-\Pi_{D_R})\k_{R,D_R}p_0\in\Lsolo(D_R)\,.
$$
By~\eqref{varband}, we have $\nu^{-1}\sum_i\E|\k_{i3}^{(\rho)}|^2\le C(\nu\bar s)^{-1/2}$. Applying~\eqref{eq:bdry.stream} with $n=R$ and using $\sum_{\rho\le R}\sqrt{\rho/R}\le C$, we obtain
\begin{align}
\label{free}
0\le\nu^{-1}(\bar{\bmat}_R)_{33}-1
&\le\nu^{-1}\E\|\Pi_{D_R}\k_{R,D_R}p_0\|_{D_R}^2
\le C\bar s^{-1/2}\nu^{-3/2}\,.
\end{align}
By Proposition~\ref{line}, the lower right block of $\bfA_R(U)$ satisfies $\s_{R,*}^{-1}(U)e_3=\nu^{-1}e_3$ on every rectangular cell $U$.

\subsubsection{Dependence on $\bar s$ at fixed $R$}

We fix a dyadic length $R$ and replace $\bar s$ by $\bar s'$ in~\eqref{fourier}, where $\bar s'/\bar s\in[1/2,2]$. We write $\eps=|\log(\bar s'/\bar s)|$ and use primes for the quantities obtained by this replacement. When $d_{\rm fix}=3$, the factor $\bar s$ cancels in~\eqref{fourier}, so $\bfA'_R(U)=\bfA_R(U)$. We therefore consider $d_{\rm fix}=2$.

Let $\{i,j\}=\{1,2\}$. On the transverse torus $\{\theta_i=0\}$, subtracting the two expressions in~\eqref{fourier} for $|\theta|>R^{-1}$, we obtain
\begin{align*}
\widehat U'_{i,j}-\widehat U_{i,j}
&=\frac{\bar s'-\bar s}{\bar s}
\frac{\nu|1-e^{\mathrm i\theta_3}|^2}
{\bar s'|1-e^{\mathrm i\theta_j}|^2+\nu|1-e^{\mathrm i\theta_3}|^2}\,\widehat U_{i,j}\,,\\
\widehat U'_{i,3}-\widehat U_{i,3}
&=-\frac{(\bar s'-\bar s)|1-e^{\mathrm i\theta_j}|^2}
{\bar s'|1-e^{\mathrm i\theta_j}|^2+\nu|1-e^{\mathrm i\theta_3}|^2}\,\widehat U_{i,3}\,.
\end{align*}
Since $|\bar s'-\bar s|\le2\eps\min\{\bar s,\bar s'\}$ and both Fourier transforms vanish for $|\theta|\le R^{-1}$, we have
$$
|\widehat U'_{i,k}-\widehat U_{i,k}|\le2\eps|\widehat U_{i,k}|
\quad\text{for }k\in\{j,3\}\,.
$$

We write $\ell_U=\k'_{R,U}-\k_{R,U}$. For each dyadic length $\rho\le R$, we write $\ell^{(\rho)}$ for the stream matrix on $\Z^3$ with plaquette coefficients $\ell_{ij}^{(\rho)}=(\k'_{ij})^{(\rho)}-\k_{ij}^{(\rho)}$. For $i\ne j$, the random variables $U_{i,j}^{(\rho)}$ and $U_{j,i}^{(\rho)}$ are linear forms in disjoint families of independent centered random variables. The same holds for their differences when we replace $\bar s$ by $\bar s'$. Restricting the preceding estimate to each Fourier band and using Parseval's identity and $\k_{ij}^{(\rho)}=2(U_{j,i}^{(\rho)}-U_{i,j}^{(\rho)})$, we obtain
$$
\E|\ell_{ij}^{(\rho)}|^2\le C\eps^2\E|\k_{ij}^{(\rho)}|^2\,.
$$
For $p\in\R^3$, we set $p_0=\shom^{-1/2}p$, where $\shom=\diag(\bar s,\bar s,\nu)$. Using~\eqref{varband} and $\bar s\ge\nu$, we obtain
\begin{align}
\label{eq:stream.change.variance}
\sum_{i,j}|(p_0)_j|^2\E|\ell_{ij}^{(\rho)}|^2
&\le C\eps^2\left(\sqrt{\frac{\bar s}{\nu}}\,\frac{p_1^2+p_2^2}{\bar s}
+\sqrt{\frac{\nu}{\bar s}}\,\frac{p_3^2}{\nu}\right)\notag\\
&\le C\eps^2(\nu\bar s)^{-1/2}|p|^2\,.
\end{align}

The functions $v_i=P_R\phi_i$ in~\eqref{rep} do not depend on $\bar s$. Subtracting~\eqref{rep} for the two choices of $\bar s$, we obtain $\nabla_U^*\ell_U\nabla h=0$ in $U^\circ$ for every $h:U\to\R$. On $\Z^3$, taking $h(x)=p_0\cdot x$ and subtracting the identities at successive dyadic cutoffs, we obtain $\nabla^*(\ell^{(\rho)}p_0)=0$ for $\rho\ge2$. For $\rho=1$ we take the cutoff $R=1$. Applying~\eqref{eq:bdry.stream} and~\eqref{eq:stream.change.variance} on a cube $U$ of side length $n\ge R$ and using $\sum_{\rho\le R}\sqrt{\rho/n}\le C$, we obtain
\begin{align}
\label{gauge}
\nu^{-1}\E\|\Pi_U\ell_U p_0\|_U^2
\le C\eps^2\bar s^{-1/2}\nu^{-3/2}|p|^2\,.
\end{align}

For $p,q\in\R^3$, we compare the two minimum energies at the same $P=\bfA_1^{-1/2}(p,q)$, with $\bfA_1$ defined by~\eqref{delta} for $\shom=\diag(\bar s,\bar s,\nu)$. Let $(F,\g)$ minimize~\eqref{energy} for $\k_{R,U}$. We write $F=p_0+\nabla u$ with $u=0$ on $\partial U$ and set
$$
\g'=\g+\ell_U\nabla u+(I-\Pi_U)\ell_U p_0\,.
$$
By Lemma~\ref{lem:flux.block.invariance}, we have $\ell_U\nabla u\in\Lsolo(U)$. Thus $\g'-\g\in\Lsolo(U)$, so $(F,\g')$ is admissible for the same $P$. Moreover,
$$
\g'-\k'_{R,U}F=\g-\k_{R,U}F-\Pi_U\ell_U p_0\,.
$$
Taking $(F,\g')$ in~\eqref{energy} for $\k'_{R,U}$ and applying the triangle inequality in $L^2(\Pp)$ for pairs of edge fields, we obtain
$$
\sqrt{P\cdot\E[\bfA'_R(U)]P}
\le\sqrt{P\cdot\E[\bfA_R(U)]P}
+\nu^{-1/2}\left(\E\|\Pi_U\ell_U p_0\|_U^2\right)^{1/2}\,.
$$
Interchanging $\k_{R,U}$ and $\k'_{R,U}$ at fixed $P$ and using~\eqref{gauge}, we obtain
\begin{align}
\label{eq:stream.change.root}
\left|\sqrt{P\cdot\E[\bfA'_R(U)]P}-\sqrt{P\cdot\E[\bfA_R(U)]P}\right|
\le C\eps\bar s^{-1/4}\nu^{-3/4}|p|\,.
\end{align}

Suppose that $\|\bfA_1^{-1/2}\E[\bfA_R(U)]\bfA_1^{-1/2}\|_{\rm op}\le C_0$. For $|(p,q)|=1$, the second square root in~\eqref{eq:stream.change.root} is at most $\sqrt{C_0}$. Since $\eps\bar s^{-1/4}\nu^{-3/4}\le1$, the sum of the two square roots is at most $2\sqrt{C_0}+C$. Multiplying~\eqref{eq:stream.change.root} by this sum and taking the supremum over $|(p,q)|=1$, we obtain
\begin{align}
\label{gauge2}
\|\bfA_1^{-1/2}\E[\bfA'_R(U)-\bfA_R(U)]\bfA_1^{-1/2}\|_{\rm op}
\le C\eps\bar s^{-1/4}\nu^{-3/4}\,,
\end{align}
where $C$ depends only on $C_0$. The same estimate holds if we replace $\bar s$ by $\bar s'$ in both factors $\bfA_1^{-1/2}$ on the left, since the ratios of the corresponding diagonal entries of the two reference matrices lie in $[1/2,2]$. By Lemma~\ref{lem:flux.block.invariance}, the lower right block $\s_{R,*}^{-1}(U)$ is unchanged.

\subsection{Contraction of the expected adjoint energy}\label{sec:contraction}

We fix a stationary field of square-integrable plaquette coefficients on $\Z^3$ and take $\s=\nu I$. We estimate the decrease in the expected adjoint energy as we pass from $D_R$ to $D_L$. For the coarse-grained Poincar\'e and Caccioppoli inequalities in the continuum, see Armstrong and Kuusi~\cite[Lemma~2.3 and Proposition~2.5]{AK}. We prove the discrete estimates below with the weights in~\eqref{weights}.

Let $\bar s\ge\nu>0$. We consider the two choices
$$
\shom=\diag(\bar s,\bar s,\nu)\,,\quad
\sqrt{\bar s/\nu}\le\beta<2\sqrt{\bar s/\nu}\,,
\quad\text{or}\quad
\shom=\bar s I\,,\quad\beta=1\,,
$$
where $\beta$ is dyadic. With $\bfA_1$ as in~\eqref{delta}, for each rectangular cell $U$ and fixed $p\in\R^3$ we set
$$
M_U=\bfA_1^{-1/2}\bfA(U)\bfA_1^{-1/2}\,,\quad
g_U=2\E J^*(U,\shom^{-1/2}p,\shom^{1/2}p)\,,
$$
so that, by~\eqref{Jid}, $g_U=(p,p)\cdot(\E M_U-I)(p,p)\ge0$.

Let $R,a,m,L$ be dyadic lengths such that $R\le a$, $a\beta\le m$ and $4m\le L$. We write $\mathcal{Q}$ for the partition of $D_L$ into rectangular cells $Q$ of side lengths $m,m,m/\beta$. We partition each $Q\in\mathcal{Q}$ into cubes $B$ of side length $a$. For $C_0\ge1$, we set
$$
\mathcal G=\left\{\max_B\|M_B\|_{\rm op}\le C_0\right\}\,,\quad
K_*=\max_{f\subset D_L}|\k(f)|\,,
$$
where the first maximum is over all cubes $B$ in the partition of $D_L$.

\begin{proposition}\label{contract}
Let $\eps\ge0$ and suppose that $\E\|M_{Q_0}-I\|_{\rm op}^2\le\eps^2$ for some $Q_0\in\mathcal{Q}$. There exist $\theta\in(0,1)$ and $C<\infty$, depending only on $C_0$, such that for every $p\in\R^3$,
\begin{align}
\label{decay}
g_{D_L}\le\theta g_{D_R}+C(\eps^2+\mathcal R)|p|^2\,,
\end{align}
where
$$
\mathcal R=\left(\frac mL\right)^2\big(1+\nu^{-2}\|K_*\|_2^2\big)+\Pp(\mathcal G^c)\,.
$$
\end{proposition}

\begin{proof}
By stationarity, $g_Q=g_{Q_0}$ and $\E\|M_Q-I\|_{\rm op}^2\le\eps^2$ for every $Q\in\mathcal{Q}$. Since $R$ divides $m/\beta$, we may partition each $Q$ into cubes of side length $R$. Applying Proposition~\ref{gluing} to both partitions and using~\eqref{Jid}, we obtain
$$
0\le g_{D_L}\le g_{Q_0}\le g_{D_R}\,.
$$
To prove~\eqref{decay}, we estimate $g_{D_L}$ in terms of $g_{Q_0}-g_{D_L}$. We do so by testing the adjoint equation on $D_L$ and estimating the mean flux on each $Q\in\mathcal{Q}$.

\emph{Step 1. A Poincar\'e inequality on rectangular cells.}
We call $h:U\to\R$ adjoint-harmonic on $U$ if $h\in\Acal^*(U)$, as defined in Section~\ref{sec:coarse}. For such a function we define the flux by
$$
J_h^U=-\a_U^t\nabla h=-\nu\nabla h+\k_U\nabla h\,.
$$
For a rectangular cell $B\subseteq U$, we compute $J_h^B$ with $\k_B$ and the restriction of $h$ to $B$. Since all edges and plaquettes containing $x\in B^\circ$ lie in $B$ and have weight one in both cells, we have
\begin{align}
\label{eq:adjoint.restriction}
(\nabla_B^*J_h^B)(x)=(\nabla_U^*J_h^U)(x)=0
\quad\text{for }x\in B^\circ\,.
\end{align}

Suppose that $M_B\le C_0I$. Then $\bfA(B)\le C_0\bfA_1$ and, by~\eqref{dual},
$$
\bfA_*(B)=S\bfA(B)^{-1}S
\ge C_0^{-1}S\bfA_1^{-1}S=C_0^{-1}\bfA_1\,.
$$
By~\eqref{eq:adjoint.restriction}, the pair $(\nabla h,J_h^B)$ is admissible in~\eqref{freevar} with means $\langle\nabla h\rangle_B$ and $\langle J_h^B\rangle_B$. Using $J_h^B-\k_B\nabla h=-\nu\nabla h$ in~\eqref{freevar}, we obtain
\begin{align}
\label{eq:contract.cell}
|\shom^{1/2}\langle\nabla h\rangle_B|^2
+|\shom^{-1/2}\langle J_h^B\rangle_B|^2
\le2C_0\nu\|\nabla h\|_B^2\,.
\end{align}

Let $U$ have side lengths $r_1=r_2=r$ and $r_3=r/\beta$. Suppose that $U$ is partitioned into cubes $B$ of side length $a$ and that $M_B\le C_0I$ on each cube. We claim that for every adjoint-harmonic function $h$ on $U$,
\begin{align}
\label{anpoin}
\|h-\langle h\rangle_U\|_U
\le C\big(a+r\sqrt{\nu/\bar s}\big)\|\nabla h\|_U\,.
\end{align}
By additivity of the vertex weights, we have
\begin{align}
\label{eq:cell.variance}
\|h-\langle h\rangle_U\|_U^2
=\sum_B\frac{|B|}{|U|}
\left(\|h-\langle h\rangle_B\|_B^2
+|\langle h\rangle_B-\langle h\rangle_U|^2\right)\,.
\end{align}
Applying the weighted Poincar\'e inequality on each $B$ as in~\eqref{eq:scaled.potentials} and summing over $B$, we bound the first sum by $Ca^2\|\nabla h\|_U^2$.

To estimate the second sum, we compare the means of $h$ on cubes in the same row. For $B=b+D_a$ and $t\in\{0,\ldots,a\}$, we set
$$
h_{B,i}(t)=\frac1{a^2}\sum_{\substack{x\in B\\x_i=b_i}}w_B(x,i)h(x+te_i)\,.
$$
By~\eqref{weights}, the edge weights are constant along each line parallel to $e_i$ and
$$
\langle h\rangle_B=\frac1a\left(\tfrac12h_{B,i}(0)
+\sum_{t=1}^{a-1}h_{B,i}(t)+\tfrac12h_{B,i}(a)\right)\,.
$$
Summing the differences along these lines and applying the Cauchy--Schwarz inequality, we obtain
\begin{align}
\label{eq:face.means}
h_{B,i}(a)-h_{B,i}(0)&=a(\langle\nabla h\rangle_B)_i\,,\\
|\langle h\rangle_B-h_{B,i}(0)|^2
&\le\max_{0\le t\le a}|h_{B,i}(t)-h_{B,i}(0)|^2
\le a^2\|\nabla h\|_B^2\,.\notag
\end{align}
We write $\mathcal I_i(B)$ for the row of $r_i/a$ cubes obtained by translating $B$ by integer multiples of $ae_i$ within $U$. For consecutive cubes we have $h_{B,i}(a)=h_{B+ae_i,i}(0)$. Summing~\eqref{eq:face.means} along the row and applying the Cauchy--Schwarz inequality, we obtain for $B'\in\mathcal I_i(B)$
$$
|h_{B,i}(0)-h_{B',i}(0)|^2
\le ar_i\sum_{B''\in\mathcal I_i(B)}|(\langle\nabla h\rangle_{B''})_i|^2\,.
$$

The second sum in~\eqref{eq:cell.variance} is half the average of $|\langle h\rangle_B-\langle h\rangle_{B'}|^2$ over all ordered pairs of cubes. For each pair, we replace the three components of the lower corner of $B$ successively by those of $B'$. At step $i$, each ordered pair of cubes in the same row parallel to $e_i$ occurs equally often. Applying the Cauchy--Schwarz inequality to the three differences and using~\eqref{eq:face.means} and the preceding estimate, we obtain
\begin{align*}
\sum_B\frac{|B|}{|U|}|\langle h\rangle_B-\langle h\rangle_U|^2
&\le\frac32\sum_i\sum_B\frac{|B|}{|U|}\frac a{r_i}
\sum_{B'\in\mathcal I_i(B)}|\langle h\rangle_B-\langle h\rangle_{B'}|^2\\
&\le C\sum_B\frac{|B|}{|U|}
\left(a^2\|\nabla h\|_B^2+\sum_i r_i^2|(\langle\nabla h\rangle_B)_i|^2\right)\\
&\le C(a^2+r^2\nu/\bar s)\|\nabla h\|_U^2\,.
\end{align*}
In the last line we used $r_i^2\le r^2\shom_{ii}/\bar s$ and~\eqref{eq:contract.cell}. Substituting in~\eqref{eq:cell.variance}, we obtain~\eqref{anpoin}.

\emph{Step 2. The mean flux on each rectangular cell.}
Let $z_U$ be a maximizer in~\eqref{Jdef} for $P=\bfA_1^{-1/2}(p,p)$ and write $z=z_{D_L}$. In the notation of Section~\ref{sec:coarse}, by~\eqref{psi} and~\eqref{Jid} we have
$$
\nabla z_U=\nabla\psi_U-F_U\,,\quad
\nu\|\nabla z_U\|_U^2=(p,p)\cdot(M_U-I)(p,p)\,,\quad
g_U=\nu\E\|\nabla z_U\|_U^2\,.
$$
Recalling that $Y_U=(\sqrt\nu F_U,\sqrt\nu\nabla\psi_U)$ and applying~\eqref{strict} to the partition $\mathcal{Q}$, we obtain
\begin{align}
\label{eq:adjoint.energy.comparison}
\nu\|\nabla z-\nabla z_Q\|_Q^2&\le2\|Y_{D_L}-Y_Q\|_Q^2
\quad\text{for }Q\in\mathcal{Q}\,,\\
\E\sum_{Q\in\mathcal{Q}}\frac{|Q|}{|D_L|}\|Y_{D_L}-Y_Q\|_Q^2
&=g_{Q_0}-g_{D_L}\,.\notag
\end{align}

By~\eqref{psi}, we have
$$
J_{z_Q}^Q=-\a_Q^t(\nabla\psi_Q-F_Q)
=\nu F_Q+\k_Q\nabla\psi_Q-\g_Q\,.
$$
Taking the means of $J_{z_Q}^Q$ and $\nabla z_Q$ and using~\eqref{eq:cell.mean.response} together with $\langle F_Q\rangle_Q=\shom^{-1/2}p$ and $\langle\g_Q\rangle_Q=\shom^{1/2}p$, we obtain
\begin{align}
\label{fluxder}
\big(\shom^{-1/2}\langle J_{z_Q}^Q\rangle_Q,\shom^{1/2}\langle\nabla z_Q\rangle_Q\big)
=(M_Q-I)(p,p)\,.
\end{align}
On $\mathcal G$, by subadditivity over the cubes $B$ in $Q$, we have $M_Q\le C_0I$. By~\eqref{eq:adjoint.restriction}, $z-z_Q$ is adjoint-harmonic on $Q$. Writing $J_z^Q=J_{z-z_Q}^Q+J_{z_Q}^Q$ and applying~\eqref{eq:contract.cell} and~\eqref{fluxder}, we obtain on $\mathcal G$
$$
|\shom^{-1/2}\langle J_z^Q\rangle_Q|^2
\le4C_0\nu\|\nabla z-\nabla z_Q\|_Q^2
+4|p|^2\|M_Q-I\|_{\rm op}^2\,.
$$
Averaging over $Q\in\mathcal{Q}$, taking expectations and using~\eqref{eq:adjoint.energy.comparison}, we obtain
\begin{align}
\label{fluxmean}
\E\left[\one_{\mathcal G}\sum_{Q\in\mathcal{Q}}\frac{|Q|}{|D_L|}
|\shom^{-1/2}\langle J_z^Q\rangle_Q|^2\right]
\le C\big(g_{Q_0}-g_{D_L}+\eps^2|p|^2\big)\,.
\end{align}

We also estimate the second moment of the energy without restricting to $\mathcal G$. By~\eqref{strict}, we have
$$
0\le\nu\|\nabla z\|_{D_L}^2
\le\sum_{Q\in\mathcal{Q}}\frac{|Q|}{|D_L|}(p,p)\cdot(M_Q-I)(p,p)
\le2|p|^2\sum_{Q\in\mathcal{Q}}\frac{|Q|}{|D_L|}\|M_Q-I\|_{\rm op}\,.
$$
Applying Minkowski's inequality and using the assumption on $M_{Q_0}$, we obtain
\begin{align}
\label{eq:adjoint.second.moment}
\big\|\nu\|\nabla z\|_{D_L}^2\big\|_2\le2\eps|p|^2\,.
\end{align}

\emph{Step 3. Testing the adjoint equation.}
We partition $D_L$ into slabs $W$ of side lengths $L_1=L_2=L$ and $L_3=L/\beta$. Since $m$ divides $L$, each $Q\in\mathcal{Q}$ is contained in a single slab. We choose a smooth function $\xi:\R\to[0,1]$ supported in $(0,1)$ and equal to one on $[1/4,3/4]$. On each slab $W$ with lower corner $b$, we set
$$
\chi(x)=\prod_{i=1}^3\xi\left(\frac{x_i-b_i}{L_i}\right)
\quad\text{for }x\in W\,,\quad
V(e)=(z_e-\langle z\rangle_W)\nabla_i\chi(x)
\quad\text{for }e=(x,i)\subset W\,.
$$
Both $\chi$ and $V$ vanish on the common faces of adjacent slabs. Within each slab we have
$$
|\nabla_i\chi|\le C/L_i\,,\quad
|\nabla_j\nabla_i\chi|\le C/(L_iL_j)
\quad\text{for }1\le i,j\le3\,.
$$
We test the adjoint equation for $z$ with the function equal to $\chi(z-\langle z\rangle_W)$ on each $W$. This function vanishes on $\partial D_L$ and, by~\eqref{product}, its gradient is $\chi_e\nabla z+V$. Using $\langle\chi_e\nabla z+V,J_z^{D_L}\rangle_{D_L}=0$, we obtain
$$
\nu\langle\chi_e\nabla z,\nabla z\rangle_{D_L}
=\langle V,J_z^{D_L}\rangle_{D_L}
+\langle\chi_e\nabla z,\k_{D_L}\nabla z\rangle_{D_L}\,.
$$
On each plaquette $f=(x,i,j)$ in~\eqref{stream}, we subtract $\chi(x)$ from the four values $\chi_e$ in the first field. By antisymmetry, the contribution of $\chi(x)\nabla z$ on $f$ is zero. Using $|\chi_e-\chi(x)|\le C\beta/L$ for $e\subset f$ and summing over the plaquettes, we obtain
\begin{align*}
|\langle\chi_e\nabla z,\k_{D_L}\nabla z\rangle_{D_L}|
&\le\frac{CK_*\beta}{L|D_L|}\sum_{f\subset D_L}w_{D_L}(f)\sum_{e\subset f}|\nabla z(e)|^2\\
&\le CK_*\frac{\beta}{L}\|\nabla z\|_{D_L}^2\,,
\end{align*}
where in the last line we used $\sum_{f\supset e}w_{D_L}(f)=4w_{D_L}(e)$ by~\eqref{weights}. Thus
\begin{align}
\label{loccont}
\nu\langle\chi_e\nabla z,\nabla z\rangle_{D_L}
\le|\langle V,J_z^{D_L}\rangle_{D_L}|+CK_*\frac{\beta}{L}\|\nabla z\|_{D_L}^2\,.
\end{align}

For each $i$, half the sum of the weights of the $i$-edges incident to a vertex equals the weight of that vertex. Thus, for every $h:U\to\R$, we have
\begin{align}
\label{eq:cutoff.edge.mean}
\frac1{|U|}\sum_{x:\,(x,i)\subset U}w_U(x,i)h_{(x,i)}
=\langle h\rangle_U\,.
\end{align}
Since $|h_e|^2\le(|h|^2)_e$ and $\sqrt{\shom_{ii}}/L_i\le2\sqrt{\bar s}/L$, applying~\eqref{eq:cutoff.edge.mean} and then~\eqref{anpoin} on each slab, we obtain on $\mathcal G$
\begin{align}
\label{eq:cutoff.norm}
\|\shom^{1/2}V\|_{D_L}^2
&\le\frac{C\bar s}{L^2}\sum_W\frac{|W|}{|D_L|}\|z-\langle z\rangle_W\|_W^2\notag\\
&\le C\left(\nu+\frac{a^2\bar s}{L^2}\right)\|\nabla z\|_{D_L}^2\,.
\end{align}

Let $Q\in\mathcal{Q}$ lie in the slab $W$. For two $i$-edges of $Q$ with base points $x,y$, a shortest path between $x$ and $y$ in $Q$ has at most $mL_j/L$ steps parallel to $e_j$. Summing the second differences of $\chi$ along this path, we obtain
$$
\sqrt{\shom_{ii}}\,|\nabla_i\chi(x)-\nabla_i\chi(y)|
\le C\sqrt{\shom_{ii}}\sum_{j=1}^3\frac{mL_j/L}{L_iL_j}
\le C\sqrt{\bar s}\,\frac m{L^2}\,.
$$
On the edges of $Q$, we write
\begin{align*}
V-(\langle z\rangle_Q-\langle z\rangle_W)\langle\nabla\chi\rangle_Q
&=(z_e-\langle z\rangle_Q)\nabla\chi\\
&\quad+(\langle z\rangle_Q-\langle z\rangle_W)(\nabla\chi-\langle\nabla\chi\rangle_Q)\,.
\end{align*}
The mean $\langle V\rangle_Q$ minimizes $\|\shom^{1/2}(V-c)\|_Q^2$ over constant fields $c\in\R^3$. Applying~\eqref{eq:cutoff.edge.mean} to the first term and using $|\langle z\rangle_Q-\langle z\rangle_W|^2\le\|z-\langle z\rangle_W\|_Q^2$ in the second, we obtain on $\mathcal G$
\begin{align}
\label{eq:cutoff.variance}
\sum_{Q\in\mathcal{Q}}\frac{|Q|}{|D_L|}\|\shom^{1/2}(V-\langle V\rangle_Q)\|_Q^2
&\le\frac{C\bar s}{L^2}\sum_{Q\in\mathcal{Q}}\frac{|Q|}{|D_L|}\|z-\langle z\rangle_Q\|_Q^2\notag\\
&\quad+\frac{C\bar s m^2}{L^4}\sum_W\frac{|W|}{|D_L|}\|z-\langle z\rangle_W\|_W^2\notag\\
&\le C\left(\frac{m^2\nu}{L^2}+\frac{a^2\bar s}{L^2}\right)\|\nabla z\|_{D_L}^2\,.
\end{align}
In the last line we applied~\eqref{anpoin} on each $Q$ and each $W$.

\emph{Step 4. Estimate of $\langle V,J_z^{D_L}\rangle_{D_L}$.}
By~\eqref{weights} and~\eqref{eq:stream.partition}, we have
$$
w_{D_L}(e)J_z^{D_L}(e)=\sum_{\substack{Q\in\mathcal{Q}\\e\subset Q}}w_Q(e)J_z^Q(e)
\quad\text{for every }e\subset D_L\,.
$$
Multiplying by $V(e)$, summing over the edges and writing $V=\langle V\rangle_Q+(V-\langle V\rangle_Q)$ on $Q$, we obtain
\begin{align}
\label{eq:cutoff.pairing}
\langle V,J_z^{D_L}\rangle_{D_L}
=\sum_{Q\in\mathcal{Q}}\frac{|Q|}{|D_L|}\left(
\langle V\rangle_Q\cdot\langle J_z^Q\rangle_Q
+\langle V-\langle V\rangle_Q,J_z^Q\rangle_Q\right)\,.
\end{align}
For both choices of $\shom$, we have $\|\shom^{-1/2}\|_{\rm op}\le\min\{\nu^{-1/2},\beta/\sqrt{\bar s}\}$. By~\eqref{eq:stream.local.bound} and Jensen's inequality, we obtain
$$
|\shom^{-1/2}\langle J_z^Q\rangle_Q|
\le\|\shom^{-1/2}J_z^Q\|_Q
\le C(\nu+K_*)\min\{\nu^{-1/2},\beta/\sqrt{\bar s}\}\|\nabla z\|_Q\,.
$$
On $\mathcal G$, applying the Cauchy--Schwarz inequality and~\eqref{eq:cutoff.variance} to the second sum in~\eqref{eq:cutoff.pairing}, we obtain
\begin{align*}
\left|\sum_{Q\in\mathcal{Q}}\frac{|Q|}{|D_L|}\langle V-\langle V\rangle_Q,J_z^Q\rangle_Q\right|
&\le C\frac{a\sqrt{\bar s}+m\sqrt\nu}{L}\|\nabla z\|_{D_L}
\left(\sum_{Q\in\mathcal{Q}}\frac{|Q|}{|D_L|}\|\shom^{-1/2}J_z^Q\|_Q^2\right)^{1/2}\\
&\le C\frac mL(\nu+K_*)\|\nabla z\|_{D_L}^2\,,
\end{align*}
since $(a\sqrt{\bar s}+m\sqrt\nu)\min\{\nu^{-1/2},\beta/\sqrt{\bar s}\}\le a\beta+m\le2m$.

For the first sum in~\eqref{eq:cutoff.pairing}, we apply the Cauchy--Schwarz inequality and use~\eqref{eq:cutoff.norm} in the form
$$
\left(\sum_{Q\in\mathcal{Q}}\frac{|Q|}{|D_L|}|\shom^{1/2}\langle V\rangle_Q|^2\right)^{1/2}
\le\|\shom^{1/2}V\|_{D_L}
\le C\left(\sqrt\nu+\frac{a\sqrt{\bar s}}L\right)\|\nabla z\|_{D_L}\,.
$$
We estimate the term with coefficient $a\sqrt{\bar s}/L$ as above. Substituting in~\eqref{loccont} and using $\beta\le m$, we obtain on $\mathcal G$
\begin{align}
\label{localflux}
\nu\langle\chi_e\nabla z,\nabla z\rangle_{D_L}
&\le C\sqrt\nu\|\nabla z\|_{D_L}
\left(\sum_{Q\in\mathcal{Q}}\frac{|Q|}{|D_L|}|\shom^{-1/2}\langle J_z^Q\rangle_Q|^2\right)^{1/2}\notag\\
&\quad+C\frac mL(1+K_*/\nu)\nu\|\nabla z\|_{D_L}^2\,.
\end{align}

\emph{Step 5. Contraction.}
Since $4m$ divides $L$, the central rectangle $\prod_{i=1}^3\{b_i+L_i/4,\ldots,b_i+3L_i/4\}$ in each slab $W$ is a union of cells $Q\in\mathcal{Q}$. On every edge of these cells we have $\chi_e=1$, and their total volume over all slabs is $|D_L|/8$. Using stationarity for the lower bound and~\eqref{eq:adjoint.energy.comparison} for the upper bound, we obtain
\begin{align}
\label{eq:cutoff.energy}
\tfrac18 g_{Q_0}
&\le\E\sum_{Q\in\mathcal{Q}}\frac{|Q|}{|D_L|}\nu\langle\chi_e\nabla z_Q,\nabla z_Q\rangle_Q\notag\\
&\le2\E\big[\nu\langle\chi_e\nabla z,\nabla z\rangle_{D_L}\big]
+4(g_{Q_0}-g_{D_L})\,.
\end{align}

On $\mathcal G$ we apply~\eqref{localflux}, and on $\mathcal G^c$ we use $0\le\chi_e\le1$. Applying the Cauchy--Schwarz inequality and using~\eqref{fluxmean} and~\eqref{eq:adjoint.second.moment}, we obtain
\begin{align*}
\E\big[\nu\langle\chi_e\nabla z,\nabla z\rangle_{D_L}\big]
&\le C\sqrt{g_{D_L}}\sqrt{g_{Q_0}-g_{D_L}+\eps^2|p|^2}\\
&\quad+C\eps|p|^2\left[\frac mL(1+\nu^{-1}\|K_*\|_2)+\Pp(\mathcal G^c)^{1/2}\right]\,.
\end{align*}
By Young's inequality, the first line is at most $\tfrac1{32}g_{D_L}+C(g_{Q_0}-g_{D_L}+\eps^2|p|^2)$. By the definition of $\mathcal R$, the second line is at most $C(\eps^2+\mathcal R)|p|^2$. Substituting in~\eqref{eq:cutoff.energy} and using $g_{D_L}\le g_{Q_0}\le g_{D_R}$, we obtain for some $C_1\ge1$ depending only on $C_0$
$$
\tfrac12g_{D_L}\le C_1(g_{D_R}-g_{D_L})+C(\eps^2+\mathcal R)|p|^2\,.
$$
Rearranging, we obtain~\eqref{decay} with $\theta=C_1/(C_1+1/2)$.
\end{proof}

\subsection{Comparison of the effective diffusivities at two cutoffs}\label{sec:cutoffs}

Let $R\le L$ be dyadic lengths and set $\bar s=\bar s_{R,*}(D_R)$. To compare the two cutoffs, we first keep $\shom=\shom_R$ in~\eqref{fourier} and~\eqref{delta}. We write
$$
\phi_i^{R,L}=(P_R-P_L)\phi_i\,,\quad
\k^{R,L}=\k_L-\k_R\,,\quad
\k_U^{R,L}=\k_{L,U}-\k_{R,U}\,.
$$
On each transverse torus, the Fourier transforms of $\phi_i^{R,L}$ and $\k_{ij}^{R,L}=\k_{L,ij}-\k_{R,ij}$ are supported in $L^{-1}<|\theta|\le R^{-1}$. We write $\k_{ij}^{R,L}(x)=\k_{ij}^{R,L}(\tau_x\omega)$ and $\phi_i^{R,L}(x)=\phi_i^{R,L}(\tau_x\omega)$. Throughout this subsection we sum over dyadic lengths $\rho$ such that $R<\rho\le L$. We set
\begin{align}
\label{st}
h=\log(L/R)\,,\quad
t=\begin{cases}
\bar s^{-1/2}\nu^{-3/2}&\text{when }d_{\rm fix}=2\,,\\
(\nu\bar s)^{-1}&\text{when }d_{\rm fix}=3\,,
\end{cases}
\quad b=\frac{2h\nu t}{\pi\bar s}\,.
\end{align}
In the notation of Section~\ref{sec:effective}, we have $f(\bar s,\nu)=t(1+\nu\log\bar s/\bar s)$.

\begin{proposition}\label{steps}
Assume~\eqref{range}. There exist $\nu_0\ge3$, $M>0$ and $\theta\in(0,1)$ such that for $\nu\ge\nu_0$ and $\delta_R\le\bar s^{-1/8}$, we have
\begin{align}
\label{short}
\delta_L
&\le\theta\delta_R+C f(\bar s,\nu)
\quad\text{when }|h-M\log\bar s|\le\log 2\,,\notag\\
\delta_L+\left|\frac{\bar s_{L,*}(D_L)}{\bar s}-1\right|
&\le C\big(\delta_R+f(\bar s,\nu)\big)
\quad\text{when }h\le M\log\bar s+\log 2\,.
\end{align}
Let $C_*>0$ be fixed. When $\delta_R\le C_*f(\bar s,\nu)$ and $\nu$ is sufficiently large, we have
\begin{align}
\label{wide}
\left|\frac{\bar s_{L,*}(D_L)}{\bar s}-1-b\right|+\delta_L
&\le\begin{cases}
C\bar s^{-1/4}\nu^{-3/4}&\text{when }d_{\rm fix}=2\text{ and }h\le\bar s^{11/8}+\log 2\,,\\
C\bar s^{-1/2}&\text{when }d_{\rm fix}=3\text{ and }h\le\bar s^{7/4}+\log 2\,.
\end{cases}
\end{align}
\end{proposition}

In~\eqref{short} we may replace $\log 2$ by any fixed positive constant by increasing $\nu_0$. In~\eqref{wide} the lower bound on $\nu$ and the constant $C$ may also depend on $C_*$. By~\eqref{st}, we compare $\bar s_{L,*}(D_L)-\bar s$ with $\bar s b$, which equals $2h/(\pi\sqrt{\nu\bar s})$ when $d_{\rm fix}=2$ and $2h/(\pi\bar s)$ when $d_{\rm fix}=3$.

To compare the mean matrices, we construct admissible fields at cutoff $L$ from the minimizers at cutoff $R$. For the corresponding comparison of diffusivities in the continuum, see~\cite[Proposition~5.2]{ABK}. For Rademacher random variables, linear forms with disjoint Fourier supports need not be independent. We estimate the joint moments of the minimizing fields and the linear forms supported in $L^{-1}<|\theta|\le R^{-1}$ by Propositions~\ref{joint} and~\ref{concen}.

For each rectangular cell $U$, we set
$$
M_U=\bfA_1^{-1/2}\bfA_L(U)\bfA_1^{-1/2}\,,\quad
N_L=\E M_{D_L}\,,\quad
N_R=\bfA_1^{-1/2}\E[\bfA_R(D_R)]\bfA_1^{-1/2}\,.
$$
Thus we compute $\E M_{D_R}$ and $N_R$ on the same cube $D_R$ at cutoffs $L$ and $R$, respectively. By~\eqref{canon} and~\eqref{delta}, we have
\begin{align}
\label{eq:cutoffs.fine.mean}
I\le N_R\le(1+\delta_R)I\,,\quad
\tr(N_R-I)=\delta_R\,,\quad
N_R(0,q)=(0,q)\quad\text{for }q\in\R^3\,.
\end{align}
By~\eqref{dual} and $S\bfA_1^{-1}S=\bfA_1$, we have $M_U\ge SM_U^{-1}S$. Taking expectations and using $x\cdot M_U^{-1}x=\sup_{y\in\R^6}(2x\cdot y-y\cdot M_Uy)$, we obtain
\begin{align}
\label{eq:cutoffs.mean.dual}
N_L\ge S\E[M_{D_L}^{-1}]S\ge SN_L^{-1}S\,.
\end{align}

\subsubsection{Estimates for the potentials at cutoff $R$}

On a cube $Q$ of side length $R$, we write $u_Q(c),\psi_Q(c)$ and $Y_Q(c)$ for the potentials and the transformed minimizer in Section~\ref{sec:coarse} with $P=\bfA_1^{-1/2}c$ and stream matrix $\k_{R,Q}$. We first prove two identities valid for every $\nu>0$ and every positive diagonal matrix $\shom$.

We take $T=T_Q$ with $\s=\nu I$ and $\k_Q=\k_{R,Q}$. For $1\le i\le3$, let $Z_i$ and $W_i$ minimize~\eqref{energy} for the normalized data $(e_i,0)$ and $(0,e_i)$, respectively. For either minimizer $Z=(F_Z,\g_Z)$, we write $F_Z=\langle F_Z\rangle_Q+\nabla u_Z$ with $u_Z=0$ on $\partial Q$ and let $\psi_Z$ be the potential in~\eqref{psi}.

We now allow the flux to be any solenoidal field on $Q$. Let $\bar Z_i$ minimize $\|TZ\|_Q^2$ over pairs $Z=(F_Z,\g_Z)$ satisfying
$$
F_Z-\shom^{-1/2}e_i\in\Lpoto(Q)\,,\quad
\nabla_Q^*\g_Z=0\quad\text{in }Q^\circ\,.
$$
We write $F_{\bar Z_i}=\shom^{-1/2}e_i+\nabla u_{\bar Z_i}$ with $u_{\bar Z_i}=0$ on $\partial Q$. Varying the flux in $\Lpoto(Q)^\perp$, we obtain
$$
\nu^{-1}(\g_{\bar Z_i}-\k_{R,Q}F_{\bar Z_i})=\nabla\psi_{\bar Z_i}\,,\quad
\psi_{\bar Z_i}|_{\partial Q}=0\,.
$$
For $Z=Z_i$ or $Z=\bar Z_i$, using $T^tST=S$ and~\eqref{adjoint}, we obtain
$$
\langle TZ,STW_i\rangle_Q
=\langle F_Z,\g_{W_i}\rangle_Q+\langle\g_Z,\nabla u_{W_i}\rangle_Q
=(\shom^{-1/2}e_i)\cdot(\shom^{1/2}e_i)=1\,.
$$
Indeed, $\g_{W_i}-\shom^{1/2}e_i\in\Lsolo(Q)$, $\g_Z$ is solenoidal and $u_{W_i}$ vanishes on $\partial Q$. Expanding $\|TZ_i-STW_i\|_Q^2$, we obtain
\begin{align}
\label{pairen}
\|TZ_i\|_Q^2+\|TW_i\|_Q^2-2
&=\nu\|F_{W_i}-\nabla\psi_{Z_i}\|_Q^2
+\nu\|\nabla\psi_{W_i}-F_{Z_i}\|_Q^2\,.
\end{align}
By the first variation at $\bar Z_i$, we have $\langle T(Z_i-\bar Z_i),T\bar Z_i\rangle_Q=0$. Since $\langle T(Z_i-\bar Z_i),STW_i\rangle_Q=0$ as well, we obtain
\begin{align}
\label{relaxen}
\|TZ_i\|_Q^2+\|TW_i\|_Q^2-2
&=\|T(Z_i-\bar Z_i)\|_Q^2+\|T\bar Z_i-STW_i\|_Q^2\,.
\end{align}

\begin{lemma}\label{potbounds}
Assume~\eqref{range} and $\nu\ge3$. For every $c\in\R^6$, we have
\begin{align}
\label{pot}
\E\|u_Q(c)/R\|_Q^2\le C(\bar s^{-1}+\delta_R/\nu)|c|^2\,.
\end{align}
\end{lemma}

\begin{proof}
By stationarity and~\eqref{eq:cutoffs.fine.mean}, we have
$$
\sum_{i=1}^3\E[\|TZ_i\|_Q^2+\|TW_i\|_Q^2-2]=\delta_R\,.
$$
The two terms on the right of~\eqref{relaxen} bound $\nu\|\nabla(u_{Z_i}-u_{\bar Z_i})\|_Q^2$ and $\nu\|\nabla(u_{W_i}-\psi_{\bar Z_i})\|_Q^2$, respectively. Both differences vanish on $\partial Q$. Applying the Poincar\'e inequality as in~\eqref{eq:scaled.potentials}, we obtain
$$
\sum_{i=1}^3\E\left[
\left\|\frac{u_{Z_i}-u_{\bar Z_i}}R\right\|_Q^2+
\left\|\frac{u_{W_i}-\psi_{\bar Z_i}}R\right\|_Q^2\right]
\le C\delta_R/\nu\,.
$$

It remains to estimate $u_{\bar Z_i}$ and $\psi_{\bar Z_i}$. We set $p_0=\shom^{-1/2}e_i$. By the first variation as in~\eqref{euler} and the condition on $\g_{\bar Z_i}$, we have in $Q^\circ$
$$
\nabla_Q^*(\nu F_{\bar Z_i}+\k_{R,Q}\nabla\psi_{\bar Z_i})=0\,,\quad
\nabla_Q^*(\k_{R,Q}F_{\bar Z_i}+\nu\nabla\psi_{\bar Z_i})=0\,.
$$
Adding and subtracting these equations, we obtain
$$
\nabla_Q^*(\nu I\pm\k_{R,Q})
\nabla(p_0\cdot x+u_{\bar Z_i}\pm\psi_{\bar Z_i})=0
\quad\text{in }Q^\circ\,.
$$
Let $\mathcal A=\{\max_{x\in Q,\,1\le j\le3}|(P_R\phi_j)(\tau_x\omega)|\le1\}$. For either sign, by~\eqref{rep} the jump rate of $-\tfrac12\nabla_Q^*(\nu I\pm\k_{R,Q})\nabla$ from $x\in Q^\circ$ to $x+\sigma e_j$ satisfies on $\mathcal A$
$$
\tfrac12\big(\nu\pm\sigma(\phi_j-P_R\phi_j)(\tau_x\omega)\big)
\ge(\nu-2)/2>0\quad\text{for }\sigma\in\{-1,1\}\,.
$$
For $i\le d_{\rm fix}$, applying the maximum principle with boundary values $p_0\cdot x$, we obtain on $\mathcal A$
$$
\|u_{\bar Z_i}\pm\psi_{\bar Z_i}\|_\infty
\le\max_{x\in Q}p_0\cdot x-\min_{x\in Q}p_0\cdot x
=R/\sqrt{\bar s}\,.
$$
For $i>d_{\rm fix}$, the affine function $x\mapsto p_0\cdot x$ solves both equations by~\eqref{rep}. Subtracting this solution, testing with $u_{\bar Z_i}\pm\psi_{\bar Z_i}$ and using antisymmetry, we obtain $\nu\|\nabla(u_{\bar Z_i}\pm\psi_{\bar Z_i})\|_Q^2=0$. Thus $u_{\bar Z_i}=\psi_{\bar Z_i}=0$ without restricting to $\mathcal A$.

By Parseval's identity, $\|P_R\phi_j\|_2^2\le CR^{-2}$. Applying~\eqref{signmom} and taking the union over $x$ and $j$, we obtain $\Pp(\mathcal A^c)\le CR^3e^{-cR^2}$. Since $\langle\nabla u_{\bar Z_i}\rangle_Q=0$, we have
$$
\nu\big(\|\nabla u_{\bar Z_i}\|_Q^2+\|\nabla\psi_{\bar Z_i}\|_Q^2\big)
\le\|T\bar Z_i\|_Q^2\le\|TZ_i\|_Q^2\,.
$$
Applying the Poincar\'e and Cauchy--Schwarz inequalities and using~\eqref{rough} and~\eqref{range}, we obtain
$$
\E\left[\one_{\mathcal A^c}
\big(\|u_{\bar Z_i}/R\|_Q^2+\|\psi_{\bar Z_i}/R\|_Q^2\big)\right]
\le C\nu^{-1}\big\|\|TZ_i\|_Q^2\big\|_2\,\Pp(\mathcal A^c)^{1/2}
\le C\bar s^{-1}\,.
$$
Combining the bounds for the six standard basis vectors of $\R^6$ and using linearity in $c$, we obtain~\eqref{pot}.
\end{proof}

\subsubsection{Admissible fields at cutoff $L$}

Let $\mathcal{Q}$ be a partition of a rectangular cell $U$ into cubes $Q$ of side length $R$. Fix $c=(p,q)\in\R^6$ with $|c|\le1$ and let $(F,\g)$ be admissible in~\eqref{energy} on $U$ for $P=\bfA_1^{-1/2}c$. To account for the change in the stream matrix, we set on each $Q\in\mathcal{Q}$
\begin{align}
\label{eq:local.data}
p_Q=\langle F\rangle_Q\,,\quad
q_Q=\langle\g-\k_Q^{R,L}F\rangle_Q\,,\quad
c_Q=(\shom^{1/2}p_Q,\shom^{-1/2}q_Q)\,.
\end{align}
We write the flux of the minimizer at cutoff $R$ for the means $p_Q,q_Q$ as $q_Q+j_Q(c_Q)$, where $j_Q(c_Q)\in\Lsolo(Q)$. To preserve the boundary condition on the flux, we project $\k_Q^{R,L}\nabla u_Q(c_Q)$ onto $\Lsolo(Q)$. With $\Pi_Q$ as in Section~\ref{sec:boundary}, we set
$$
\widetilde F_Q=F+\nabla u_Q(c_Q)\,,\quad
\widetilde\g_Q=\g+j_Q(c_Q)+(I-\Pi_Q)\k_Q^{R,L}\nabla u_Q(c_Q)\,.
$$
Since the functions $u_Q(c_Q)$ vanish on $\partial Q$, they agree on common vertices and together define a function vanishing on $\partial U$. We set $\widetilde F|_Q=\widetilde F_Q$ and
$$
w_U(e)\widetilde\g(e)=\sum_{\substack{Q\in\mathcal{Q}\\e\subset Q}}w_Q(e)\widetilde\g_Q(e)
\quad\text{for }e\subset U\,.
$$
For every $v:U\to\R$, we have
$$
\langle\widetilde\g-\g,\nabla v\rangle_U
=\sum_{Q\in\mathcal{Q}}\frac{|Q|}{|U|}\langle\widetilde\g_Q-\g,\nabla v\rangle_Q=0\,,
$$
since $\widetilde\g_Q-\g\in\Lsolo(Q)$ on each $Q$. Thus $(\widetilde F,\widetilde\g)$ is admissible for $P$ on $U$.

For $c'\in\R^6$, we set
\begin{align}
\label{correct}
E_Q&=\left(\sqrt\nu(F-p_Q),\,
\nu^{-1/2}\big[\g-\k_Q^{R,L}F-q_Q-\k_{R,Q}(F-p_Q)\big]\right)\,,\notag\\
D_Q(c')&=\left(0,\nu^{-1/2}\Pi_Q\k_Q^{R,L}\nabla u_Q(c')\right)\,.
\end{align}
Substituting $\k_{L,Q}=\k_{R,Q}+\k_Q^{R,L}$, we obtain
$$
\left(\sqrt\nu\,\widetilde F_Q,\nu^{-1/2}(\widetilde\g_Q-\k_{L,Q}\widetilde F_Q)\right)
=Y_Q(c_Q)+E_Q-D_Q(c_Q)\,.
$$
By~\eqref{eq:stream.partition}, on each edge $e$ the transformed pair on $U$ is the average of these pairs with weights $w_Q(e)/w_U(e)$. Applying Jensen's inequality in~\eqref{energy}, we obtain
\begin{align}
\label{trial}
c\cdot M_Uc\le\sum_{Q\in\mathcal{Q}}\frac{|Q|}{|U|}\|Y_Q(c_Q)+E_Q-D_Q(c_Q)\|_Q^2\,.
\end{align}

To estimate $D_Q(c')$, we test against gradients on $Q$. Using antisymmetry, the zero boundary values of $u_Q(c')$ and~\eqref{rep}, we obtain for every $v:Q\to\R$
\begin{align}
\label{proj}
\langle\k_Q^{R,L}\nabla u_Q(c'),\nabla v\rangle_Q
&=-\langle u_Q(c'),\nabla_Q^*\k_Q^{R,L}\nabla v\rangle_Q\notag\\
&=\frac1{|Q|}\sum_{x\in Q^\circ}u_Q(c')(x)
\sum_{j=1}^3\phi_j^{R,L}(x)[v(x+e_j)-v(x-e_j)]\,.
\end{align}
For $x\in Q^\circ$, we have $v(x+e_j)-v(x-e_j)=\nabla_jv(x)+\nabla_jv(x-e_j)$, and both edges have weight one. Applying the Cauchy--Schwarz inequality and taking the supremum over $\|\nabla v\|_Q\le1$, we obtain
\begin{align}
\label{eq:cutoffs.projection}
\|D_Q(c')\|_Q^2
\le\frac C\nu\sum_{j=1}^3\left\|R\phi_j^{R,L}\,\frac{u_Q(c')}R\right\|_Q^2\,.
\end{align}

\subsubsection{Joint moments of the minimizing fields and linear forms in the orientations}

In the rest of this subsection we assume~\eqref{range}, $\nu\ge3$, $\delta_R\le1$ and $b\le1$. We verify the last two conditions in the proofs of~\eqref{short} and~\eqref{wide}. By~\eqref{st}, we have
$$
\bar s^{-2}\le(\nu\bar s)^{-1}\le t\le\nu^{-2}\,,\quad
h\le C\bar s^2\,.
$$
By~\eqref{range}, for any fixed $A,N>0$ we have $\bar s^A R^{-1/2}\le\bar s^{-N}$ for all sufficiently large $\bar s$.

Consider a finite vector of linear forms in the orientations with Fourier support in $L^{-1}<|\theta|\le R^{-1}$. We write $\E_{\rm G}$ for expectation with respect to an independent centered Gaussian vector with the same covariance matrix. Under $\E_{\rm G}$ we replace these forms by the corresponding Gaussian random variables and keep the minimizing fields at cutoff $R$ fixed.

Let $O_Q$ be of the form~\eqref{eq:cell.quadratic} at cutoff $R$ and $\mathcal P$ a polynomial of fixed degree in these forms. We omit the zero forms and normalize the others in $L^2(\Pp)$. If the sum of the absolute values of the coefficients of $\mathcal P$ in the normalized forms is at most $C\bar s^C$, then by Proposition~\ref{joint} with $n=1$ we have
\begin{align}
\label{eq:cutoffs.replacement}
\left|\E[O_Q\mathcal P]-\E[O_Q]\,\E_{\rm G}\mathcal P\right|
\le C\bar s^C R^{-1/2}\,.
\end{align}
Indeed, the Fourier supports are disjoint from those of the plaquette coefficients at cutoff $R$. By Fourier inversion and the Cauchy--Schwarz inequality on the transverse disks of radius $R^{-1}$, each coefficient of a normalized form in the random variables $\omega(z,i)$ is at most $C/R$ in absolute value. Thus~\eqref{eq:joint.forms} holds.

For a corner $x_Q$ of $Q$ and a linear form $Z$ with the above Fourier support, by Section~\ref{sec:rectangles} we have for $x\in Q$
\begin{align}
\label{profiles}
\tau_x Z&=\sum_{\alpha\in\mathbb N_0^3}
\left(\frac{x-x_Q}{R}\right)^\alpha Z_{Q,\alpha}\,,\quad
\widehat Z_{Q,\alpha}(\theta)
=e^{\mathrm i\theta\cdot x_Q}
\frac{(\mathrm iR\theta)^\alpha}{\alpha!}\widehat Z(\theta)\,.
\end{align}
Here the second identity holds on each transverse torus. Since $\|Z_{Q,\alpha}\|_2\le\|Z\|_2/\alpha!$, we have $\sum_\alpha\|Z_{Q,\alpha}\|_2\le e^3\|Z\|_2$. We include the deterministic factors, bounded by one on $Q$, in the operator in~\eqref{eq:cell.quadratic}. We may then apply~\eqref{eq:cutoffs.replacement} to weighted inner products, using~\eqref{eq:scaled.potentials} for the potentials. The tail estimate in Section~\ref{sec:rectangles} justifies passage to the limit.

Let $c'\in\R^6$ have entries that are polynomials of degree at most two in these linear forms and satisfy the coefficient bound above. We claim that
\begin{align}
\label{eq:trial.fine.mean}
\left|\E\|Y_Q(c')\|_Q^2-\E[c'\cdot N_Rc']\right|
&\le C\bar s^C R^{-1/2}\,,\\
\label{projerr}
\E\|D_Q(c')\|_Q^2
&\le C\big((\nu\bar s)^{-1}+\delta_R/\nu^2\big)\E|c'|^2+C\bar s^C R^{-1/2}\,.
\end{align}
To prove~\eqref{eq:trial.fine.mean}, we expand $c'$ in the standard basis $\mathbf e_1,\ldots,\mathbf e_6$ of $\R^6$. By stationarity and polarization of~\eqref{energy}, we have
$$
\E\langle Y_Q(\mathbf e_a),Y_Q(\mathbf e_{a'})\rangle_Q=(N_R)_{aa'}\,.
$$
Applying~\eqref{eq:cutoffs.replacement} with $\mathcal P=c'_a c'_{a'}$ first to this inner product and then to $O_Q=1$, we obtain
$$
\left|\E\left[c'_a c'_{a'}\big(\langle Y_Q(\mathbf e_a),Y_Q(\mathbf e_{a'})\rangle_Q-(N_R)_{aa'}\big)\right]\right|
\le C(1+\|N_R\|_{\rm op})\bar s^C R^{-1/2}\,.
$$
Summing over $a,a'$ and using~\eqref{eq:cutoffs.fine.mean}, we obtain~\eqref{eq:trial.fine.mean}.

To prove~\eqref{projerr}, we apply~\eqref{profiles} to $R\phi_j^{R,L}$ in~\eqref{eq:cutoffs.projection}. By Parseval's identity, $\|R\phi_j^{R,L}\|_2\le C$. Expanding $u_Q(c')=\sum_a c'_a u_Q(\mathbf e_a)$, we obtain weighted inner products of the form
$$
\left\langle\frac{u_Q(\mathbf e_a)}R,
\left(\frac{\,\cdot-x_Q}{R}\right)^{\alpha+\alpha'}
\frac{u_Q(\mathbf e_{a'})}R\right\rangle_Q\,.
$$
Applying~\eqref{eq:scaled.potentials} and~\eqref{eq:cutoffs.replacement} to these inner products and summing over $\alpha,\alpha'$, we obtain
$$
\E\|D_Q(c')\|_Q^2
\le\frac C\nu\sum_j\E\E_{\rm G}
\left\|R\phi_j^{R,L}\,\frac{u_Q(c')}R\right\|_Q^2+C\bar s^C R^{-1/2}\,.
$$
For fixed minimizing fields and $x\in Q$, $u_Q(c')(x)/R$ is a polynomial of degree at most two under $\E_{\rm G}$. Applying~\eqref{gaussquad} and the Cauchy--Schwarz inequality, we obtain
$$
\E_{\rm G}\left|R\phi_j^{R,L}(x)\frac{u_Q(c')(x)}R\right|^2
\le C\E_{\rm G}|c'|^2\sum_{a=1}^6\left|\frac{u_Q(\mathbf e_a)(x)}R\right|^2\,.
$$
We now average over the vertices and the minimizing fields. Applying~\eqref{pot} and using~\eqref{eq:cutoffs.replacement} with $O_Q=1$ to replace $\E_{\rm G}|c'|^2$ by $\E|c'|^2$, we obtain~\eqref{projerr}.

\subsubsection{Bounds for the stream matrices}

For $i\ne j$ and each dyadic length $\rho$ with $R<\rho\le L$, we have
\begin{align}
\label{eq:reference.band}
\frac{\E|\k_{ij}^{(\rho)}|^2}{\shom_{ii}\shom_{jj}}
\le C\frac{\nu t}{\bar s}\,,\quad
\frac{\E|\k_{ij}^{R,L}|^2}{\shom_{ii}\shom_{jj}}\le Cb\,,\quad
\frac{\E|\k_{R,ij}|^2}{\shom_{ii}\shom_{jj}}\le C\,.
\end{align}
For the first bound we apply~\eqref{varband}. For the second we sum over the $h/\log 2$ mutually orthogonal Fourier bands. For the third we apply~\eqref{eq:plaquette.variance}, since $\max\{\shom_{ii},\shom_{jj}\}=\bar s$.

Let $K_Q$ be a stream matrix whose plaquette coefficients $K(f)=K_{ij}(x)$ are centered linear forms in the orientations. Let $G$ be an edge field on $Q$ such that each $G(e)$ is a constant plus a linear form in the same random variables. We claim that
\begin{align}
\label{eq:normalized.stream}
\E\|\shom^{-1/2}K_QG\|_Q^2
\le C\max_{(x,i,j)\subset Q}
\frac{\E|K_{ij}(x)|^2}{\shom_{ii}\shom_{jj}}\,
\E\|\shom^{1/2}G\|_Q^2\,.
\end{align}
By~\eqref{stream}, the plaquette coefficients of $\shom^{-1/2}K_Q\shom^{-1/2}$ are $K_{ij}(x)/\sqrt{\shom_{ii}\shom_{jj}}$. We apply~\eqref{eq:stream.local.bound} to this matrix and $\shom^{1/2}G$. By~\eqref{signmom} and the Cauchy--Schwarz inequality, we have for every $e\subset f$
$$
\E[|K(f)|^2|G(e)|^2]\le C\E|K(f)|^2\,\E|G(e)|^2\,.
$$
Summing over the plaquettes and using $\sum_{f\supset e}w_Q(f)=4w_Q(e)$, we obtain~\eqref{eq:normalized.stream}.

Let $Z_\rho$ be a linear form with Fourier support in the band associated with $\rho$ and write $Z_\rho(x)=Z_\rho(\tau_x\omega)$. Using $|e^{\mathrm i\theta\cdot(x-y)}-1|\le2|x-y|/\rho$ on this band and applying Parseval's identity, we obtain
\begin{align}
\label{eq:coarse.increments}
\E|Z_\rho(x)-Z_\rho(y)|^2\le C\frac{|x-y|^2}{\rho^2}\E|Z_\rho|^2\,.
\end{align}
We now take $K_Q$ with plaquette coefficients $\k_{ij}^{R,L}(x)-\k_{ij}^{R,L}(x_Q)$. By orthogonality of the Fourier bands,~\eqref{eq:reference.band},~\eqref{eq:coarse.increments} and $\sum_\rho(R/\rho)^2\le C$, the maximum in~\eqref{eq:normalized.stream} is at most $C\nu t/\bar s$.

We estimate $E_Q$ in~\eqref{correct} when each $F(e)$ is a constant plus a linear form in the orientations. Since the stream matrix with constant plaquette coefficients acts on a constant field by matrix multiplication, we have
$$
\k_Q^{R,L}F-\big(\k_{ij}^{R,L}(x_Q)\big)_{ij}p_Q
=\k_Q^{R,L}(F-p_Q)+K_Qp_Q\,.
$$
By~\eqref{eq:local.data}, $q_Q$ is the orthogonal projection of $\g-\k_Q^{R,L}F$ onto the constant fields. Thus
\begin{align*}
\|\g-\k_Q^{R,L}F-q_Q\|_Q
&\le\|\g-\langle\g\rangle_Q\|_Q
+\|\k_Q^{R,L}(F-p_Q)\|_Q+\|K_Qp_Q\|_Q\,.
\end{align*}
Applying~\eqref{eq:normalized.stream} to the last two terms and to $\k_{R,Q}(F-p_Q)$ in~\eqref{correct}, and using~\eqref{eq:reference.band} and $b\le1$, we obtain
\begin{align}
\label{eq:osc.general}
\E\|E_Q\|_Q^2
&\le C\frac{\bar s}{\nu}\E\|\shom^{1/2}(F-p_Q)\|_Q^2
+C\nu^{-1}\E\|\g-\langle\g\rangle_Q\|_Q^2\notag\\
&\quad+Ct\,\E\|\shom^{1/2}F\|_Q^2\,.
\end{align}
Here we used $\|\shom^{1/2}p_Q\|_Q\le\|\shom^{1/2}F\|_Q$ and
$\nu^{-1}\|G\|_Q^2\le(\bar s/\nu)\|\shom^{-1/2}G\|_Q^2$ for the fluxes.

\subsubsection{Estimates for constant fields}

We first take $F=\shom^{-1/2}p$ and $\g=\shom^{1/2}q$ in~\eqref{eq:local.data}. Then
$$
c_Q=c+d_Q\,,\quad
d_Q=\big(0,-\shom^{-1/2}\langle\k_Q^{R,L}\shom^{-1/2}p\rangle_Q\big)\,.
$$
By~\eqref{eq:reference.band},~\eqref{eq:normalized.stream} and~\eqref{eq:osc.general}, we have $\E|d_Q|^2\le Cb$ and $\E\|E_Q\|_Q^2\le Ct$. The entries of $d_Q$ and $E_Q$ are centered linear forms in the orientations. Applying~\eqref{signmom} and Minkowski's inequality, we obtain for $k\ge1$
\begin{align}
\label{oscerr}
\left\|\sup_{|p|\le1}|d_Q|\right\|_{2k}\le C\sqrt{kb}\,,\quad
\big\|\|E_Q\|_Q^2\big\|_k\le Ckt\,.
\end{align}
For the supremum in the first bound, by linearity in $p$ it suffices to consider $p=e_i$ for $1\le i\le3$.
\begin{lemma}\label{meancomp}
For sufficiently large $\bar s$, we have
\begin{align}
\label{meanstep}
N_L\le\E M_{D_R}\le N_R+C(b+t+\delta_R/\nu^2)I\,.
\end{align}
\end{lemma}

\begin{proof}
Applying~\eqref{strict} to the partition of $D_L$ into cubes of side length $R$ and using stationarity, we obtain the first inequality. For the second we take $U=Q=D_R$ in~\eqref{trial}. Since $N_Rd_Q=d_Q$ and $\E d_Q=0$, applying~\eqref{eq:trial.fine.mean} to $c_Q$ and $d_Q$ and using~\eqref{oscerr}, we obtain
\begin{align*}
\E\|Y_Q(c_Q)\|_Q^2
&=c\cdot N_Rc+\E|d_Q|^2+O(\bar s^C R^{-1/2})\,,\\
\E\|Y_Q(d_Q)\|_Q^2
&\le Cb+C\bar s^C R^{-1/2}\,.
\end{align*}
Similarly, applying~\eqref{projerr} first to $c_Q$ and then to $d_Q$, we have
\begin{align*}
\E\|D_Q(c_Q)\|_Q^2&\le C(t+\delta_R/\nu^2)+C\bar s^C R^{-1/2}\,,\\
\E\|D_Q(d_Q)\|_Q^2&\le Cb(t+\delta_R/\nu^2)+C\bar s^C R^{-1/2}\,.
\end{align*}

To estimate the cross term in~\eqref{trial}, we first show that for deterministic $c$,
\begin{align}
\label{eq:constant.pairings}
|\E\langle Y_Q(c),E_Q\rangle_Q|
+|\E\langle Y_Q(c),D_Q(c)\rangle_Q|
\le C\bar s^C R^{-1/2}\,.
\end{align}
Indeed, $E_Q$ has first component zero and second component
$$
-\nu^{-1/2}\big(\k_Q^{R,L}F-\langle\k_Q^{R,L}F\rangle_Q\big)\,.
$$
Fix $e=(x,i)$ and $j\ne i$. In the sums below, $f$ ranges over the plaquettes in $Q$ containing $e$ and parallel to $e_i,e_j$. Writing $x_f$ for the base point of $f$ and using~\eqref{stream} and~\eqref{weights}, we obtain
$$
(\k_Q^{R,L}F)(e)=\sum_{j\ne i}F_j\sum_f\frac{w_Q(f)}{2w_Q(e)}\k_{ij}^{R,L}(x_f)\,,\quad
\sum_f\frac{w_Q(f)}{2w_Q(e)}=1\,.
$$
Expanding $\k_{ij}^{R,L}(x_f)$ by~\eqref{profiles}, we obtain deterministic factors bounded by one before subtracting the mean. Adjoining the constant component $1$ in~\eqref{eq:cell.quadratic}, we may apply~\eqref{eq:cutoffs.replacement} to the resulting linear functionals of $Y_Q(c)$. For the second term in~\eqref{eq:constant.pairings}, since $\Pi_Q\nabla\psi_Q(c)=\nabla\psi_Q(c)$, we have
$$
\langle Y_Q(c),D_Q(c)\rangle_Q
=\langle\k_Q^{R,L}\nabla u_Q(c),\nabla\psi_Q(c)\rangle_Q\,.
$$
Taking $v=\psi_Q(c)$ in~\eqref{proj}, we expand $R\phi_j^{R,L}$ by~\eqref{profiles}. Since
$$
\frac1{|Q|}\sum_{x\in Q^\circ}|\psi_Q(c)(x+e_j)-\psi_Q(c)(x-e_j)|^2
\le4\|\nabla\psi_Q(c)\|_Q^2\,,
$$
we may apply~\eqref{eq:cutoffs.replacement} to the bilinear forms in $u_Q(c)/R$ and $\nabla\psi_Q(c)$. In both terms of~\eqref{eq:constant.pairings}, the Gaussian factor is linear and centered.

Since $c_Q=c+d_Q$, the two remaining terms in $\langle Y_Q(c_Q),E_Q-D_Q(c_Q)\rangle_Q$ are
$$
\langle Y_Q(d_Q),E_Q-D_Q(c_Q)\rangle_Q
\quad\text{and}\quad
-\langle Y_Q(c),D_Q(d_Q)\rangle_Q\,.
$$
Applying the Cauchy--Schwarz inequality and using the preceding bounds and~\eqref{oscerr}, we bound the sum of the absolute values of their expectations by
$$
C\sqrt{b(t+\delta_R/\nu^2)}+C\bar s^C R^{-1/4}
\le C(b+t+\delta_R/\nu^2)\,.
$$
By~\eqref{oscerr} and~\eqref{projerr}, we also have $\E\|E_Q-D_Q(c_Q)\|_Q^2\le C(t+\delta_R/\nu^2)$. Substituting these estimates in~\eqref{trial} and using~\eqref{eq:constant.pairings}, we obtain~\eqref{meanstep}.
\end{proof}

\begin{lemma}\label{matbounds}
There exists $B\ge1$ such that, for all sufficiently large $\bar s$ and every rectangular cell $U$ as in Proposition~\ref{concen} with $\ell/R\ge\bar s^B$, we have
\begin{align}
\label{matmom}
\big\|\|M_U-I\|_{\rm op}\big\|_k
\le Ck^2\big(\delta_R+\sqrt b+\sqrt{t+\delta_R/\nu^2}\big)
\quad\text{for }2\le k\le2\log\bar s\,.
\end{align}
\end{lemma}

\begin{proof}
For constant fields $F=\shom^{-1/2}p$ and $\g=\shom^{1/2}q$, we estimate the three terms in~\eqref{trial}. First, we write
$$
\|Y_Q(c_Q)\|_Q^2-c_Q\cdot N_Rc_Q
=\sum_{a,a'=1}^6(c_Q)_a(c_Q)_{a'}
\big(\langle Y_Q(\mathbf e_a),Y_Q(\mathbf e_{a'})\rangle_Q-(N_R)_{aa'}\big)\,.
$$
By~\eqref{oscerr} and $b\le1$, the sum of the absolute values of the coefficients of $(c_Q)_a(c_Q)_{a'}$ is uniformly bounded after normalizing the nonzero entries of $d_Q$. By H\"older's inequality, the Gaussian moments satisfy the assumption of Proposition~\ref{concen}. Taking $K=2$ and $N$ sufficiently large in that proposition, we bound the $L^k(\Pp)$ norm of the average of the right-hand side by $\bar s^{-6}$. Since $N_Rd_Q=d_Q$, by~\eqref{eq:cutoffs.fine.mean} we have
$$
\big|c_Q\cdot N_Rc_Q-|c|^2\big|
\le\delta_R+2|d_Q|+|d_Q|^2\,.
$$
Using~\eqref{oscerr} and Minkowski's inequality, we obtain
\begin{align}
\label{eq:moment.fine}
\left\|\sum_{Q\in\mathcal{Q}}\frac{|Q|}{|U|}\|Y_Q(c_Q)\|_Q^2-|c|^2\right\|_k
\le C(\delta_R+\sqrt{kb}+kb)+\bar s^{-6}\,.
\end{align}

For the projection term, we expand the right-hand side of~\eqref{eq:cutoffs.projection} using $u_Q(c_Q)=\sum_a(c_Q)_a u_Q(\mathbf e_a)$. We subtract and add the expectation of each product
$$
\frac{u_Q(\mathbf e_a)(x)}R\frac{u_Q(\mathbf e_{a'})(x)}R\,.
$$
We expand both factors $R\phi_j^{R,L}(x)$ by~\eqref{profiles}. For fixed $\alpha,\alpha'$, by~\eqref{eq:scaled.potentials} the centered inner product is of the form $O_Q-\E O_Q$ in Proposition~\ref{concen}, up to a constant factor. The polynomial multiplying it has degree at most four. After normalization, the sum of the absolute values of its coefficients is at most $C/(\alpha!\alpha'!)$. Applying~\eqref{eq:rectangle.concentration} and summing as in Section~\ref{sec:rectangles}, we bound the $L^k(\Pp)$ norm of the average of the centered terms by $\bar s^{-6}$.

For the terms containing the expectations of the products of potentials, by H\"older's inequality,~\eqref{signmom} and~\eqref{oscerr}, we have
$$
\big\||R\phi_j^{R,L}(x)|^2|c_Q|^2\big\|_k
\le Ck(1+kb)\le Ck^2\,.
$$
Bounding the absolute value of each product of potentials by half the sum of their squares and applying~\eqref{pot}, we obtain
\begin{align}
\label{eq:moment.projection}
\left\|\sum_{Q\in\mathcal{Q}}\frac{|Q|}{|U|}\|D_Q(c_Q)\|_Q^2\right\|_k
\le Ck^2\big((\nu\bar s)^{-1}+\delta_R/\nu^2\big)+\bar s^{-6}\,.
\end{align}

For constant $F,\g$, the three fields in~\eqref{trial} depend linearly on $c$. We write $\widetilde M_U$ for the symmetric matrix whose quadratic form is the right-hand side of~\eqref{trial}. Using~\eqref{eq:moment.fine},~\eqref{eq:moment.projection} and~\eqref{oscerr}, we obtain
\begin{align*}
\left\|\sum_{Q\in\mathcal{Q}}\frac{|Q|}{|U|}\|Y_Q(c_Q)\|_Q^2\right\|_k&\le Ck\,,\\
\left\|\sum_{Q\in\mathcal{Q}}\frac{|Q|}{|U|}\|E_Q-D_Q(c_Q)\|_Q^2\right\|_k
&\le Ck^2(t+\delta_R/\nu^2)\,.
\end{align*}
By the Cauchy--Schwarz inequality in the sums over the cubes and H\"older's inequality on $\Omega$, the $L^k(\Pp)$ norm of the cross term is at most twice the geometric mean of the two bounds. Combining this estimate with~\eqref{eq:moment.fine}, we obtain the bound in~\eqref{matmom} for $\|c\cdot(\widetilde M_U-I)c\|_k$. By polarization at the six basis vectors and their normalized pairwise sums, we obtain the same bound for $\big\|\|\widetilde M_U-I\|_{\rm op}\big\|_k$. By~\eqref{trial} and~\eqref{matlower} with $B=I$, we have
$$
SM_U^{-1}S\le M_U\le I+\|\widetilde M_U-I\|_{\rm op}I\,,\quad
\|M_U-I\|_{\rm op}\le\|\widetilde M_U-I\|_{\rm op}\,.
$$
Hence we obtain~\eqref{matmom}.
\end{proof}

\subsubsection{Change of normalization}

We first replace $\shom_R$ by $\shom_L$ in $\bfA_1$ while keeping $\k_L$ fixed. By Proposition~\ref{line}, we have
$$
r_L:=\frac{\bar s}{\bar s_{L,*}(D_L)}=(N_L)_{3+i,3+i}
\quad\text{for }1\le i\le d_{\rm fix}\,.
$$
For $i>d_{\rm fix}$, we have $(N_L)_{3+i,3+i}=1$. For $1\le i\le d_{\rm fix}$, we multiply $(N_L)_{ii}$ by $r_L$ and $(N_L)_{3+i,3+i}$ by $r_L^{-1}$. Thus the three diagonal entries of the lower right block are now one. For the trace difference we obtain
\begin{align}
\label{renorm}
\sum_{i\le d_{\rm fix}}\big(r_L(N_L)_{ii}-1\big)
+\sum_{i>d_{\rm fix}}\big((N_L)_{ii}-1\big)
&=\tr(N_L-I)+(r_L-1)\sum_{i\le d_{\rm fix}}\big((N_L)_{ii}-1\big)\,.
\end{align}
To compute $\delta_L$, we must also replace $\shom_R$ by $\shom_L$ in~\eqref{fourier}. When $\|N_L-I\|_{\rm op}\le1/2$, we have $1/2\le r_L\le3/2$ and $|\log r_L|\le2|r_L-1|$. Applying~\eqref{gauge2} at cutoff $L$ with $\eps=|\log r_L|$ and the new normalization, we obtain
\begin{align}
\label{eq:cutoffs.trace}
\left|\delta_L-\tr(N_L-I)
-(r_L-1)\sum_{i\le d_{\rm fix}}\big((N_L)_{ii}-1\big)\right|
\le C\one_{\{d_{\rm fix}=2\}}\sqrt t\,|r_L-1|\,.
\end{align}
Here we used the fact that $\k_L$ does not depend on $\bar s$ when $d_{\rm fix}=3$.

\begin{proof}[Proof of~\eqref{short} in Proposition~\ref{steps}]
We take $B$ as in Lemma~\ref{matbounds} and set $M=B+5$. First suppose that $0\le h\le M\log\bar s+\log 2$ and $\delta_R\le\bar s^{-1/8}$. By~\eqref{st}, we have $b+t\le Cf(\bar s,\nu)$ and $b\le1$ for sufficiently large $\nu$. Applying~\eqref{matlower} with the identity matrix to~\eqref{meanstep} and using~\eqref{eq:cutoffs.fine.mean} and~\eqref{eq:cutoffs.mean.dual}, we obtain
\begin{align}
\label{eq:short.matrix}
|r_L-1|\le\|N_L-I\|_{\rm op}\le C(\delta_R+b+t)\le1/2\,.
\end{align}
In particular, $|r_L^{-1}-1|\le2|r_L-1|\le C(\delta_R+f(\bar s,\nu))$. Using~\eqref{eq:short.matrix} in~\eqref{eq:cutoffs.trace} and $\sqrt t\le\nu^{-1}$, we obtain
\begin{align}
\label{eq:short.normalization}
\delta_L\le\tr(N_L-I)+C\big(\delta_R^2+\delta_R/\nu+b+t\big)\,.
\end{align}
Using $\tr(N_L-I)\le6\|N_L-I\|_{\rm op}$ in this bound, we obtain the second inequality in~\eqref{short}.

We now assume that $|h-M\log\bar s|\le\log 2$ and apply Proposition~\ref{contract} at cutoff $L$. We choose $\beta$ as in Section~\ref{sec:contraction}, with $\beta=1$ when $d_{\rm fix}=3$. Let $a$ be the smallest dyadic length greater than or equal to $R\bar s^B$ and set $m=a\beta$. Then
$$
\frac mL\le 8\bar s^{-9/2}\,,\quad
\frac La\le2\bar s^5\,.
$$
In particular, $4m\le L$ for sufficiently large $\nu$. For a cube $U$ of side length $a$, applying~\eqref{matmom} with $k=\lceil\log\bar s\rceil$ and Markov's inequality, we obtain
$$
\Pp(\|M_U\|_{\rm op}>2)
\le\Pp(\|M_U-I\|_{\rm op}>1)
\le(Ck^2\bar s^{-1/16})^k
\le\exp\big(-c(\log\bar s)^2\big)\,.
$$
Here we used $t\le\bar s^{-1/2}$ and $b\le Ct\log\bar s$. Taking the union over the $(L/a)^3$ cubes, we obtain $\Pp(\mathcal G^c)\le C\exp(-c(\log\bar s)^2)$ for $C_0=2$ in Section~\ref{sec:contraction}.

For the rectangular cells of side lengths $m,m,m/\beta$, applying~\eqref{matmom} with $k=2$, we may take
$$
\eps^2=C(\delta_R^2+b+t+\delta_R/\nu^2)
$$
in Proposition~\ref{contract}. By~\eqref{eq:reference.band}, $\E|\k_{L,ij}|^2\le C\bar s^2$. Since $1+\log L\le C\bar s^2$, applying~\eqref{eq:line.max} to the plaquette coefficients in $D_L$, we obtain
$$
\|K_*\|_2\le C\bar s^2\,,\quad
\mathcal R\le C\bar s^{-9}(1+\nu^{-2}\bar s^4)
+C\exp\big(-c(\log\bar s)^2\big)\le Ct\,.
$$

Under $\omega\mapsto-\omega$, the stream matrix $\k_L$ changes sign. Replacing $\g$ by $-\g$ in~\eqref{energy} and using the symmetry of $\Pp$, we see that the off-diagonal blocks of $\E M_U$ vanish on every cube $U$. Thus, by~\eqref{Jid}, we have
$$
2\sum_{i=1}^3\E J^*(U,\shom^{-1/2}e_i,\shom^{1/2}e_i)
=\tr(\E M_U-I)\,.
$$
Summing~\eqref{decay} over $p=e_i$ and applying~\eqref{meanstep} on $D_R$, we find, with $\theta_0\in(0,1)$ from Proposition~\ref{contract},
\begin{align}
\label{eq:short.trace}
\tr(N_L-I)
&\le\theta_0\tr(\E M_{D_R}-I)+C(\eps^2+\mathcal R)\notag\\
&\le\theta_0\delta_R+C(\delta_R^2+b+t+\delta_R/\nu^2)\,.
\end{align}
Combining~\eqref{eq:short.normalization} and~\eqref{eq:short.trace}, we obtain
$$
\delta_L\le\big[\theta_0+C(\bar s^{-1/8}+\nu^{-1})\big]\delta_R+C f(\bar s,\nu)\,.
$$
Since $\bar s\ge\nu$, we choose $\nu_0$ large enough that $\theta_0+C(\bar s^{-1/8}+\nu^{-1})\le\theta=(1+\theta_0)/2$. If we replace $\log 2$ by another fixed positive constant in~\eqref{short}, we adjust the constants in the bounds on $m/L$ and $L/a$ and increase $\nu_0$ accordingly.
\end{proof}

\subsubsection{Comparison over a larger range of cutoffs}

We now estimate the leading term in $\bar s_{L,*}(D_L)-\bar s$. With the normalization at $R$, the matrix corresponding to the diffusivity $\bar s(1+b)$ in the oriented directions is
\begin{align}
\label{refmat}
B_0=\diag\big((1+b)I_{d_{\rm fix}},I_{3-d_{\rm fix}},
(1+b)^{-1}I_{d_{\rm fix}},I_{3-d_{\rm fix}}\big)\,.
\end{align}

\begin{lemma}\label{widecomp}
Suppose that $\delta_R\le C_*f(\bar s,\nu)$. For sufficiently large $\bar s$, we have
\begin{align}
\label{widemean}
\|N_L-B_0\|_{\rm op}\le C(b^2+\sqrt t)\,.
\end{align}
\end{lemma}

\begin{proof}
Since $t\le\bar s^{-1/2}$ and $\nu\le\bar s$, we have
$$
f(\bar s,\nu)\le t(1+\log\bar s)\le C\sqrt t\,,\quad
\frac{f(\bar s,\nu)}{\nu^2}
=t\left(\frac1{\nu^2}+\frac{\log\bar s}{\nu\bar s}\right)\le Ct\,.
$$
If $h\le\log\bar s$, then $b\le C f(\bar s,\nu)$. By Lemma~\ref{meancomp},~\eqref{eq:cutoffs.mean.dual} and~\eqref{matlower}, we obtain
$$
\|N_L-B_0\|_{\rm op}\le\|N_L-I\|_{\rm op}+\|B_0-I\|_{\rm op}
\le C(\delta_R+b+t)\le C\sqrt t\,.
$$
We now assume that $h\ge\log\bar s$, so $R/L\le\bar s^{-1}$. We first compute the expected energy of a pair of stationary fields on $\Z^3$. We then modify the fields near $\partial D_L$ to satisfy the boundary conditions in~\eqref{energy}.

\emph{Step 1. Construction of the stationary fields $F^0$ and $\g^0$.}
For $1\le i\le d_{\rm fix}$, the Fourier multiplier of $H_{\shom}$ on the transverse torus $\{\theta_i=0\}$ is
$$
\lambda_i(\theta)=\tfrac12\sum_{j\ne i}\shom_{jj}|1-e^{\mathrm i\theta_j}|^2\,.
$$
Since $\lambda_i(\theta)\ge c\nu\rho^{-2}$ on the band associated with $\rho$, for each $r\in\R^3$ there is a unique linear form $\chi(r)$ with Fourier support in $L^{-1}<|\theta|\le R^{-1}$ satisfying
$$
H_{\shom}\chi(r)=\bar s^{-1/2}\sum_{i\le d_{\rm fix}}r_i\phi_i^{R,L}\,.
$$
We write $\chi_\rho(r)$ for the component of $\chi(r)$ on the Fourier band associated with $\rho$. For $c=(p,q)$ with $|c|\le1$, we set
\begin{align}
\label{refpair}
F^0&=\shom^{-1/2}p+\nabla\chi(q)\,,\notag\\
\g^0&=\shom^{1/2}q+\k^{R,L}\shom^{-1/2}p+\shom\nabla\chi(p)\,.
\end{align}
By~\eqref{rep}, we have $\nabla^*\k^{R,L}\shom^{-1/2}p=-2H_{\shom}\chi(p)$ and hence $\nabla^*\g^0=0$ on $\Z^3$. Applying the same argument on each Fourier band, we obtain $\nabla^*V_\rho=0$ for
$$
V_\rho=\k^{(\rho)}\shom^{-1/2}p+\shom\nabla\chi_\rho(p)\,.
$$

By symmetry, the following integral is independent of $i$ for $1\le i\le d_{\rm fix}$. We claim that
\begin{align}
\label{eq:reference.integral}
I_{R,L}
=\int_{L^{-1}<|\theta|\le R^{-1}}
\frac1{\lambda_i(\theta)}\frac{\mathrm d\theta}{(2\pi)^2}
=\frac{\nu t}{\pi}\big(h+O(R^{-2})\big)\,.
\end{align}
Let $\{i,j,k\}=\{1,2,3\}$. Writing $\theta_j=v\cos u$ and $\theta_k=v\sin u$, we obtain uniformly in the diagonal entries of $\shom$
$$
\lambda_i(\theta)
=\tfrac12 v^2(\shom_{jj}\cos^2u+\shom_{kk}\sin^2u)(1+O(v^2))\,.
$$
As in Section~\ref{sec:fourier.estimates}, the angular integral of $(\shom_{jj}\cos^2u+\shom_{kk}\sin^2u)^{-1}$ is $2\pi/\sqrt{\shom_{jj}\shom_{kk}}=2\pi\nu t$. Integrating $\mathrm dv/v$ and $v\,\mathrm dv$ between $L^{-1}$ and $R^{-1}$, we obtain~\eqref{eq:reference.integral}.

By Parseval's identity and independence of the orientations of lines parallel to different axes, we obtain
\begin{align}
\label{eq:stationary.gradient}
\E|\shom^{1/2}\nabla\chi(r)|^2
=\frac{2I_{R,L}}{\bar s}\sum_{i\le d_{\rm fix}}r_i^2\,.
\end{align}
On each Fourier band the integral in~\eqref{eq:reference.integral} is at most $C\nu t$. Using also $\lambda_i^{-2}\le C\rho^2\nu^{-1}\lambda_i^{-1}$ on that band, we obtain for $|r|\le1$ and $|p|\le1$
\begin{align}
\label{refvar}
\E|\shom^{1/2}\nabla\chi_\rho(r)|^2\le C\nu t/\bar s\,,\quad
\bar s\rho^{-2}\E|\chi_\rho(r)|^2\le Ct\,,\quad
\nu^{-1}\E|V_\rho|^2\le Ct\,.
\end{align}
For the last bound we applied~\eqref{eq:reference.band} to $\k^{(\rho)}\shom^{-1/2}p$ as in Section~\ref{sec:boundary} and used $\shom\le\bar s I$.

\emph{Step 2. The expected energy of the stationary fields.}
Let $A,G$ be stationary edge fields with finite fourth moments. Translating each plaquette in~\eqref{stream} to the plaquette $f=(0,i,j)$ with the same orientation and using stationarity, we obtain
\begin{align*}
\E[A\cdot\k^{R,L}G]
&=\sum_{i<j}\E\big[\k_{ij}^{R,L}\big(a_f(A)b_f(G)-b_f(A)a_f(G)\big)\big]\\
&=-\E[G\cdot\k^{R,L}A]\,.
\end{align*}
Taking $A=\shom^{-1/2}q$ and $G=\nabla\chi(q)$ and applying summation by parts in $L^2(\Pp)$, we obtain
\begin{align*}
\E[(\shom^{-1/2}q)\cdot\k^{R,L}\nabla\chi(q)]
&=-\E[\chi(q)\nabla^*\k^{R,L}\shom^{-1/2}q]\\
&=2\E[\chi(q)H_{\shom}\chi(q)]
=\E|\shom^{1/2}\nabla\chi(q)|^2\,.
\end{align*}
By~\eqref{refpair}, we have
$$
\g^0-\k^{R,L}F^0=\shom^{1/2}q+\shom\nabla\chi(p)-\k^{R,L}\nabla\chi(q)\,.
$$
By symmetry under $\omega\mapsto-\omega$, $\E[\nabla\chi(p)\cdot\k^{R,L}\nabla\chi(q)]=0$. Expanding both squares and using~\eqref{eq:stationary.gradient}, we have
\begin{align*}
&\E\big[|\shom^{1/2}F^0|^2+|\shom^{-1/2}(\g^0-\k^{R,L}F^0)|^2\big]\\
&\quad=|c|^2+\frac{2I_{R,L}}{\bar s}
\sum_{i\le d_{\rm fix}}(p_i^2-q_i^2)
+\E|\shom^{-1/2}\k^{R,L}\nabla\chi(q)|^2\,.
\end{align*}
Applying~\eqref{signmom} on each incident plaquette as in~\eqref{eq:normalized.stream} and using~\eqref{eq:reference.band} and~\eqref{eq:stationary.gradient}, we bound the last expectation by $Cb\,\E|\shom^{1/2}\nabla\chi(q)|^2\le Cb^2$. Since $2I_{R,L}/\bar s=b+O(R^{-2})$ and $(1+b)^{-1}=1-b+b^2/(1+b)$, we obtain
\begin{align}
\label{referr}
\left|\E\big[|\shom^{1/2}F^0|^2+|\shom^{-1/2}(\g^0-\k^{R,L}F^0)|^2\big]-c\cdot B_0c\right|
\le C(b^2+R^{-2})\,.
\end{align}

\emph{Step 3. Boundary conditions on $D_L$.}
For each $\rho$, we take $\eta_\rho$ and $j_\rho$ from Section~\ref{sec:boundary} with $U=D_L$ and $V_\rho$ as in Step~1. We set
$$
F=\shom^{-1/2}p+\sum_\rho\nabla(\eta_\rho\chi_\rho(q))\,,\quad
\g=\shom^{1/2}q+\sum_\rho j_\rho\,.
$$
Since $\eta_\rho$ vanishes on $\partial D_L$ and $j_\rho\in\Lsolo(D_L)$, the pair $(F,\g)$ is admissible for $\bfA_1^{-1/2}c$. We write $\Delta F=F-F^0=\sum_\rho\Delta F_\rho$, where by~\eqref{product}
\begin{align}
\label{eq:ref.gradient.cut}
\Delta F_\rho=(\eta_\rho-1)_e\nabla\chi_\rho(q)+(\chi_\rho(q))_e\nabla\eta_\rho\,.
\end{align}
By~\eqref{refvar} and $|\nabla_i\eta_\rho|\le C/\rho$, we have $\E|(\shom^{1/2}\Delta F_\rho)(e)|^2\le Ct$ on every edge. The field $\Delta F_\rho$ vanishes at distance greater than $4\rho$ from $\partial D_L$. Summing over the remaining edges and applying~\eqref{bdry} to $V_\rho$, we obtain
$$
\E\|\shom^{1/2}\Delta F_\rho\|_{D_L}^2
+\nu^{-1}\E\|j_\rho-V_\rho\|_{D_L}^2\le Ct\rho/L\,.
$$
At each edge, the entries of $\Delta F_\rho$ and $j_\rho-V_\rho$ are linear forms in the orientations with disjoint Fourier supports for distinct $\rho$. By orthogonality and $\sum_\rho\rho/L\le2$, we obtain
\begin{align}
\label{eq:reference.boundary}
\E\|\shom^{1/2}\Delta F\|_{D_L}^2
+\nu^{-1}\E\|\g-\g^0\|_{D_L}^2\le Ct\,.
\end{align}

Let $\mathcal{Q}$ be the partition of $D_L$ into cubes of side length $R$. To estimate $c_Q$ in~\eqref{eq:local.data}, we write on each $Q\in\mathcal{Q}$
\begin{align*}
(\g-\k_Q^{R,L}F)-(\g^0-\k^{R,L}F^0)
=(\g-\g^0)-\k_Q^{R,L}\Delta F+(\k^{R,L}-\k_Q^{R,L})F^0\,.
\end{align*}
Applying~\eqref{eq:normalized.stream} and~\eqref{eq:reference.band}, we obtain
$$
\E\|\shom^{-1/2}\k_Q^{R,L}\Delta F\|_Q^2
\le Cb\,\E\|\shom^{1/2}\Delta F\|_Q^2\,.
$$
On edges of $Q$ at distance greater than one from $\partial Q$, the two fields $\k^{R,L}F^0$ and $\k_Q^{R,L}F^0$ agree. On each remaining edge $e$, by~\eqref{stream},~\eqref{signmom} and stationarity, we have
$$
\E\big|\big[\shom^{-1/2}(\k^{R,L}-\k_Q^{R,L})F^0\big](e)\big|^2
\le Cb\,\E|\shom^{1/2}F^0|^2\le Cb\,.
$$
The sum of the weights of these edges is at most $CR^2$. Summing over $Q\in\mathcal{Q}$ and using~\eqref{eq:reference.boundary}, $b\le1$ and $R^{-1}\le Ct$, we obtain
$$
\sum_{Q\in\mathcal{Q}}\frac{|Q|}{|D_L|}\E
\|\shom^{-1/2}[(\g-\k_Q^{R,L}F)-(\g^0-\k^{R,L}F^0)]\|_Q^2
\le C(t+bt+b/R)\le Ct\,.
$$
Applying Jensen's inequality to $p_Q,q_Q$, followed by the triangle inequality, and using~\eqref{referr} and~\eqref{eq:reference.boundary}, we obtain
\begin{align}
\label{eq:wide.local.data}
\left(\sum_{Q\in\mathcal{Q}}\frac{|Q|}{|D_L|}\E|c_Q|^2\right)^{1/2}
&\le\left(\sum_{Q\in\mathcal{Q}}\frac{|Q|}{|D_L|}\E\big[
\|\shom^{1/2}F\|_Q^2+\|\shom^{-1/2}(\g-\k_Q^{R,L}F)\|_Q^2\big]\right)^{1/2}\notag\\
&\le\left(c\cdot B_0c+C(b^2+R^{-2})\right)^{1/2}+C\sqrt t\,.
\end{align}

\emph{Step 4. Oscillations on cubes of side $R$.}
By~\eqref{weights}, for every edge field $G$ on $Q$ we have
\begin{align}
\label{eq:wide.variance}
\|G-\langle G\rangle_Q\|_Q^2
=\frac1{2|Q|^2}\sum_i
\sum_{\substack{e,e'\subset Q\\e,e'\parallel e_i}}
w_Q(e)w_Q(e')|G(e)-G(e')|^2\,.
\end{align}
Applying~\eqref{eq:coarse.increments} and~\eqref{refvar} to the stationary fields on each Fourier band in~\eqref{eq:wide.variance} and summing by orthogonality, we obtain
\begin{align*}
\E\|\shom^{1/2}(F^0-\langle F^0\rangle_Q)\|_Q^2
&\le C\frac{\nu t}{\bar s}\sum_\rho(R/\rho)^2\le C\nu t/\bar s\,,\\
\nu^{-1}\E\|\g^0-\langle\g^0\rangle_Q\|_Q^2
&\le Ct\sum_\rho(R/\rho)^2\le Ct\,.
\end{align*}
For $\g-\g^0$, the bound in~\eqref{eq:reference.boundary} suffices. For $\Delta F$, we need a stronger bound because of the factor $\bar s/\nu$ in~\eqref{eq:osc.general}. Let $e=(x,i)$ with $(x,i),(x+e_k,i)\subset Q$. Applying~\eqref{product} to~\eqref{eq:ref.gradient.cut} and using the bounds on the first and second differences of $\eta_\rho$, we obtain
$$
\E\big|(\shom^{1/2}\nabla_k\Delta F_\rho)(e)\big|^2
\le\frac C{\rho^2}\left(
\E|\shom^{1/2}\nabla\chi_\rho(q)|^2
+\frac{\bar s}{\rho^2}\E|\chi_\rho(q)|^2\right)
\le\frac{Ct}{\rho^2}\,.
$$
Here we used~\eqref{refvar} and the bound $2/\rho$ on the Fourier multiplier of each first difference on this band. Summing along a shortest path of at most $3R$ steps between the base points of parallel edges and applying the Cauchy--Schwarz inequality, we bound the expected squared difference in~\eqref{eq:wide.variance} for $\shom^{1/2}\Delta F_\rho$ by $Ct(R/\rho)^2$. Only cubes within distance $4\rho$ of $\partial D_L$ contribute. Since $R<\rho$, their total volume is at most $C(\rho/L)|D_L|$. By orthogonality, we obtain
\begin{align}
\label{cutosc}
\sum_{Q\in\mathcal{Q}}\frac{|Q|}{|D_L|}\E\|\shom^{1/2}(\Delta F-\langle\Delta F\rangle_Q)\|_Q^2
\le Ct\sum_\rho\frac{\rho}{L}\left(\frac R\rho\right)^2
\le Ct\frac RL\,.
\end{align}
By~\eqref{eq:stationary.gradient} and~\eqref{eq:reference.boundary}, $\E\|\shom^{1/2}F\|_{D_L}^2\le C$. Applying~\eqref{eq:osc.general} and using~\eqref{cutosc} and $L/R\ge\bar s$, we obtain
\begin{align}
\label{eq:wide.oscillation}
\sum_{Q\in\mathcal{Q}}\frac{|Q|}{|D_L|}\E\|E_Q\|_Q^2
\le Ct\left(1+\frac{\bar s R}{\nu L}\right)\le Ct\,.
\end{align}

\emph{Step 5. Estimate of $N_L$.}
We verify the coefficient bound for $c_Q$ in~\eqref{eq:trial.fine.mean} and~\eqref{projerr}. By~\eqref{eq:ref.gradient.cut} and~\eqref{eq:bdry.product}, each value of $F$ or $\g$ is a constant plus a sum of at most $C(1+h)$ linear forms in the orientations. The deterministic factors multiplying $\chi_\rho(q)/\rho$ and $B_{ij}/\rho$ are bounded by $C$, where $B$ is the antisymmetric matrix field in~\eqref{eq:bdry.plaquette} for $V_\rho$. By~\eqref{refvar},~\eqref{eq:bdry.plaquette} and~\eqref{eq:reference.band}, the $L^2(\Pp)$ norms of these forms and the plaquette coefficients of $\k_Q^{R,L}$ are at most $C\bar s^C$. In~\eqref{stream}, each edge belongs to at most four plaquettes and $w_Q(f)/w_Q(e)\le2$ for $e\subset f$. Since $h\le C\bar s^2$ and the weights in~\eqref{eq:local.data} sum to one in each direction, each entry of $c_Q$ is a polynomial of degree at most two in the normalized forms, with the sum of the absolute values of its coefficients bounded by $C\bar s^C$.

Squaring~\eqref{eq:wide.local.data} and using $\|B_0\|_{\rm op}\le2$, we obtain
$$
\sum_{Q\in\mathcal{Q}}\frac{|Q|}{|D_L|}\E|c_Q|^2
\le c\cdot B_0c+C(b^2+\sqrt t)\le C\,.
$$
Applying~\eqref{eq:trial.fine.mean},~\eqref{eq:cutoffs.fine.mean} and~\eqref{projerr}, and using $\delta_R\le C_*f(\bar s,\nu)$, we obtain
\begin{align*}
\sum_{Q\in\mathcal{Q}}\frac{|Q|}{|D_L|}\E\|Y_Q(c_Q)\|_Q^2
&\le(1+\delta_R)\sum_{Q\in\mathcal{Q}}\frac{|Q|}{|D_L|}\E|c_Q|^2+C\bar s^CR^{-1/2}\\
&\le c\cdot B_0c+C(b^2+\sqrt t)\,,\\
\sum_{Q\in\mathcal{Q}}\frac{|Q|}{|D_L|}\E\|D_Q(c_Q)\|_Q^2
&\le C\big((\nu\bar s)^{-1}+\delta_R/\nu^2\big)+C\bar s^CR^{-1/2}\le Ct\,.
\end{align*}
Applying the triangle inequality in~\eqref{trial} and using~\eqref{eq:wide.oscillation}, we obtain
$$
c\cdot N_Lc
\le\left(\sqrt{c\cdot B_0c+C(b^2+\sqrt t)}+C\sqrt t\right)^2
\le c\cdot B_0c+C(b^2+\sqrt t)\,.
$$
Since the bound holds for every $|c|=1$, we have $N_L\le B_0+C(b^2+\sqrt t)I$. Using $SB_0^{-1}S=B_0$, $\|B_0^{-1}\|_{\rm op}\le2$ and~\eqref{eq:cutoffs.mean.dual}, we obtain~\eqref{widemean} by~\eqref{matlower}.
\end{proof}

\begin{proof}[Proof of~\eqref{wide} in Proposition~\ref{steps}]
Using~\eqref{st} and the bounds on $h$ in~\eqref{wide}, we obtain
\begin{align*}
b^2&=\frac{4h^2}{\pi^2\nu\bar s^3}\le C\bar s^{-1/4}\nu^{-1}
\quad\text{when }d_{\rm fix}=2\,,\\
b^2&=\frac{4h^2}{\pi^2\bar s^4}\le C\bar s^{-1/2}
\quad\text{when }d_{\rm fix}=3\,.
\end{align*}
Thus $b\le1$ and $\delta_R\le C_*f(\bar s,\nu)\le1$ for sufficiently large $\nu$. Applying Lemma~\ref{widecomp}, we obtain
\begin{align}
\label{eq:wide.final.matrix}
\|N_L-B_0\|_{\rm op}\le
\begin{cases}
C\bar s^{-1/4}\nu^{-3/4}&\text{when }d_{\rm fix}=2\,,\\
C\bar s^{-1/2}&\text{when }d_{\rm fix}=3\,.
\end{cases}
\end{align}
Since $\|B_0-I\|_{\rm op}=b$, we may take $\nu$ large enough that $\|N_L-I\|_{\rm op}\le1/2$. For $1\le i\le d_{\rm fix}$, comparing $r_L=(N_L)_{3+i,3+i}$ with the corresponding diagonal entry of $B_0$, we obtain
$$
\left|\frac{\bar s_{L,*}(D_L)}{\bar s}-(1+b)\right|
=\frac{1+b}{r_L}\left|r_L-(1+b)^{-1}\right|
\le4\|N_L-B_0\|_{\rm op}\,.
$$
For the same indices we have
$$
|r_L(N_L)_{ii}-1|
\le r_L|(N_L)_{ii}-(1+b)|
+(1+b)|r_L-(1+b)^{-1}|\le4\|N_L-B_0\|_{\rm op}\,.
$$
For $i>d_{\rm fix}$, we have $|(N_L)_{ii}-1|\le\|N_L-B_0\|_{\rm op}$. Using~\eqref{renorm} and~\eqref{eq:cutoffs.trace}, we obtain
$$
\delta_L\le C\big(\|N_L-B_0\|_{\rm op}+\one_{\{d_{\rm fix}=2\}}\sqrt t\big)\,.
$$
Substituting~\eqref{eq:wide.final.matrix}, we obtain~\eqref{wide}.
\end{proof}

\subsection{Asymptotics of the effective diffusivity}\label{sec:iteration}

Throughout this subsection we take $d_{\rm fix}\in\{2,3\}$ and write $\bar s_{R,*}=\bar s_{R,*}(D_R)$. All cutoff lengths are dyadic. We state the result for the original walk in~\eqref{rates}.

\begin{proposition}\label{spatial}
When $\nu=1$, there exists $a>0$ such that, as $R\to\infty$,
\begin{align}
\label{asym}
\delta_R\le C(\log R)^{-a}\,,\quad
\bar s_{R,*}\sim
\begin{cases}
\displaystyle\left(\frac3\pi\log R\right)^{2/3}&\text{when }d_{\rm fix}=2\,,\\[5pt]
\displaystyle\frac2{\sqrt\pi}\sqrt{\log R}&\text{when }d_{\rm fix}=3\,.
\end{cases}
\end{align}
\end{proposition}

We first iterate Proposition~\ref{steps} for the rates in~\eqref{auxrates} with $\nu$ large. The bound on $\delta_L$ in~\eqref{wide} does not suffice to apply the same estimate at $L$. Between successive applications of~\eqref{wide}, we therefore repeat the contraction estimate~\eqref{short} until $\delta_R\le C_*f(\bar s_{R,*},\nu)$ at the new cutoff $R$. To pass to $\nu=1$, we keep the stream matrix fixed and extend the expected energies holomorphically in $\nu$.

\subsubsection{Iteration for large $\nu$}
We take $c_0=1$ and $C_0=16$ in~\eqref{range}. To treat the two cases together, we set
\begin{align}
\label{eq:iteration.parameters}
(p,\alpha,\lambda_\nu)=
\begin{cases}
(3/2,1/8,\pi\sqrt\nu/3)&\text{when }d_{\rm fix}=2\,,\\
(2,1/4,\pi/4)&\text{when }d_{\rm fix}=3\,.
\end{cases}
\end{align}
For $s=\bar s_{R,*}$ and $h=\log(L/R)$, we have $h\le s^{p-\alpha}+\log 2$ in~\eqref{wide}. By~\eqref{st}, the linear term in the expansion of $\lambda_\nu s^p((1+b)^p-1)$ is $p\lambda_\nu s^p b=h$. We therefore compare the increments of $\lambda_\nu\bar s_{R,*}^p$ with those of $\log R$. For the corresponding iteration in the continuum, see~\cite[proof of Theorem~5.1]{ABK}.

For $s\ge\nu\ge3$, we have
\begin{align}
\label{eq:iteration.f}
s^{-2}\le f(s,\nu)\,,\quad
\lambda_\nu s^{2\alpha} f(s,\nu)\log s
\le Cs^{-1/4}(\log s)^2\,.
\end{align}
Indeed, setting $\bar s=s$ in~\eqref{st}, we have $f(s,\nu)=t(1+\nu\log s/s)$, where $\lambda_\nu t=\pi/(3\nu\sqrt s)$ when $d_{\rm fix}=2$ and $\lambda_\nu t=\pi/(4\nu s)$ when $d_{\rm fix}=3$.

\begin{lemma}\label{lem:short.iteration}
Let $A$ be dyadic and set $s=\bar s_{A,*}$. Suppose that $\nu$ is sufficiently large and that
\begin{align}
\label{eq:iteration.start}
2s^{3/2}\le\log A\le4\lambda_\nu s^p\,,\quad \delta_A\le s^{-1/6}\,.
\end{align}
Then there exists a dyadic length $B\ge A$ such that
\begin{align}
\label{eq:iteration.short}
\log(B/A)&\le C(\log s)^2\,,\quad \delta_B\le C_* f(\bar s_{B,*},\nu)\,,\notag\\
\max_{A\le r\le B}\left(\left|\frac{\bar s_{r,*}}s-1\right|+\delta_r\right)
&\le C\big(\delta_A+f(s,\nu)\log s\big)\,,
\end{align}
where $C_*$ is independent of $A$ and $\nu$.
\end{lemma}

\begin{proof}
With $M$ and $\theta$ as in Proposition~\ref{steps}, we set $A_0=A$ and $k=\lceil 2\log s/|\log\theta|\rceil$, so that $\theta^k\le s^{-2}$. For $0\le i<k$, we take the smallest dyadic length $A_{i+1}\ge A_i\bar s_{A_i,*}^{\,M}$. Thus
$$
0\le\log(A_{i+1}/A_i)-M\log\bar s_{A_i,*}<\log 2\,.
$$
We prove by induction that
\begin{align}
\label{eq:iteration.induction}
\tfrac34s\le\bar s_{A_i,*}\le\tfrac54s\,,\quad
\delta_{A_i}\le\bar s_{A_i,*}^{-1/8}
\quad\text{for }0\le i\le k\,.
\end{align}
For $i=0$, we have~\eqref{eq:iteration.induction} by~\eqref{eq:iteration.start}. Suppose it holds up to some $i<k$. Then $\log(A_{i+1}/A)\le Ck\log s\le C(\log s)^2$. For $0\le j\le i$, using~\eqref{eq:iteration.start}, we obtain
$$
\bar s_{A_j,*}^{3/2}\le 2s^{3/2}\le1+\log A_j
\le4\lambda_\nu s^p+C(\log s)^2\le8\lambda_\nu\bar s_{A_j,*}^p\,.
$$
Thus, by~\eqref{eq:iteration.parameters}, we have~\eqref{range} at $A_j$ for $0\le j\le i$.

Since $f(\bar s_{A_j,*},\nu)\asymp f(s,\nu)$ for $0\le j\le i$, iterating the first inequality in~\eqref{short}, we obtain
$$
\delta_{A_j}\le\theta^j\delta_A+C f(s,\nu)\sum_{\ell=0}^{j-1}\theta^\ell
\le\theta^j\delta_A+C f(s,\nu)\quad\text{for }1\le j\le i+1\,.
$$
By the second inequality in~\eqref{short}, for $0\le j\le i$ and $A_j\le r\le A_{j+1}$ we have
$$
\frac{|\bar s_{r,*}-\bar s_{A_j,*}|}{s}+\delta_r
\le C\big(\theta^j\delta_A+f(s,\nu)\big)\,.
$$
Summing the bounds on the increments from $A$ to $r$ and using~\eqref{eq:iteration.start} and~\eqref{eq:iteration.f}, we obtain
$$
\left|\frac{\bar s_{r,*}}s-1\right|+\delta_r
\le C\big(\delta_A+k f(s,\nu)\big)\le Cs^{-1/6}
\quad\text{for }A\le r\le A_{i+1}\,.
$$
Since $s\ge\nu$, for sufficiently large $\nu$ we have $Cs^{-1/6}\le\min\{1/4,(5s/4)^{-1/8}\}$. Taking $r=A_{i+1}$, we obtain~\eqref{eq:iteration.induction} at $i+1$.

We take $B=A_k$. Since $\theta^k\delta_A\le s^{-2}\le f(s,\nu)$ and $f(s,\nu)\asymp f(\bar s_{B,*},\nu)$, we obtain $\delta_B\le C_*f(\bar s_{B,*},\nu)$. Using $k\le C\log s$ in the preceding estimates, we obtain~\eqref{eq:iteration.short}.
\end{proof}

\begin{lemma}\label{large}
For sufficiently large $\nu$ and all sufficiently large $R$ depending on $\nu$, we have
\begin{align}
\label{largeasym}
\left|\frac{\bar s_{R,*}}{(\log R)^{1/p}}-\lambda_\nu^{-1/p}\right|
&\le C_\nu(\log R)^{-\alpha/p}\,,\quad
\delta_R\le C_\nu(\log R)^{-2\alpha/p}\,.
\end{align}
We may choose $C_\nu$ and the lower bound on $R$ uniformly on compact intervals of such $\nu$.
\end{lemma}

\begin{proof}
\emph{Step 1. The initial length.}
We choose $A$ dyadic with $\nu^{7/4}\le\log A<\nu^{7/4}+\log 2$. For $\nu\le s\le2\nu$, we take $\shom=\diag(sI_{d_{\rm fix}},\nu I_{3-d_{\rm fix}})$ in~\eqref{fourier}. Then~\eqref{range} holds with $\bar s=s$ for large $\nu$. By~\eqref{varband} and orthogonality of the Fourier bands, $\max_{i,j}\E|\k_{A,ij}|^2\le C(1+\log A)$. Taking the constant pair $(\xi,0)$ in~\eqref{energy} and using~\eqref{canon} and~\eqref{eq:stream.local.bound}, we obtain for $\xi\in\R^3$
\begin{align*}
\xi\cdot\shom_A\xi
&\le\xi\cdot\bar{\bmat}_A\xi
\le\nu|\xi|^2+\nu^{-1}\E\|\k_{A,D_A}\xi\|_{D_A}^2\\
&\le\nu\big(1+C\nu^{-2}(1+\log A)\big)|\xi|^2\,.
\end{align*}
By Proposition~\ref{line}, $\shom_A$ is independent of $s$. Taking $s=\nu$, we obtain $\nu\le\bar s_{A,*}\le\nu(1+C\nu^{-1/4})\le2\nu$. Taking next $s=\bar s_{A,*}$ and using $\shom_A\ge\nu I$ in~\eqref{delta}, we obtain $\delta_A\le C\nu^{-1/4}$. Thus~\eqref{eq:iteration.start} holds at $A$ for large $\nu$.

Let $R_0$ be the length $B$ in Lemma~\ref{lem:short.iteration} and set $s_0=\bar s_{R_0,*}$. By~\eqref{eq:iteration.short} and $f(\bar s_{A,*},\nu)\le C\nu^{-2}\log\nu$, we have
\begin{align}
\label{eq:iteration.initial}
\log R_0=\nu^{7/4}+O((\log\nu)^2)\,,\quad
s_0=\nu(1+O(\nu^{-1/4}))\,,\quad
\delta_{R_0}\le C_* f(s_0,\nu)\,.
\end{align}
In~\eqref{wide} we take $C_*$ as in Lemma~\ref{lem:short.iteration} and increase the lower bound on $\nu$ accordingly.

\emph{Step 2. Estimates between successive cutoff lengths.}
We construct $R_j$ inductively. Writing $s_j=\bar s_{R_j,*}$, we require
\begin{align}
\label{eq:iteration.range}
4s_j^{3/2}\le\log R_j\le 2\lambda_\nu s_j^p\,,\quad
\delta_{R_j}\le C_* f(s_j,\nu)\,.
\end{align}
For $j=0$, we have~\eqref{eq:iteration.range} by~\eqref{eq:iteration.initial}. Suppose that~\eqref{eq:iteration.range} holds up to $j$. By~\eqref{eq:iteration.parameters} and~\eqref{eq:iteration.f}, we have~\eqref{range} at $R_j$ and $\delta_{R_j}\le s_j^{-1/8}$ for large $\nu$.

We choose $L_j$ dyadic with $s_j^{p-\alpha}\le\log(L_j/R_j)<s_j^{p-\alpha}+\log 2$. Applying~\eqref{wide} with $R=R_j$ and $L=r$, we obtain for $R_j\le r\le L_j$
\begin{align}
\label{eq:iteration.wide}
\left|\frac{\bar s_{r,*}}{s_j}-1-\frac{\log(r/R_j)}{p\lambda_\nu s_j^p}\right|+\delta_r
\le C\lambda_\nu^{-1}s_j^{-2\alpha}\,.
\end{align}
Here we used $\nu^{-3/4}\le\nu^{-1/2}$ when $d_{\rm fix}=2$.

In particular, $|\bar s_{r,*}/s_j-1|\le C\lambda_\nu^{-1}s_j^{-\alpha}\le1/2$ for large $\nu$. Using $|u^p-1-p(u-1)|\le C|u-1|^2$ for $1/2\le u\le3/2$ with $u=\bar s_{r,*}/s_j$ in~\eqref{eq:iteration.wide}, we obtain
\begin{align}
\label{eq:iteration.power}
\left|\lambda_\nu(\bar s_{r,*}^p-s_j^p)-\log(r/R_j)\right|
\le C(1+\lambda_\nu^{-1})s_j^{p-2\alpha}\le Cs_j^{p-2\alpha}\,.
\end{align}

We next check~\eqref{eq:iteration.start} at $A=L_j$. Set $s=\bar s_{L_j,*}$. Since $s/s_j=1+O(s_j^{-\alpha})$, by~\eqref{eq:iteration.range} and the choice of $L_j$ we have
$$
2s^{3/2}\le4s_j^{3/2}\le\log L_j
\le2\lambda_\nu s_j^p+s_j^{p-\alpha}+\log 2\le4\lambda_\nu s^p\,.
$$
By~\eqref{eq:iteration.wide}, $\delta_{L_j}\le Cs_j^{-2\alpha}\le s^{-1/6}$ for large $\nu$. Applying Lemma~\ref{lem:short.iteration} at $A=L_j$ and taking $R_{j+1}=B$, we obtain
\begin{align}
\label{eq:iteration.next}
\log(R_{j+1}/R_j)&=s_j^{p-\alpha}+O((\log s_j)^2)\,,\quad
\delta_{R_{j+1}}\le C_* f(s_{j+1},\nu)\,,\notag\\
\max_{L_j\le r\le R_{j+1}}\left(\left|\frac{\bar s_{r,*}}{s}-1\right|+\delta_r\right)
&\le C\lambda_\nu^{-1}s_j^{-2\alpha}\,,
\end{align}
where we used~\eqref{eq:iteration.f} in the last bound. For $L_j\le r\le R_{j+1}$, we therefore have
$$
\lambda_\nu|\bar s_{r,*}^p-s^p|+\log(r/L_j)
\le Cs_j^{p-2\alpha}+C(\log s_j)^2\le Cs_j^{p-2\alpha}\,.
$$
Combining this bound with~\eqref{eq:iteration.power} at $L_j$, we obtain for $R_j\le r\le R_{j+1}$
\begin{align}
\label{eq:iteration.interval}
\left|\lambda_\nu(\bar s_{r,*}^p-s_j^p)-\log(r/R_j)\right|
&\le Cs_j^{p-2\alpha}\,,\quad
\delta_r\le C\lambda_\nu^{-1}s_j^{-2\alpha}\,.
\end{align}

\emph{Step 3. Verification of~\eqref{eq:iteration.range} at $R_{j+1}$.}
Since $\log(R_{j+1}/R_j)\ge s_j^{p-\alpha}$ and $s_j\ge\nu$, we have $Cs_j^{p-2\alpha}\le\tfrac12\log(R_{j+1}/R_j)$ for large $\nu$. Taking $r=R_{j+1}$ in~\eqref{eq:iteration.interval}, we obtain
\begin{align}
\label{eq:iteration.increments}
\tfrac12\log(R_{j+1}/R_j)
\le\lambda_\nu(s_{j+1}^p-s_j^p)
\le2\log(R_{j+1}/R_j)\,.
\end{align}
In particular, $s_{j+1}>s_j$. Adding $\log R_j\le2\lambda_\nu s_j^p$ to the bound $\log(R_{j+1}/R_j)\le2\lambda_\nu(s_{j+1}^p-s_j^p)$, we obtain $\log R_{j+1}\le2\lambda_\nu s_{j+1}^p$.
Since $p\ge3/2$ and $\lambda_\nu s_j^{p-3/2}\ge\lambda_\nu\nu^{p-3/2}\ge8$ for large $\nu$, we also have
\begin{align*}
\log(R_{j+1}/R_j)
&\ge\tfrac12\lambda_\nu(s_{j+1}^p-s_j^p)\\
&\ge\tfrac12\lambda_\nu s_j^{p-3/2}(s_{j+1}^{3/2}-s_j^{3/2})
\ge4(s_{j+1}^{3/2}-s_j^{3/2})\,.
\end{align*}
Using $\log R_j\ge4s_j^{3/2}$ and~\eqref{eq:iteration.next}, we obtain~\eqref{eq:iteration.range} at $R_{j+1}$. All lower bounds on $\nu$ are independent of $j$. Since $\log(R_{j+1}/R_j)\ge\nu^{p-\alpha}$, we have $R_j\to\infty$.

\emph{Step 4. Summation of the errors.}
By~\eqref{eq:iteration.next} and~\eqref{eq:iteration.increments}, we have $s_{j+1}\le2s_j$ and $s_j^{p-\alpha}\le2\lambda_\nu(s_{j+1}^p-s_j^p)$. Using $s_j^{-\alpha}\le2^\alpha u^{-\alpha}$ for $s_j\le u\le s_{j+1}$, we obtain
\begin{align*}
\sum_{j<n}s_j^{p-2\alpha}
&\le2\lambda_\nu\sum_{j<n}s_j^{-\alpha}(s_{j+1}^p-s_j^p)\\
&\le C\lambda_\nu\int_{s_0}^{s_n}u^{p-1-\alpha}\,\mathrm du
\le C\lambda_\nu s_n^{p-\alpha}\,.
\end{align*}
For $R_n\le R\le R_{n+1}$, we sum~\eqref{eq:iteration.interval} at $r=R_{j+1}$ for $0\le j<n$ and apply it once more from $R_n$ to $R$. Using~\eqref{eq:iteration.initial}, we obtain
\begin{align}
\label{iterate}
|\lambda_\nu\bar s_{R,*}^p-\log R|
&\le|\lambda_\nu s_0^p-\log R_0|+C\sum_{j<n}s_j^{p-2\alpha}+Cs_n^{p-2\alpha}\notag\\
&\le C\nu^2+C\lambda_\nu s_n^{p-\alpha}\,.
\end{align}
By~\eqref{eq:iteration.wide} and~\eqref{eq:iteration.next}, $\bar s_{R,*}\asymp s_n$. By~\eqref{eq:iteration.range}, $\log R\le\log R_{n+1}\le2\lambda_\nu s_{n+1}^p\le2^{p+1}\lambda_\nu s_n^p$. Dividing~\eqref{iterate} by $\lambda_\nu\bar s_{R,*}^p$ and using~\eqref{eq:iteration.interval}, we obtain
\begin{align*}
\left|\frac{\log R}{\lambda_\nu\bar s_{R,*}^p}-1\right|
&\le C\left(\frac{\nu^2}{\log R}+\left(\frac{\lambda_\nu}{\log R}\right)^{\alpha/p}\right)\,,\\
\delta_R&\le C\lambda_\nu^{-1}\left(\frac{\lambda_\nu}{\log R}\right)^{2\alpha/p}\,.
\end{align*}
By~\eqref{eq:iteration.initial}, $R_0$ is bounded uniformly on compact intervals of sufficiently large $\nu$. On each such interval, the ratio in the first bound lies in $[1/2,3/2]$ for all sufficiently large $R$. Applying the mean value theorem to $u\mapsto u^{-1/p}$, we obtain~\eqref{largeasym}.
\end{proof}

\subsubsection{Passage to $\nu=1$}

\begin{proof}[Proof of Proposition~\ref{spatial}]
For fixed $R>1$, we write $\bar s(\nu)$, $\shom_R(\nu)$ and $\delta_R(\nu)$ for $\bar s_{R,*}$, $\shom_R$ and $\delta_R$, respectively. As we vary $\nu$, we keep the stream matrix corresponding to $\shom_R(1)$ fixed.

\emph{Step 1. Comparison of the expected energies for real $\nu$.}
For $s\ge\nu\ge1$ and $P\in\R^6$, we write $Q_R(\nu,s;P)=P\cdot\E[\bfA_R(D_R)]P$, where $\s=\nu I$ in~\eqref{energy} and $\shom=\diag(sI_{d_{\rm fix}},\nu I_{3-d_{\rm fix}})$ in~\eqref{fourier}. Taking $s=\nu\bar s(1)$, we have $\shom=\nu\shom_R(1)$. Since the factor $\nu$ cancels in~\eqref{fourier}, we recover the stream matrix for $\nu=1$.

For this choice of $\k_{R,D_R}$ and any pair of edge fields $Z=(F,\g)$, we set
$$
\mathcal E_\nu(Z,Z)=\nu\|F\|_{D_R}^2+\nu^{-1}\|\g-\k_{R,D_R}F\|_{D_R}^2\,.
$$
Since $\nu\ge1$, we have $\nu^{-1}\mathcal E_1(Z,Z)\le\mathcal E_\nu(Z,Z)\le\nu\mathcal E_1(Z,Z)$. Minimizing as in~\eqref{energy} for $P=(0,e_i)$ with $i\le d_{\rm fix}$, taking expectations and using Proposition~\ref{line}, we obtain
\begin{align}
\label{ratecomp}
\frac1{\nu\bar s(1)}\le\frac1{\bar s(\nu)}\le\frac{\nu}{\bar s(1)}\,,\quad
1\le\frac{\nu\bar s(1)}{\bar s(\nu)}\le\nu^2\,.
\end{align}

Fix $\rho\ge3$ sufficiently large for Lemma~\ref{large} in both cases and let $I=[\rho,\rho+1/4]$. For each oriented direction $e_i$, we set
$$
P_i^+=\big((\log R)^{-1/(2p)}e_i,0\big)\,,\quad
P_i^-=\big(0,(\log R)^{1/(2p)}e_i\big)\,.
$$
By~\eqref{canon} and~\eqref{delta}, we have
\begin{align*}
\frac{\bar s(\nu)}{(\log R)^{1/p}}
&\le Q_R(\nu,\bar s(\nu);P_i^+)
\le(1+\delta_R(\nu))\frac{\bar s(\nu)}{(\log R)^{1/p}}\,,\\
Q_R(\nu,\bar s(\nu);P_i^-)&=\frac{(\log R)^{1/p}}{\bar s(\nu)}\,.
\end{align*}
By~\eqref{largeasym}, $Q_R(\nu,\bar s(\nu);P_i^\pm)=\lambda_\nu^{\mp1/p}+O_\rho((\log R)^{-\alpha/p})$ uniformly for $\nu\in I$. We claim that the same estimate holds with the stream matrix fixed at its value for $\nu=1$, that is,
\begin{align}
\label{eq:iteration.real}
\sup_{\nu\in I}
\left|Q_R(\nu,\nu\bar s(1);P_i^\pm)-\lambda_\nu^{\mp1/p}\right|
\le C_\rho(\log R)^{-\alpha/p}\,.
\end{align}
For $P_i^-$, the expected energy is independent of $s$ by Proposition~\ref{line}. When $d_{\rm fix}=3$, the factor $s$ cancels in~\eqref{fourier}. It remains to consider $P_i^+$ when $d_{\rm fix}=2$.

For $\bar s(\nu)\le s\le\nu\bar s(1)$, we take $\shom=\diag(s,s,\nu)$ in~\eqref{delta}. By~\eqref{ratecomp} and~\eqref{largeasym}, we have
$$
|\bfA_1^{1/2}P_i^+|^2=\frac{s}{(\log R)^{1/p}}
\le\frac{\nu^2\bar s(\nu)}{(\log R)^{1/p}}\le C_\rho\,.
$$
We partition $[\bar s(\nu),\nu\bar s(1)]$ into finitely many intervals $[s,s']$ with $s'\le2s$. Applying~\eqref{eq:stream.change.root} on $D_R$ for each interval and summing the bounds $C_\rho\bar s(\nu)^{-1/4}\log(s'/s)$, we obtain
\begin{align*}
&\left|\sqrt{Q_R(\nu,\nu\bar s(1);P_i^+)}-\sqrt{Q_R(\nu,\bar s(\nu);P_i^+)}\right|\\
&\quad\le C_\rho\bar s(\nu)^{-1/4}\log\frac{\nu\bar s(1)}{\bar s(\nu)}
\le C_\rho(\log R)^{-1/6}
\end{align*}
by~\eqref{ratecomp} and~\eqref{largeasym}. Since the second square root is uniformly bounded on $I$, so is the first. Multiplying by their sum and using $\alpha/p=1/12$, we obtain~\eqref{eq:iteration.real}.

\emph{Step 2. Holomorphic extension of the expected energies.}
Fix $i\le d_{\rm fix}$ and take $P=P_i^+$ or $P=P_i^-$. Let $\mathcal V$ be the complexification of $\Lpoto(D_R)\times\Lsolo(D_R)$. We extend the weighted inner product to complex fields by linearity in the first argument and conjugate linearity in the second. For $\Re z>0$ and pairs of edge fields $Z=(F,\g)$ and $W=(F',\g')$, we set
$$
\mathcal E_z(Z,W)
=z\langle F,F'\rangle_{D_R}
+z^{-1}\langle\g-\k_{R,D_R}F,\g'-\k_{R,D_R}F'\rangle_{D_R}\,.
$$
For every compact subset $K$ of the right half-plane and every $z\in K$, we have
\begin{align}
\label{eq:iteration.coercivity}
\Re\mathcal E_z(Z,Z)&\ge c_K\mathcal E_\rho(Z,Z)\,,\notag\\
|\mathcal E_z(Z,W)|&\le C_K\mathcal E_\rho(Z,Z)^{1/2}\mathcal E_\rho(W,W)^{1/2}\,.
\end{align}
Indeed, $\Re z$ and $\Re(z^{-1})$ are bounded away from zero on $K$, and we obtain the second bound by the Cauchy--Schwarz inequality. The constants depend only on $K$ and $\rho$.

For $\Re z>0$, we solve
$$
Z_z-P\in\mathcal V\,,\quad \mathcal E_z(Z_z,V)=0\quad\text{for all }V\in\mathcal V\,.
$$
In a fixed basis of $\mathcal V$, the matrix and the right-hand side are holomorphic in $z$. By~\eqref{eq:iteration.coercivity}, the matrix is invertible, so $Z_z$ is holomorphic in $z$. For real $\nu\ge1$, $Z_\nu$ is the minimizing pair by the first variation in~\eqref{energy}.

Since $Z_z-Z_\rho\in\mathcal V$, we have $\mathcal E_z(Z_z,Z_z)=\mathcal E_z(Z_z,Z_\rho)$. The second argument on the right is independent of $z$, so $z\mapsto\mathcal E_z(Z_z,Z_\rho)$ is holomorphic. Applying~\eqref{eq:iteration.coercivity}, we obtain
$$
c_K\mathcal E_\rho(Z_z,Z_z)
\le|\mathcal E_z(Z_z,Z_\rho)|
\le C_K\mathcal E_\rho(Z_z,Z_z)^{1/2}\mathcal E_\rho(Z_\rho,Z_\rho)^{1/2}\,.
$$
Using~\eqref{eq:iteration.real}, we obtain
$$
\sup_{z\in K}|\mathcal E_z(Z_z,Z_\rho)|\le C_K\mathcal E_\rho(Z_\rho,Z_\rho)\,,\quad
\E[\mathcal E_\rho(Z_\rho,Z_\rho)]=Q_R(\rho,\rho\bar s(1);P)\le C_\rho\,.
$$
Interchanging expectation and integration in Cauchy's integral formula on disks with closure in the right half-plane, we find that $g_R(z)=\E[\mathcal E_z(Z_z,Z_\rho)]$ is holomorphic there. Moreover, we have
\begin{align}
\label{eq:iteration.extension}
\sup_{z\in K}|g_R(z)|\le C_K\,,\quad
g_R(\nu)=Q_R(\nu,\nu\bar s(1);P)\quad\text{for }\nu\ge1\,.
\end{align}

\emph{Step 3. The estimate at $\nu=1$.}
For $\Re z>0$, we define $\lambda_z$ by~\eqref{eq:iteration.parameters}, taking the branches of the powers that are positive on $(0,\infty)$. For $P=P_i^\pm$, we set $F_R(z)=g_R(z)-\lambda_z^{\mp1/p}$. Let $D=\{z:|z-\rho|<\rho-1/4\}$. Then $I\subset D$, $1\in D\setminus I$ and $\overline D\subset\{\Re z>0\}$. By~\eqref{eq:iteration.real} and~\eqref{eq:iteration.extension}, we have
$$
\sup_{\overline D}|F_R|\le C_\rho\,,\quad
\sup_I|F_R|\le C_\rho(\log R)^{-\alpha/p}\,.
$$
We apply the two-constants principle~\cite[Theorem~4.3.7]{Ransford} on $D\setminus I$ with the comparison function
$$
u(z)=\int_I\log\frac{\rho-1/2}{|z-t|}\,\mathrm dt\,.
$$
The function $u$ is harmonic on $D\setminus I$. To check continuity on $\overline D$, we replace $|z-t|$ by $\max\{|z-t|,\eps\}$ for $0<\eps<1$. Since $|z-t|\ge|\Re z-t|$, we have
$$
\int_{I\cap\{|z-t|<\eps\}}\big|\log|z-t|\big|\,\mathrm dt
\le2\int_0^\eps|\log v|\,\mathrm dv=2\eps(1+|\log\eps|)\,.
$$
Thus the truncated integrals converge uniformly to $u$. For $t\in I$, we have $|z-t|\ge\rho-1/2$ on $\partial D$ and $|1-t|\le\rho-3/4$. Hence $u\le0$ on $\partial D$ and $u(1)>0$. By the maximum principle, $0<u(1)\le\max_I u$. We set $\vartheta=u(1)/\max_I u$. With $\log 0=-\infty$, we have
$$
\log\frac{|F_R(z)|}{C_\rho}
+\frac{\alpha}{p}\frac{u(z)}{\max_I u}\log\log R\le0
\quad\text{for }z\in\partial D\cup I\,.
$$
If $F_R$ is not identically zero, we apply the maximum principle to the subharmonic function on the left in $D\setminus I$ and evaluate at $z=1$. In either case, by~\eqref{eq:iteration.extension}, we obtain
\begin{align}
\label{eq:iteration.one}
\left|Q_R(1,\bar s(1);P_i^\pm)-\lambda_1^{\mp1/p}\right|
\le C_\rho(\log R)^{-\vartheta\alpha/p}
\quad\text{for }1\le i\le d_{\rm fix}\,.
\end{align}

At $\nu=1$, we have $\shom=\shom_R(1)$ in~\eqref{fourier}. For $1\le i\le d_{\rm fix}$, using~\eqref{canon} and~\eqref{eq:iteration.one}, we obtain
\begin{align*}
\frac{\bar s(1)}{(\log R)^{1/p}}
&=\frac1{Q_R(1,\bar s(1);P_i^-)}
=\lambda_1^{-1/p}+O_\rho((\log R)^{-\vartheta\alpha/p})\,,\\
\frac{(\bar{\bmat}_R)_{ii}}{\bar s(1)}-1
&=Q_R(1,\bar s(1);P_i^+)Q_R(1,\bar s(1);P_i^-)-1
=O_\rho((\log R)^{-\vartheta\alpha/p})\,.
\end{align*}
When $d_{\rm fix}=2$, by~\eqref{free} we also have $0\le(\bar{\bmat}_R)_{33}-1\le C\bar s(1)^{-1/2}\le C(\log R)^{-1/3}$. Summing the relative errors in~\eqref{delta}, we obtain $\delta_R(1)\le C_\rho(\log R)^{-\vartheta\alpha/p}$. Since $\alpha/p=1/12$ when $d_{\rm fix}=2$ and $\alpha/p=1/8$ when $d_{\rm fix}=3$, we obtain~\eqref{asym} with $a=\vartheta/12$ in both cases.
\end{proof}

\section{Corrector estimates}\label{sec:correctors}

We return to the walk in~\eqref{rates} and take $d_{\rm fix}\in\{2,3\}$ and $\nu=1$. For each sufficiently large dyadic length $R$, we set
$$
\bar s=\bar s_{R,*}(D_R)\,,\quad
\shom=\shom_R=\diag(\bar s I_{d_{\rm fix}},I_{3-d_{\rm fix}})\,,\quad
v_i=P_R\phi_i\,.
$$
By~\eqref{asym}, $\bar s\to\infty$ as $R\to\infty$ and~\eqref{range} holds for large $R$. We take $\shom=\shom_R$ in~\eqref{fourier}.

For each oriented direction $e_i$, we construct a corrector by minimizing~\eqref{energy} on cubes of side length $R$ with mean gradient $e_i$ and mean flux $\bar s e_i$. We first bound the maxima of the potentials $u$ and $\psi$ and the fourth moments of their gradients. We then partition $\Z^3$ into translates of $D_R$ with an independent uniform shift.

To estimate the drift of the corrected walk and the predictable quadratic variation of its martingale part, we need bounds on the time integrals of two local densities along the walk. One corresponds to the energy in~\eqref{energy} and the other to the squared differences in~\eqref{pairen}. For each density $f_R$, we construct a stationary function $b_R$ and a stationary current $V_R$ such that
$$
f_R=b_R+\nabla^*V_R\,.
$$
We estimate $\|V_R\|_2$ and approximate $b_R$ in $L^1$ by functions of the shift and the orientations of finitely many lines. In Section~\ref{sec:invariance} we estimate the time integrals of the two terms separately.

\subsection{Bounds on the potentials and their gradients}\label{sec:maximum}

Let $U$ be a translate of $D_R$ and write $\k_U=\k_{R,U}$. For $P=(p,q)\in\R^6$, let $Z=(F,\g)$ be the minimizer in~\eqref{energy}. By the definition of admissibility and~\eqref{psi}, we have
$$
F=p+\nabla u\,,\quad \g=q+j\,,\quad j\in\Lsolo(U)\,,\quad
\nabla\psi=\g-\k_U F\,,\quad
u|_{\partial U}=0\,,\quad \langle\psi\rangle_U=0\,.
$$
We consider the data
\begin{align}
\label{eq:corrector.data}
&(p,\bar s p)\quad\text{with }|p|\le2\text{ and }p_i=0\text{ for }i>d_{\rm fix}\,,\notag\\
&(\shom^{-1/2}e_i,0)\,,\quad (0,\shom^{1/2}e_i)\quad\text{for }1\le i\le3\,.
\end{align}
For the first choice, $\bar s p=\shom p$. The other two choices occur in~\eqref{pairen}. As in Section~\ref{sec:cutoffs}, we write $Z_i$ and $W_i$ for the corresponding minimizers, respectively. When necessary, we indicate the minimizer by a subscript, as in $F_Z$, $u_Z$ and $\psi_Z$.

We write $\|\cdot\|_{\infty,U}$ for the maximum absolute value over the vertices or edges of $U$. For a vertex function $h$, we set $\|h\|_{L^r(U)}=\langle|h|^r\rangle_U^{1/r}$ for $1\le r<\infty$. We also set
$$
K_*=\max_{f\subset U}|\k_R(f)|\,,\quad
\|v\|_{\infty,U}=\max_{x\in U}\max_{1\le i\le3}|v_i(\tau_x\omega)|\,,
$$
where $\k_R(f)=\k_{R,ij}(\tau_x\omega)$ for each plaquette $f=(x,i,j)\subset U$.

For the data in~\eqref{eq:corrector.data}, we have $|p|\le2$, $|q|\le2\bar s$ and $|\bfA_1^{1/2}P|\le C\sqrt{\bar s}$. Applying~\eqref{rough} with $c=\bfA_1^{1/2}P$ and using $P\cdot\bfA_R(U)P=\|F\|_U^2+\|\nabla\psi\|_U^2$ and $1+\log R\le C\bar s^2$, we obtain for $k\ge2$
\begin{align}
\label{eq:corrector.rough}
\big\|\|F\|_U+\|\nabla\psi\|_U\big\|_k\le C_k\bar s\,,\quad
\|K_*\|_k\le C_k\bar s^2\,.
\end{align}

\begin{proposition}\label{maximum}
For every $P$ in~\eqref{eq:corrector.data} and $1\le k<\infty$, we have
\begin{align}
\label{maxmom}
\left\|\max_{x\in U}\big(|u(x)|+|\psi(x)|\big)\right\|_k
&\le C_kR\bar s^2\,.
\end{align}
For $P=(p,\bar s p)$ in~\eqref{eq:corrector.data}, we also have
\begin{align}
\label{grad4}
\E\langle|\nabla u|^4+|\nabla\psi|^4\rangle_U
&\le CR^2\bar s^6\,.
\end{align}
\end{proposition}

For the proof we need the discrete Sobolev inequality
\begin{align}
\label{eq:corrector.sobolev}
\|h\|_{L^6(U)}\le C\big(\|h\|_U+R\|\nabla h\|_U\big)\,.
\end{align}
For $1\le i\le3$, we write $\pi_i x=x-x_ie_i$. For a vertex function $g$ on $U$ and $y\in\pi_i U$, we set
$$
A_i(y)=\frac1{R+1}\sum_{\substack{x\in U\\\pi_i x=y}}|g(x)|
+\sum_{\substack{(x,i)\subset U\\\pi_i x=y}}|\nabla_i g(x)|\,.
$$
Summing differences along the line through $x$ parallel to $e_i$ and averaging over its $R+1$ vertices in $U$, we obtain $|g(x)|\le A_i(\pi_i x)$. Applying the Cauchy--Schwarz inequality successively in the three directions, we obtain
$$
\sum_{x\in U}|g(x)|^{3/2}
\le\sum_{x\in U}\prod_{i=1}^3 A_i(\pi_i x)^{1/2}
\le\prod_{i=1}^3\left(\sum_{y\in\pi_i U}A_i(y)\right)^{1/2}\,.
$$
Since $1/8\le w_U\le1$, we have $\sum_{y\in\pi_i U}A_i(y)\le CR^2(\langle|g|\rangle_U+R\langle|\nabla g|\rangle_U)$. Dividing by $|U|=R^3$ in the preceding display and taking the power $2/3$, we obtain
$$
\|g\|_{L^{3/2}(U)}\le C\big(\langle|g|\rangle_U+R\langle|\nabla g|\rangle_U\big)\,.
$$
By~\eqref{weights}, $\sum_{e\ni x}w_U(e)=6w_U(x)$, since each unit cube containing $x$ has three edges incident to $x$. Taking $g=|h|^4$, using $|a^4-b^4|\le4(|a|^3+|b|^3)|a-b|$ and applying the Cauchy--Schwarz inequality, we obtain
$$
\|h\|_{L^6(U)}^4
\le C\|h\|_{L^6(U)}^3\big(\|h\|_U+R\|\nabla h\|_U\big)\,.
$$
Dividing by $\|h\|_{L^6(U)}^3$ when $h\ne0$, we obtain~\eqref{eq:corrector.sobolev}.

\begin{proof}[Proof of Proposition~\ref{maximum}]
\emph{Step 1. The equations for $\psi+u$ and $\psi-u$.}
For $\sigma=\pm1$, we set $f_\sigma=\psi+\sigma u$ and $S_0=(q-\k_U p)/2$. Since $u=0$ on $\partial U$, we have $f_+=f_-$ there. Substituting $\nabla u=F-p$ and $\nabla\psi=q+j-\k_U F$, we obtain
$$
(I+\sigma\k_U)\nabla f_\sigma
=2S_0+j+\sigma(F+\k_U\nabla\psi-p)\,.
$$
Let $h_+,h_-$ be vertex functions on $U$ such that $h_+=h_-$ on $\partial U$. Since $j\in\Lsolo(U)$, we have $\langle\nabla h_\sigma,j\rangle_U=0$. Moreover, $\nabla(h_+-h_-)\in\Lpoto(U)$ and $\langle\nabla(h_+-h_-)\rangle_U=0$. Taking the inner product with $\nabla h_\sigma/2$, summing over $\sigma$ and using~\eqref{euler}, we obtain
\begin{align}
\label{joined}
\sum_{\sigma=\pm1}\langle\nabla h_\sigma,\tfrac12(I+\sigma\k_U)\nabla f_\sigma\rangle_U
=\sum_{\sigma=\pm1}\langle\nabla h_\sigma,S_0\rangle_U\,.
\end{align}

We write $x\sim y$ for neighboring vertices of $U$. For each ordered pair $x\sim y$ joined by the edge $e$, we set
$$
a_\sigma(x,y)=\tfrac12\big(w_U(e)-\sigma w_U(x)(\nabla_U^*\k_U\nabla)_{xy}\big)\,.
$$
By~\eqref{adjoint},~\eqref{stream} and the expansion preceding~\eqref{eq:stream.neighbor}, the matrix with entries $w_U(x)(\nabla_U^*\k_U\nabla)_{xy}$ is antisymmetric and vanishes unless $x\sim y$. Its row sums vanish since the gradient of a constant is zero. Thus, for vertex functions $h$ and $f$, we have
\begin{align*}
a_\sigma(x,y)+a_\sigma(y,x)&=w_U(e)\,,\quad
\sum_{y\sim x}a_\sigma(x,y)=\sum_{y\sim x}a_\sigma(y,x)\,,\\
\langle\nabla h,\tfrac12(I+\sigma\k_U)\nabla f\rangle_U
&=\frac1{|U|}\sum_{x\sim y}a_\sigma(x,y)h(x)\big(f(x)-f(y)\big)\,,
\end{align*}
where we sum over ordered pairs in the last identity. For $x\in U^\circ$, by~\eqref{rep} we have
$$
a_\sigma(x,x\pm e_i)=\tfrac12\big(1\pm\sigma(\phi_i-v_i)(\tau_x\omega)\big)\,.
$$
For an edge with at least one endpoint in $U^\circ$, we have $w_U(e)=1$. Since $|\phi_i|\le1$, both $a_\sigma(x,y)$ and $a_\sigma(y,x)$ are bounded below by $-\|v\|_{\infty,U}/2$. When both endpoints lie on $\partial U$, we will use $f_+=f_-$ there and $a_+(x,y)+a_-(x,y)=w_U(e)$.

\emph{Step 2. Moser iteration.}
We adapt Moser's iteration~\cite{Moser} to~\eqref{joined}. For $r\ge2$, we set
$$
\Phi(t)=|t|^r\,,\quad \Psi(t)=\operatorname{sgn}(t)|t|^{r/2}\,,\quad
D_\Phi(b,a)=\Phi(b)-\Phi(a)-\Phi'(a)(b-a)\,.
$$
For $a,b\in\R$ and $m=\max\{|a|,|b|\}$, we have
\begin{align}
\label{eq:corrector.powers}
\tfrac12|\Psi(b)-\Psi(a)|^2
&\le D_\Phi(b,a)\le Cr^2|\Psi(b)-\Psi(a)|^2\,,\notag\\
|\Phi'(b)-\Phi'(a)|&\le Cr^2 m^{r/2-1}|\Psi(b)-\Psi(a)|\,.
\end{align}
When $ab\ge0$, by convexity of $t^{r/2}$ on $[0,\infty)$, we have
$$
D_\Phi(b,a)-|\Psi(b)-\Psi(a)|^2
=2|a|^{r/2}|b|^{r/2}+(r-2)|a|^r-r|a|^{r-1}|b|\ge0\,.
$$
When $ab<0$, we have $D_\Phi(b,a)\ge |a|^r+|b|^r\ge\tfrac12|\Psi(b)-\Psi(a)|^2$. For the upper bounds, we apply Taylor's formula and the mean value theorem, using
$$
\sup_{|t|\le m}\Phi''(t)\le r^2m^{r-2}\,,\quad
m^{r/2-1}|b-a|\le2|\Psi(b)-\Psi(a)|\,.
$$
For the second inequality, when $ab\ge0$ we use $1-t^{r/2}\ge1-t$ for $0\le t\le1$. When $ab<0$ we use $|b-a|\le2m$. When $r=2$, we take $0^0=1$.

We take $h_\sigma=\Phi'(f_\sigma)$ in~\eqref{joined}. These functions agree on $\partial U$. By equality of the row and column sums of $a_\sigma$, the terms containing $\Phi(f_\sigma(y))-\Phi(f_\sigma(x))$ sum to zero. Thus, for each $\sigma$, we have
\begin{align*}
&\langle\nabla\Phi'(f_\sigma),\tfrac12(I+\sigma\k_U)\nabla f_\sigma\rangle_U=\frac1{|U|}\sum_{x\sim y}a_\sigma(x,y)D_\Phi(f_\sigma(y),f_\sigma(x))\,.
\end{align*}
On an edge $e$ with an interior endpoint, $a_\sigma(x,y)+a_\sigma(y,x)=1$. In each term we apply the lower bound on $D_\Phi$ in~\eqref{eq:corrector.powers} when the coefficient is nonnegative and the upper bound when it is negative. Since both coefficients are at least $-\|v\|_{\infty,U}/2$, we bound the sum over the two orders from below by
$$
\big(\tfrac12-Cr^2\|v\|_{\infty,U}\big)|\nabla\Psi(f_\sigma)(e)|^2\,.
$$
When $x,y\in\partial U$, the two values of $D_\Phi(f_\sigma(y),f_\sigma(x))$ agree for $\sigma=\pm1$. Summing first over $\sigma$ and then over the two orders, we obtain the lower bound $\tfrac12 w_U(e)\sum_\sigma|\nabla\Psi(f_\sigma)(e)|^2$.

Suppose that $r^2\|v\|_{\infty,U}\le c$ for a sufficiently small absolute constant $c>0$. We then bound the left-hand side of~\eqref{joined} from below by $\tfrac14\sum_\sigma\|\nabla\Psi(f_\sigma)\|_U^2$. For the right-hand side, applying~\eqref{eq:corrector.powers} and the Cauchy--Schwarz inequality and using $\sum_{e\ni x}w_U(e)=6w_U(x)$, we obtain
$$
\left|\sum_\sigma\langle\nabla\Phi'(f_\sigma),S_0\rangle_U\right|
\le Cr^2\|S_0\|_{\infty,U}
\left(\sum_\sigma\langle|f_\sigma|^{r-2}\rangle_U\right)^{1/2}
\left(\sum_\sigma\|\nabla\Psi(f_\sigma)\|_U^2\right)^{1/2}\,.
$$
Combining the two bounds, we obtain
$$
\sum_\sigma\|\nabla\Psi(f_\sigma)\|_U^2
\le Cr^4\|S_0\|_{\infty,U}^2\sum_\sigma\langle |f_\sigma|^{r-2}\rangle_U\,.
$$
We set $M_r=\max_{\sigma=\pm1}\|f_\sigma\|_{L^r(U)}$. Applying~\eqref{eq:corrector.sobolev} to $\Psi(f_\sigma)$ and using $\|\Psi(f_\sigma)\|_{L^6(U)}^2=\|f_\sigma\|_{L^{3r}(U)}^r$, we obtain
\begin{align}
\label{eq:corrector.moser}
M_{3r}^r
&\le C\big(M_r^r+r^4R^2\|S_0\|_{\infty,U}^2 M_r^{r-2}\big)
\le Cr^4\max\{M_r,R\|S_0\|_{\infty,U}\}^r\,.
\end{align}

We take $r_j=2\cdot3^j$ for $j\ge0$ and let $J$ be the least integer such that $r_J\ge2\log(2+R^3)$. On the event $\{\|v\|_{\infty,U}\le R^{-1/2}\}$, we have $r_j^2\|v\|_{\infty,U}\le4R^{-1/2}\log^2(2+R^3)\le c$ for $j<J$ and all sufficiently large $R$. Since $w_U(x)/|U|\ge(8R^3)^{-1}$ for every $x\in U$, iterating~\eqref{eq:corrector.moser}, we obtain
\begin{align}
\label{eq:corrector.max}
\max_\sigma\|f_\sigma\|_{\infty,U}
&\le (8R^3)^{1/r_J}
\prod_{j<J}(Cr_j^4)^{1/r_j}\max\{M_2,R\|S_0\|_{\infty,U}\}\notag\\
&\le C\big(M_2+R\|S_0\|_{\infty,U}\big)\,,
\end{align}
since $\sum_j(1+\log r_j)/r_j<\infty$.

\emph{Step 3. Moment estimates.}
By~\eqref{eq:scaled.potentials} and~\eqref{eq:corrector.rough}, we have $\|M_2\|_k\le C_k R\bar s$ for $k\ge2$. By~\eqref{stream}, $\|\k_U p\|_{\infty,U}\le CK_*|p|$. Using $|p|\le2$, $|q|\le2\bar s$ and~\eqref{eq:corrector.rough}, we obtain $\big\|\|S_0\|_{\infty,U}\big\|_k\le C_k\bar s^2$. By Parseval's identity, $\|v_i\|_2\le C/R$. Applying~\eqref{signmom} at each vertex and summing the probabilities, we obtain
$$
\Pp(\|v\|_{\infty,U}>R^{-1/2})\le CR^3e^{-cR}\,.
$$
On this event we have $\max_\sigma\|f_\sigma\|_{\infty,U}\le(8R^3)^{1/2}M_2$. Applying the Cauchy--Schwarz inequality on this event and~\eqref{eq:corrector.max} on its complement, we obtain
$$
\left\|\max_\sigma\|f_\sigma\|_{\infty,U}\right\|_k
\le C_kR\bar s^2+CR^{3/2}\|M_2\|_{2k}(CR^3e^{-cR})^{1/(2k)}
\le C_kR\bar s^2\,.
$$
Since $\max_\sigma|f_\sigma(x)|=|u(x)|+|\psi(x)|$, we obtain~\eqref{maxmom} for $k\ge2$ and hence for $1\le k<2$. For $z=u$ or $z=\psi$, we have
$$
\langle|\nabla z|^4\rangle_U\le4\|z\|_{\infty,U}^2\|\nabla z\|_U^2\,.
$$
Using $\|\nabla u\|_U\le\|F\|_U+|p|$ and applying the Cauchy--Schwarz inequality with~\eqref{maxmom} and~\eqref{eq:corrector.rough}, we obtain~\eqref{grad4}.
\end{proof}

\subsection{Decomposition of the local energy densities}\label{sec:local.energy}

We first derive two identities on a single cell. Since we will sum them over a partition of $\Z^3$, we allow test functions with arbitrary boundary values.

\subsubsection{Identities on a rectangular cell}

Let $U$ be a rectangular cell in $\Z^d$ with $d\ge2$. We take the positive diagonal operator $\s$ of Section~\ref{sec:coarse} and the stream matrix $\k_U$ in~\eqref{stream}. We write $(\k_U F)(e)=\sum_{e'}k_{ee'}F(e')$. By~\eqref{stream},
$$
w_U(e)k_{ee'}=-w_U(e')k_{e'e}\,,
$$
and $k_{ee'}=0$ unless $e,e'$ are perpendicular edges of a common plaquette. We restrict sums over $e,e'$ to such pairs.

We set $\epsilon_{ee'}=1$ if the common vertex is the initial vertex of $e$ and $\epsilon_{ee'}=-1$ otherwise. For a vertex function $\eta$, by the definition of the edge average in~\eqref{product}, we have
$$
\eta_e-\eta_{e'}=\tfrac12\big(\epsilon_{ee'}\nabla\eta(e)-\epsilon_{e'e}\nabla\eta(e')\big)\,.
$$
For edge fields $F,F'$ on $U$, we define the current
$$
\mathcal V_U(F,F')(e)=\tfrac12\sum_{e'}\epsilon_{ee'}k_{ee'}
\big[F(e)F'(e')+F'(e)F(e')\big]\,.
$$
Interchanging $e$ and $e'$ in the second inner product below and expanding $\eta_e-\eta_{e'}$, we obtain
\begin{align}
\label{comm}
&\langle\eta_e F,\k_U F'\rangle_U+\langle\eta_e F',\k_U F\rangle_U\notag\\
&\quad=\frac1{|U|}\sum_{e,e'}w_U(e)k_{ee'}F(e)F'(e')(\eta_e-\eta_{e'})
=\langle\nabla\eta,\mathcal V_U(F,F')\rangle_U\,.
\end{align}
For each such pair, by~\eqref{weights} and~\eqref{stream} we have $|k_{ee'}|\le\tfrac12\max_{f\subset U}|\k(f)|$ and $w_U(e)\le2w_U(e')$. Each edge belongs to at most $2(d-1)$ plaquettes. Applying the Cauchy--Schwarz inequality and summing over $e$, we obtain
\begin{align}
\label{eq:local.current.bound}
\|\mathcal V_U(F,F')\|_U\le C\max_{f\subset U}|\k(f)|\,\|F\|_{\infty,U}\|F'\|_U\,.
\end{align}

Let $Z=(F,\g)$ be the minimizer in~\eqref{energy} for $P=(p,q)$ and write $\g=q+j$. We take products of edge fields pointwise, identifying $p$ with the constant field $p(x,i)=p_i$. We set
\begin{align}
\label{bulkdef}
B_Z&=p(\s F+\k_U\nabla\psi)+q\nabla\psi\,,\notag\\
J_Z&=-u_e(\s F+\k_U\nabla\psi)-\psi_e j-\mathcal V_U(F,\nabla\psi)\,.
\end{align}
Since $\eta u=0$ on $\partial U$ and $j\in\Lsolo(U)$, by~\eqref{euler} and the definition of $\Lsolo(U)$ we have
$$
\langle\nabla(\eta u),\s F+\k_U\nabla\psi\rangle_U=0\,,\quad
\langle\nabla(\eta\psi),j\rangle_U=0\,.
$$
Applying~\eqref{product} and using~\eqref{psi}, we obtain
\begin{align*}
\langle\eta_e(F-p),\s F+\k_U\nabla\psi\rangle_U
&=-\langle\nabla\eta,u_e(\s F+\k_U\nabla\psi)\rangle_U\,,\\
\langle\eta_e\nabla\psi,\s\nabla\psi+\k_U F-q\rangle_U
&=-\langle\nabla\eta,\psi_e j\rangle_U\,.
\end{align*}
Adding the two identities and applying~\eqref{comm} to $F$ and $\nabla\psi$, we obtain
\begin{align}
\label{locgen}
\langle\eta_e F,\s F\rangle_U+\langle\eta_e\nabla\psi,\s\nabla\psi\rangle_U
=\langle\eta_e B_Z\rangle_U+\langle\nabla\eta,J_Z\rangle_U\,.
\end{align}

We return to the walk in~\eqref{rates} and take $U$ to be a translate of $D_R$, so $\s=I$. To treat the cross terms in~\eqref{pairen}, we set for $1\le i\le3$
\begin{align*}
C_i&=F_{W_i}\nabla\psi_{Z_i}+F_{Z_i}\nabla\psi_{W_i}\,,\\
T_i&=-(u_{W_i})_e\g_{Z_i}-(u_{Z_i})_e\g_{W_i}-\mathcal V_U(F_{Z_i},F_{W_i})\,.
\end{align*}
For $Z,Z'\in\{Z_i,W_i\}$, we have $\langle\nabla(\eta u_Z),\g_{Z'}\rangle_U=0$, since $\eta u_Z=0$ on $\partial U$ and $\nabla_U^*\g_{Z'}=0$ in $U^\circ$. Using $F_{W_i}=\nabla u_{W_i}$ and $F_{Z_i}=\shom^{-1/2}e_i+\nabla u_{Z_i}$, we obtain by~\eqref{product}
\begin{align*}
&\langle\eta_e F_{W_i},\g_{Z_i}\rangle_U+\langle\eta_e F_{Z_i},\g_{W_i}\rangle_U\\
&\quad=\langle\eta_e\shom^{-1/2}e_i,\g_{W_i}\rangle_U
-\langle\nabla\eta,(u_{W_i})_e\g_{Z_i}+(u_{Z_i})_e\g_{W_i}\rangle_U\,.
\end{align*}
Substituting $\nabla\psi_Z=\g_Z-\k_U F_Z$ in $C_i$ and applying~\eqref{comm}, we obtain
\begin{align}
\label{eq:local.cross}
\langle\eta_e C_i\rangle_U
=\langle\eta_e\shom^{-1/2}e_i,\g_{W_i}\rangle_U+\langle\nabla\eta,T_i\rangle_U\,.
\end{align}

\subsubsection{Stationary fields on a randomly shifted partition}
Let $\theta$ be uniform on $\{0,\ldots,R-1\}^3$ and independent of the orientations and the walk. We write $\mathcal{Q}$ for the partition of $\Z^3$ into cubes $Q=-\theta+Rz+D_R$ with $z\in\Z^3$. On the enlarged probability space we set
$$
\tau_x(\omega,\theta)=(\tau_x\omega,(\theta+x)\bmod R)\,.
$$
The translations preserve the joint law of $(\omega,\theta)$. We include the average over $\theta$ in $\E$ whenever the integrand depends on $\theta$. We identify stationary fields with their values at the origin. In particular, for a stationary current $J$, its value on $(x,j)$ is $J_j\circ\tau_x$.

Let $U=D_R$. For a scalar density $a_U$ and a current $J_U$ on the edges of $U$, we define their translates on each $Q=y+U$ in $\mathcal{Q}$ by
$$
a_Q(y+e,\omega)=a_U(e,\tau_y\omega)\,,\quad
J_Q(y+e,\omega)=J_U(e,\tau_y\omega)\,.
$$
Here $y+e$ denotes the translate of the edge $e$ by $y$. We distribute the density on each edge equally between its endpoints and set
\begin{align}
\label{eq:local.extension}
\mathcal M(a_U)(x)&=\tfrac12\sum_{e\ni x}\sum_{Q\supset e}w_Q(e)a_Q(e)\,,\quad
J(e)=\sum_{Q\supset e}w_Q(e)J_Q(e)\,.
\end{align}
In both sums we take $Q\in\mathcal{Q}$. Under $\tau_x$ the partition is translated by $-x$, so $\mathcal M(a_U)$ and $J$ are stationary. Summing over edges, for each finitely supported $\eta:\Z^3\to\R$ we obtain
\begin{align*}
\sum_x\eta(x)\mathcal M(a_U)(x)&=\sum_{Q\in\mathcal{Q}} |Q|\langle\eta_e a_Q\rangle_Q\,,\\
\sum_x\eta(x)\nabla^*J(x)&=\sum_{Q\in\mathcal{Q}} |Q|\langle\nabla\eta,J_Q\rangle_Q\,.
\end{align*}
We may therefore sum~\eqref{locgen} and~\eqref{eq:local.cross} over $\mathcal{Q}$ for any such $\eta$.

For integrable vertex functions $h_Q$ obtained by translation from $h_U$, averaging over $\theta$ and using translation invariance of $\Pp$, we obtain
\begin{align}
\label{eq:local.phase}
\E\sum_{Q\ni0}w_Q(0)h_Q(0)
=R^{-3}\sum_{x\in U}w_U(x)\E h_U(x)
=\E\langle h_U\rangle_U\,.
\end{align}
Indeed, for each $x\in U$, we have $-x+U\in\mathcal{Q}$ precisely when $\theta=x\bmod R$. The same counting applies to the edges $(x,j)\subset U$ translated to $(0,j)$. By~\eqref{weights}, $\sum_{Q\supset e}w_Q(e)=1$ for each edge $e$, so the weights in $\mathcal M$ sum to $3$ at each vertex. Applying the Cauchy--Schwarz inequality in~\eqref{eq:local.extension} and averaging over $\theta$, we obtain
\begin{align}
\label{eq:local.moments}
\E\mathcal M(a_U)&=\E\langle a_U\rangle_U\,,\quad
\E|\mathcal M(a_U)|^2\le3\E\langle|a_U|^2\rangle_U\,,\quad
\E|J|^2\le\E\|J_U\|_U^2\,.
\end{align}

For $P=(p,\bar s p)$ in~\eqref{eq:corrector.data}, we write $d_{R,U}^p$ for the energy density on $U$, omitting the factor $1/2$ in~\eqref{energy}. We write $g_{R,U}$ for the sum of squared differences in~\eqref{pairen}. We set
\begin{align}
\label{gdens}
d_{R,U}^p&=F^2+(\nabla\psi)^2\,,\quad d_R^p=\mathcal M(d_{R,U}^p)\,,\notag\\
g_{R,U}&=\sum_{i=1}^3\big[(F_{W_i}-\nabla\psi_{Z_i})^2+(\nabla\psi_{W_i}-F_{Z_i})^2\big]\,,\quad
g_R=\mathcal M(g_{R,U})\,.
\end{align}
Summing~\eqref{pairen} over $i$ and using~\eqref{delta}, we obtain
\begin{align}
\label{eq:local.trace}
\Delta_U:=\langle g_{R,U}\rangle_U
&=\tr(\bfA_1^{-1/2}\bfA_R(U)\bfA_1^{-1/2})-6\ge0\,,\quad
\E\Delta_U=\delta_R\,.
\end{align}

\subsubsection{Conditioning on the shift and finitely many orientations}
For $D\ge CR$, let
$$
\mathcal F_D=\sigma\big(\theta,\omega(z,i):1\le i\le d_{\rm fix},\ z\in\mathcal U_i,\ |z|_\infty\le2D\big)\,.
$$
For a square-integrable stationary function $h$ at the origin, we set $h^{[D]}=\E[h\mid\mathcal F_D]$. If $\widetilde h$ is an integrable $\mathcal F_D$-measurable random variable, then $h-h^{[D]}=h-\widetilde h-\E[h-\widetilde h\mid\mathcal F_D]$. By Jensen's inequality, we have
\begin{align}
\label{eq:local.conditional}
\|h-h^{[D]}\|_1\le2\|h-\widetilde h\|_1\,,\quad
\|h^{[D]}\|_2\le\|h\|_2\,.
\end{align}
To construct $\widetilde h$, we replace $\k_U$ on each cube $U$ by $\k_U^{[D]}$ as in Lemma~\ref{lem:line.restriction} before minimizing~\eqref{energy}. We write $\widetilde F,\widetilde u,\widetilde\psi$ for the resulting gradient and potentials. When $0\in U$, every retained random variable $\omega(z,i)$ satisfies $|z|_\infty\le D+R\le2D$. Thus the fields computed on the cubes containing the origin are $\mathcal F_D$-measurable.

Since $\nu=1$, we have $(F,\nabla\psi)=Y_U(\bfA_1^{1/2}P)$ and $(\widetilde F,\nabla\widetilde\psi)=Y_U^{[D]}(\bfA_1^{1/2}P)$. For the data in~\eqref{eq:corrector.data}, $|\bfA_1^{1/2}P|\le C\sqrt{\bar s}$. By linearity in $P$ and~\eqref{eq:stream.restriction}--\eqref{stable}, we obtain for $k\ge2$
\begin{align}
\label{eq:local.restriction}
\big\|\|\k_U-\k_U^{[D]}\|_{\rm op}\big\|_k
+\big\|\|F-\widetilde F\|_U+\|\nabla\psi-\nabla\widetilde\psi\|_U\big\|_k
\le C_k\bar s^C(R/D)^{1/2}\,.
\end{align}

\begin{proposition}\label{local}
For each $f_R\in\{g_R,d_R^p\}$ in~\eqref{gdens}, there exist a stationary function $b_R$ and a stationary current $V_R$ such that
\begin{align}
\label{localid}
f_R&=b_R+\nabla^*V_R\,,\quad \E|b_R|^2\le C\bar s^6\,,\quad \E|V_R|^2\le CR^2\bar s^{10}\,,\notag\\
\E g_R&=\delta_R\,,\quad \E d_R^p=p\cdot(\bar{\bmat}_R+\shom)p\,.
\end{align}
For every $N>0$, we take $D=R\bar s^b$ with $b$ sufficiently large depending on $N$. Then for all sufficiently large $R$ we have
\begin{align}
\label{eq:local.approx}
\|b_R-b_R^{[D]}\|_1\le\bar s^{-N}\,,\quad \E|b_R^{[D]}|^2\le C\bar s^6\,.
\end{align}
\end{proposition}

\begin{proof}
\emph{Step 1. The two decompositions.}
When $f_R=d_R^p$, we take $b_U=B_Z$ and $V_U=J_Z$ in~\eqref{bulkdef} for the minimizer $Z$ corresponding to $(p,\bar s p)$. When $f_R=g_R$, we set
\begin{align*}
b_U&=\sum_{i=1}^3\big[B_{Z_i}+B_{W_i}-2(\shom^{-1/2}e_i)\g_{W_i}\big]\,,\\
V_U&=\sum_{i=1}^3(J_{Z_i}+J_{W_i}-2T_i)\,.
\end{align*}
Indeed, the cross terms in the expansion of $g_{R,U}$ sum to $-2\sum_i C_i$. Thus, for either choice of $f_{R,U}$, by~\eqref{locgen} and~\eqref{eq:local.cross} we have
$$
\langle\eta_e f_{R,U}\rangle_U=\langle\eta_e b_U\rangle_U+\langle\nabla\eta,V_U\rangle_U\,.
$$
We set $b_R=\mathcal M(b_U)$ and extend $V_U$ to $V_R$ by~\eqref{eq:local.extension}. Summing over $\mathcal{Q}$ and taking $\eta$ to be the indicator of a vertex, we obtain $f_R=b_R+\nabla^*V_R$. By~\eqref{eq:local.moments} and~\eqref{eq:local.trace}, $\E g_R=\delta_R$. Since $\bar s p=\shom p$, by~\eqref{energy} and~\eqref{canon} we have
$$
\E d_R^p=(p,\bar s p)\cdot\E[\bfA_R(D_R)](p,\bar s p)
=p\cdot(\bar{\bmat}_R+\shom)p\,.
$$

\emph{Step 2. Second moments.}
For every $P$ in~\eqref{eq:corrector.data}, we have $\g=\nabla\psi+\k_U F$ and $j=\g-q$. Applying~\eqref{eq:stream.local.bound},~\eqref{eq:corrector.rough} and H\"older's inequality, we obtain for $k\ge2$
$$
\big\|\|\g\|_U+\|j\|_U+\|\k_U\nabla\psi\|_U\big\|_k\le C_k\bar s^3\,.
$$
Using $|p|\le2$ and $|q|\le2\bar s$ in~\eqref{bulkdef}, we obtain $\big\|\|B_Z\|_U\big\|_2\le C\bar s^3$. Since $\|F\|_{\infty,U}\le |p|+2\|u\|_{\infty,U}$, by~\eqref{eq:local.current.bound},~\eqref{maxmom} and~\eqref{eq:corrector.rough} we have
$$
\big\|\|\mathcal V_U(F,F')\|_U\big\|_2
\le C\|K_*\|_6\big\|\|F\|_{\infty,U}\big\|_6\big\|\|F'\|_U\big\|_6
\le CR\bar s^5\,.
$$
Here $F'$ is either $\nabla\psi$ or the gradient of another minimizing pair in~\eqref{eq:corrector.data}. We estimate the other terms in $J_Z$ and $T_i$ by H\"older's inequality. For instance, we have
$$
\big\|\|\psi_e j\|_U\big\|_2
\le\big\|\|\psi\|_{\infty,U}\big\|_4\big\|\|j\|_U\big\|_4
\le CR\bar s^5\,.
$$
Combining these bounds, we obtain
$$
\big\|\|b_U\|_U\big\|_2\le C\bar s^3\,,\quad
\big\|\|V_U\|_U\big\|_2\le CR\bar s^5\,.
$$
Applying~\eqref{eq:local.moments}, we obtain the second moment bounds in~\eqref{localid}.

\emph{Step 3. Approximation of $b_R$.}
We compute $\widetilde b_U$ with $\k_U^{[D]}$ and the corresponding minimizers and set $\widetilde b_R=\mathcal M(\widetilde b_U)$. For $A=F$ or $A=\nabla\psi$, we write
$$
\k_U A-\k_U^{[D]}\widetilde A
=(\k_U-\k_U^{[D]})A+\k_U^{[D]}(A-\widetilde A)\,.
$$
By~\eqref{eq:local.restriction},~\eqref{eq:corrector.rough} and~\eqref{eq:stream.local.bound}, we have $\big\|\|\k_U^{[D]}\|_{\rm op}\big\|_4\le C\bar s^C$. Applying H\"older's inequality to the two terms, we obtain
$$
\big\|\|\k_U A-\k_U^{[D]}\widetilde A\|_U\big\|_2
\le C\bar s^C(R/D)^{1/2}\,.
$$
The remaining terms in $b_U$ are linear in $F$ and $\nabla\psi$ with deterministic coefficients bounded by $C\bar s$. Applying~\eqref{eq:local.restriction} and~\eqref{eq:local.moments}, we obtain
$$
\|b_R-\widetilde b_R\|_2
\le\sqrt3\big\|\|b_U-\widetilde b_U\|_U\big\|_2
\le C\bar s^C(R/D)^{1/2}\,.
$$
Since $\widetilde b_R$ is $\mathcal F_D$-measurable, taking $D=R\bar s^b$ with $b$ sufficiently large and applying~\eqref{eq:local.conditional} and~\eqref{localid}, we obtain~\eqref{eq:local.approx}.
\end{proof}

\subsection{Drift and predictable quadratic variation}\label{sec:original.generator}

For $1\le i\le d_{\rm fix}$, we define the corrector $u_{R,i}$ on each cube $Q\in\mathcal{Q}$ to be the potential $u$ in~\eqref{energy} with mean gradient $e_i$ and mean flux $\bar s e_i$. Since $u=0$ on $\partial Q$, the values agree on the intersections of the cubes. We set $u_{R,i}=0$ for $i>d_{\rm fix}$ and write $u_R=(u_{R,1},u_{R,2},u_{R,3})$. We identify $u_R$ with its value at the origin.

For $P=(p,\bar s p)$ in~\eqref{eq:corrector.data}, by linearity of the minimizer in $P$ we have on each cube
$$
u=p\cdot u_R\,,\quad F=p+\nabla(p\cdot u_R)\,.
$$
In particular, the values of $F$ agree on shared edges. Since the minimizing pair is $\sqrt{\bar s}\sum_{i=1}^{d_{\rm fix}}p_i(Z_i+W_i)$, we have
$$
F-\nabla\psi
=\sqrt{\bar s}\sum_{i=1}^{d_{\rm fix}}p_i
\big[(F_{Z_i}-\nabla\psi_{W_i})+(F_{W_i}-\nabla\psi_{Z_i})\big]\,.
$$
Applying the Cauchy--Schwarz inequality and using~\eqref{gdens}, we obtain on every edge of a cube $U\in\mathcal{Q}$
\begin{align}
\label{pairpoint}
|F-\nabla\psi|^2\le2\bar s|p|^2g_{R,U}\,.
\end{align}

For $p=e_i$ with $i\le d_{\rm fix}$, we extend $F-\nabla\psi$ by~\eqref{eq:local.extension} and write $r_i=(r_{i,1},r_{i,2},r_{i,3})$ for the resulting stationary current. We set $r_i=0$ for $i>d_{\rm fix}$. Applying Jensen's inequality on each edge incident to the origin and using~\eqref{pairpoint}, we obtain
\begin{align}
\label{rpoint}
\sum_{j=1}^3\big[r_{i,j}^2+r_{i,j}^2\circ\tau_{-e_j}\big]\le4\bar s g_R\,.
\end{align}
Applying Jensen's inequality to the fourth power, averaging over the shift as in~\eqref{eq:local.phase} and using~\eqref{grad4} with $p=e_i$, we obtain for $i\le d_{\rm fix}$
$$
\E|r_i|^4\le C\E\langle|F-\nabla\psi|^4\rangle_{D_R}\le CR^2\bar s^6\,.
$$
Let $G=G_1$ be the generator in~\eqref{envgen} with the translations acting on $(\omega,\theta)$. For $1\le i\le3$, we define the stationary current $c_i=(c_{i,1},c_{i,2},c_{i,3})$ and the sum $a_{R,i}$ of its squared values on the edges incident to the origin by
$$
c_{i,j}=-\tfrac12v_j(u_{R,i}+u_{R,i}\circ\tau_{e_j})\,,\quad
a_{R,i}=\sum_{j=1}^3\big[c_{i,j}^2+c_{i,j}^2\circ\tau_{-e_j}\big]\,.
$$
The drift of the corrected walk $X(t)+u_R(\eta_t)$ in direction $e_i$ is $(\phi_i+Gu_{R,i})(\eta_t)$, where $\eta_t=\tau_{X(t)}(\omega,\theta)$. We claim that
\begin{align}
\label{equation}
\phi_i+Gu_{R,i}=v_i+\nabla^*(-\tfrac12r_i+c_i)\,.
\end{align}
For $i>d_{\rm fix}$, both sides vanish. For $i\le d_{\rm fix}$, we take $p=e_i$. Extending $\g$ by~\eqref{eq:local.extension}, we obtain a divergence-free current. Indeed, since $\g_Q-\bar s e_i\in\Lsolo(Q)$, for every finitely supported $\eta:\Z^3\to\R$ we have
$$
\sum_{Q\in\mathcal{Q}}|Q|\langle\nabla\eta,\g_Q\rangle_Q
=\bar s\sum_{Q\in\mathcal{Q}}|Q|\langle\nabla\eta,e_i\rangle_Q
=\bar s\sum_{x\in\Z^3}\nabla_i\eta(x)=0\,.
$$
On each cube $Q$, by~\eqref{psi} we have $F-\nabla\psi=(I+\k_{R,Q})F-\g_Q$. Summing the plaquette contributions as in~\eqref{eq:stream.partition} and using the agreement of $F$ on shared edges, we obtain
$$
\nabla^*r_i=\nabla^*(I+\k_R)(e_i+\nabla u_{R,i})\,.
$$
Using~\eqref{rep} and $\tau_{e_j}v_j=v_j$, we obtain
\begin{align*}
\nabla^*r_i
&=2Hu_{R,i}-2(\phi_i-v_i)-\sum_j(\phi_j-v_j)(\tau_{e_j}-\tau_{-e_j})u_{R,i}\,,\\
\nabla^*c_i
&=\tfrac12\sum_jv_j(\tau_{e_j}-\tau_{-e_j})u_{R,i}\,.
\end{align*}
Substituting these identities in~\eqref{envgen}, we obtain~\eqref{equation}.

For $P=(p,\bar s p)$ in~\eqref{eq:corrector.data}, we write $q_R^p$ for the density of the predictable quadratic variation of the martingale part of the corrected walk in direction $p$. In the notation of~\eqref{mart} and~\eqref{martbr}, we have
$$
\langle p\cdot M_R\rangle_t=\int_0^t q_R^p(\eta_s)\,\mathrm ds\,.
$$
At the origin, the increments of $p\cdot(x+u_R\circ\tau_x)$ for jumps by $e_j$ and $-e_j$ are $F_j$ and $-F_j\circ\tau_{-e_j}$, respectively. Multiplying the squared increments by the rates in~\eqref{rates} and summing over the possible jumps, we obtain
\begin{align}
\label{qdef}
q_R^p=\tfrac12\sum_{j=1}^3
\big[(1+\phi_j)F_j^2+(1-\phi_j)F_j^2\circ\tau_{-e_j}\big]\,.
\end{align}

\begin{proposition}\label{orig}
For $1\le i\le d_{\rm fix}$, we have
\begin{align}
\label{cmom}
R^{-2}\E u_{R,i}^2+\E a_{R,i}\le C(1+\bar s\delta_R)\,,\quad
\E a_{R,i}^2\le C\bar s^6\,.
\end{align}
The estimates in~\eqref{eq:local.approx} hold with $a_{R,i}$ in place of $b_R$. For $P=(p,\bar s p)$ in~\eqref{eq:corrector.data}, we have
\begin{align}
\label{bracket}
q_R^p&=\tfrac12 d_R^p-\tfrac12\nabla^*\big((\phi_jF_j^2)_{j=1}^3\big)+\eps_R\,,\\
|\eps_R|&\le C\sqrt{\bar s g_R d_R^p}\,,\quad \E\sum_j F_j^4\le CR^2\bar s^6\,.\notag
\end{align}
\end{proposition}

\begin{proof}
\emph{Step 1. Comparison with the Dirichlet problem for $\mathcal{L}_{\omega}$.}
Fix $i\le d_{\rm fix}$ and let $U=D_R$. We take the potential $u$ in~\eqref{energy} on $U$ for $P=(e_i,\bar s e_i)$. We compare $x_i+u(x)$ with the solution $h$ of the Dirichlet problem
$$
\mathcal{L}_{\omega} h=0\quad\text{in }U^\circ\,,\quad h(x)=x_i\quad\text{for }x\in\partial U\,.
$$
If a harmonic function attains its maximum at an interior vertex, it takes the same value at each neighbor reached with positive rate. Following the orientation of the line parallel to $e_i$, we reach $\partial U$ since the orientation is constant along the line. Applying the same argument to the negative of the function, we obtain uniqueness and hence existence by finite dimensionality. In particular, $0\le h\le R$.

We set $w(x)=x_i+u(x)-h(x)$, so that $w=0$ on $\partial U$ and $\nabla w=F-\nabla h$. By~\eqref{psi}, $(I+\k_U)F=F-\nabla\psi+\g$. Since $\nabla_U^*\g=0$ in $U^\circ$, we have
$$
\langle\nabla w,(I+\k_U)F\rangle_U=\langle\nabla w,F-\nabla\psi\rangle_U\,.
$$
Using~\eqref{cutgen} and $\mathcal{L}_\omega h=0$ in $U^\circ$ and summing by parts along each line, we obtain
\begin{align*}
\langle\nabla w,(I+\k_U)\nabla h\rangle_U
&=\frac1{|U|}\sum_{x\in U^\circ}w(x)\sum_j v_j(\tau_x\omega)[h(x+e_j)-h(x-e_j)]\\
&=-2\langle\nabla w,(v_j h_e)_j\rangle_U\,.
\end{align*}
Here $(v_j h_e)_j$ takes the value $v_j(\tau_x\omega)h_e$ on $e=(x,j)$. In the second equality we used $\tau_{e_j}v_j=v_j$ and $w=0$ on $\partial U$. Subtracting the two identities and using $\k_U^t=-\k_U$, we obtain
$$
\|\nabla w\|_U^2
=\langle\nabla w,F-\nabla\psi+2(v_jh_e)_j\rangle_U
\le\|\nabla w\|_U\big(\|F-\nabla\psi\|_U+CR\|v\|_{\infty,U}\big)\,.
$$
By~\eqref{pairpoint} and~\eqref{eq:local.trace}, $\|F-\nabla\psi\|_U^2\le2\bar s\Delta_U$. Applying the Poincar\'e inequality as in~\eqref{eq:scaled.potentials} to $w$ and using $|h(x)-x_i|\le R$, we obtain
\begin{align}
\label{cellpot}
\|u/R\|_U^2\le C\big(1+R^2\|v\|_{\infty,U}^2+\bar s\Delta_U\big)\,.
\end{align}

\emph{Step 2. Joint moments of $v$ and $\Delta_U$.}
To apply~\eqref{cellpot} to $\E a_{R,i}$, we need to bound $\E[R^2\|v\|_{\infty,U}^2\Delta_U]$. For $j\le d_{\rm fix}$, the Fourier transform of $Rv_j$ on the transverse torus is $R\one_{\{|\xi|\le R^{-1}\}}$. Applying the expansion at the end of Section~\ref{sec:rectangles} with the origin as the corner of $U$, we obtain for $x\in U$
$$
R v_j(\tau_x\omega)=\sum_{\alpha\in\mathbb N_0^3}(x/R)^\alpha Z_{j,\alpha}\,,\quad
\|Z_{j,\alpha}\|_2\le C/\alpha!\,.
$$
As in Section~\ref{sec:rectangles}, each nonzero $Z_{j,\alpha}$ divided by its $L^2(\Pp)$ norm satisfies~\eqref{eq:joint.forms}. Applying Proposition~\ref{joint} to each diagonal entry of the normalized matrix in~\eqref{eq:local.trace} and the square of this normalized linear form, we obtain
$$
\big|\E[\Delta_U Z_{j,\alpha}^2]-\delta_R\|Z_{j,\alpha}\|_2^2\big|
\le C\bar s^C R^{-1}\|Z_{j,\alpha}\|_2^2\,.
$$
Indeed, the corresponding Gaussian random variable has variance one, and the constant $6$ in~\eqref{eq:local.trace} cancels. Since $\sum_\alpha\|Z_{j,\alpha}\|_2<\infty$, the series converges absolutely almost surely. Using $\Delta_U\ge0$ and $|(x/R)^\alpha|\le1$ on $U$ and applying Minkowski's inequality, we obtain
\begin{align*}
\big(\E[R^2\|v\|_{\infty,U}^2\Delta_U]\big)^{1/2}
&\le\sum_{j\le d_{\rm fix}}\sum_\alpha\big(\E[\Delta_U Z_{j,\alpha}^2]\big)^{1/2}\\
&\le C(\delta_R+C\bar s^C/R)^{1/2}\,.
\end{align*}
Here we used $\sum_\alpha1/\alpha!=e^3$. Using the same expansion and~\eqref{signmom}, we obtain
$$
\big\|R\|v\|_{\infty,U}\big\|_k
\le\sum_{j\le d_{\rm fix}}\sum_\alpha\|Z_{j,\alpha}\|_k
\le C_k\quad\text{for }k\ge2\,.
$$

Multiplying~\eqref{cellpot} by $1+R^2\|v\|_{\infty,U}^2$ and taking expectations, we obtain
$$
\E\big[(1+R^2\|v\|_{\infty,U}^2)\|u/R\|_U^2\big]
\le C(1+\bar s\delta_R+\bar s^C/R)\le C(1+\bar s\delta_R)
$$
by~\eqref{range}. For $e=(x,j)\subset U$, we set $c_{i,U}(e)=-v_j(\tau_x\omega)u_e$. On a shared edge the two endpoints belong to the boundary of each adjacent cube, so the corresponding currents vanish there. Thus the extension of $c_{i,U}$ by~\eqref{eq:local.extension} is $c_i$ and $a_{R,i}=2\mathcal M(c_{i,U}^2)$. By~\eqref{eq:local.phase},~\eqref{eq:local.moments} and $u_e^2\le(u^2)_e$, we have
$$
\E u_{R,i}^2=\E\|u\|_U^2\,,\quad
\E a_{R,i}=2\E\|c_{i,U}\|_U^2\le C\E\big[\|v\|_{\infty,U}^2\|u\|_U^2\big]\,.
$$
Combining these estimates, we obtain the first bound in~\eqref{cmom}. For the second bound, applying~\eqref{eq:corrector.sobolev} and the Poincar\'e inequality to $u$, we obtain $\|u/R\|_{L^4(U)}\le C\|\nabla u\|_U$. By~\eqref{eq:local.moments}, the Cauchy--Schwarz inequality and~\eqref{eq:corrector.rough}, we have
\begin{align*}
\E a_{R,i}^2
&\le C\E\langle|c_{i,U}|^4\rangle_U
\le C\E\big[(R\|v\|_{\infty,U})^4\|u/R\|_{L^4(U)}^4\big]\\
&\le C\big\|R\|v\|_{\infty,U}\big\|_8^4
\big\|\|\nabla u\|_U\big\|_8^4\le C\bar s^4\le C\bar s^6\,.
\end{align*}

\emph{Step 3. Approximation of $a_{R,i}$.}
For $x\in U$ and $j\le d_{\rm fix}$, we define $\widetilde v_j(x)$ by retaining in $v_j(\tau_x\omega)$ only the random variables $\omega(z,j)$ with $\min_{y\in U}|z-\pi_j y|_\infty\le D$, as in Lemma~\ref{lem:line.restriction}. We set $\widetilde v_j=0$ for $j>d_{\rm fix}$. By the estimate for the disk following~\eqref{eq:fourier.coefficient.tail}, the sum of the squares of the omitted coefficients at each $x\in U$ is at most $C/(RD)$. Applying~\eqref{eq:line.max} over the vertices of $U$ and using~\eqref{range}, we obtain
$$
\big\|R\|v-\widetilde v\|_{\infty,U}\big\|_4
\le C\sqrt{(1+\log R)R/D}\le C\bar s^C(R/D)^{1/2}\,.
$$
Since $u$ and $\widetilde u$ vanish on $\partial U$, by the Poincar\'e inequality and~\eqref{eq:local.restriction} we have
$$
\big\|\|(u-\widetilde u)/R\|_U\big\|_4
\le C\big\|\|F-\widetilde F\|_U\big\|_4\le C\bar s^C(R/D)^{1/2}\,.
$$
For $e=(x,j)\subset U$, we set $\widetilde c_{i,U}(e)=-\widetilde v_j(x)\widetilde u_e$. Using $u_e^2\le(u^2)_e$ and the same inequality for $u-\widetilde u$, we obtain
\begin{align*}
\|c_{i,U}-\widetilde c_{i,U}\|_U
&\le C\|v-\widetilde v\|_{\infty,U}\|u\|_U
+C\|\widetilde v\|_{\infty,U}\|u-\widetilde u\|_U\,.
\end{align*}
Applying H\"older's inequality and using~\eqref{maxmom} and the preceding estimates, we obtain $\big\|\|c_{i,U}-\widetilde c_{i,U}\|_U\big\|_2\le C\bar s^C(R/D)^{1/2}$. We set $\widetilde a_{R,i}=2\mathcal M(\widetilde c_{i,U}^2)$. Using positivity of $\mathcal M$ and~\eqref{eq:local.moments}, then applying the Cauchy--Schwarz inequality and~\eqref{cmom}, we obtain
\begin{align*}
\|a_{R,i}-\widetilde a_{R,i}\|_1
&\le 2\E\langle |c_{i,U}^2-\widetilde c_{i,U}^2|\rangle_U\\
&\le 2\big\|\|c_{i,U}-\widetilde c_{i,U}\|_U\big\|_2
\big\|\|c_{i,U}\|_U+\|\widetilde c_{i,U}\|_U\big\|_2
\le C\bar s^C(R/D)^{1/2}\,.
\end{align*}
Since $\widetilde a_{R,i}$ is $\mathcal F_D$-measurable, applying~\eqref{eq:local.conditional} and~\eqref{cmom}, we obtain~\eqref{eq:local.approx} for $a_{R,i}$.

\emph{Step 4. Quadratic variation.}
We now take any $P=(p,\bar s p)$ in~\eqref{eq:corrector.data}. Since $\tau_{e_j}\phi_j=\phi_j$, by~\eqref{qdef} we have
$$
q_R^p=\mathcal M(F^2)-\tfrac12\nabla^*\big((\phi_jF_j^2)_{j=1}^3\big)\,.
$$
Here $\mathcal M(F^2)=\tfrac12\sum_j(F_j^2+F_j^2\circ\tau_{-e_j})$, since $F$ agrees on shared edges. For $\nabla\psi$, we square the value on each cube before averaging. Setting $\eps_R=\mathcal M(F^2)-\tfrac12d_R^p$ and applying the Cauchy--Schwarz inequality in~\eqref{eq:local.extension}, we obtain by~\eqref{pairpoint} and~\eqref{gdens}
\begin{align*}
|\eps_R|
&=\tfrac12\big|\mathcal M\big((F-\nabla\psi)(F+\nabla\psi)\big)\big|\\
&\le\tfrac12\mathcal M\big((F-\nabla\psi)^2\big)^{1/2}
\mathcal M\big((F+\nabla\psi)^2\big)^{1/2}
\le C\sqrt{\bar s g_Rd_R^p}\,.
\end{align*}
Finally, since $F=p+\nabla u$ agrees on shared edges, by~\eqref{eq:local.moments} and~\eqref{grad4} we have
$$
\E\sum_jF_j^4=\E\langle |F|^4\rangle_U
\le C\big(|p|^4+\E\langle|\nabla u|^4\rangle_U\big)\le CR^2\bar s^6\,.
$$
Combining these estimates, we obtain~\eqref{bracket}.
\end{proof}

\section{Superdiffusive invariance principles}\label{sec:invariance}

To prove Theorem~\ref{main}, we approximate $X(t)$ by the martingale part of the corrected walk $X(t)+u_R(\eta_t)$, where $\eta_t$ is the environment seen from the walk. When $d_{\rm fix}\in\{2,3\}$, we take the corrector $u_R$ of Section~\ref{sec:original.generator}. When $d_{\rm fix}=1$, we construct $u_R$ by Fourier inversion on the plane perpendicular to $e_1$.

We first prove quenched convergence along $T=2^n$ and then pass to arbitrary $T$ by Brownian scaling. For this purpose we estimate the corrector along the walk, the time integral of the drift $(\phi+G_1u_R)(\eta_t)$ and the predictable quadratic covariations of the martingale. For the annealed mean square displacement, we also estimate the error of the approximation in $L^2(\mathbf P)$ at time $T$.

\subsection{Additive functionals and martingale approximation}\label{sec:additive}

We first work under the assumptions of Section~\ref{sec:ds} with $s_k=1/2$ for every $k\in\mathscr E$. For the reversed jump rates $p_k^*=p_{-k}\circ\tau_k$, by~\eqref{ds},~\eqref{sv} and~\eqref{Ggen} we have
$$
p_k+p_k^*=1\,,\quad \sum_{k\in\mathscr E}p_k=\sum_{k\in\mathscr E}p_k^*=d\,,\quad
G+G^*=-2H\,.
$$
By Section~\ref{sec:ds}, the environment process $\eta_t=\tau_{X(t)}\omega$ is stationary under $\mathbf P$. For the randomly shifted partition of Section~\ref{sec:local.energy}, we take $\eta_t=\tau_{X(t)}(\omega,\theta)$ and include the independent shift in $\Pp$ and $\mathbf P$. Since the rates depend only on $\omega$ and the translations preserve the joint law of $(\omega,\theta)$, we obtain stationarity as in~\eqref{Ggen}.

\subsubsection{Forward and backward martingales}
We need estimates on the time integrals of the divergences in~\eqref{equation} and~\eqref{localid}. For a stationary current $V\in L^2(\Pp;\R^d)$, we set
$$
a(V)=\sum_{j=1}^d\big[V_j^2+V_j^2\circ\tau_{-e_j}\big]\,.
$$
Thus $a(V)$ is the sum of the squared values of $V$ on the edges incident to the origin. For $S>0$, we claim that
\begin{align}
\label{curmax}
\mathbf E\sup_{0\le t\le S}\left|\int_0^t\nabla^*V(\eta_s)\,\mathrm ds\right|^2
&\le CS\E|V|^2\,.
\end{align}
If $|V_j|\le b$ for every $j$, then for $x,v>0$ we also have
\begin{align}
\label{curtail}
&\mathbf P\left(\sup_{t\le S}\left|\int_0^t\nabla^*V(\eta_s)\,\mathrm ds\right|>x\,,\quad
\int_0^S a(V)(\eta_s)\,\mathrm ds\le v\right)
\le4\exp\left(-\frac{x^2}{C(v+bx)}\right)\,.
\end{align}

For a related decomposition in continuous time, see Wu~\cite[Theorem~3.3]{Wu}. Here we record the direction of each jump of $X$, since a jump need not change $\eta_t$. We write $\Delta Z(s)=Z(s)-Z(s-)$ for the jump of a process $Z$ at time $s$ and set
\begin{align*}
A_t&=\sum_{0<s\le t}\sum_{j=1}^d
\big[\one_{\{\Delta X(s)=e_j\}}V_j(\eta_{s-})
-\one_{\{\Delta X(s)=-e_j\}}V_j(\tau_{-e_j}\eta_{s-})\big]\,,\\
B_V&=\sum_{j=1}^d\big[p_{e_j}V_j-p_{-e_j}(V_j\circ\tau_{-e_j})\big]\,.
\end{align*}
Compensating the jumps of $A$ under $\mathbf P$, we obtain a square-integrable martingale $M^V$ with respect to the filtration generated by $\eta_0$ and $X$. We have
\begin{align*}
M_t^V&=A_t-\int_0^t B_V(\eta_s)\,\mathrm ds\,,\\
\langle M^V\rangle_t
&=\int_0^t\sum_{j=1}^d\big[p_{e_j}V_j^2+p_{-e_j}(V_j^2\circ\tau_{-e_j})\big](\eta_s)\,\mathrm ds
\le\int_0^t a(V)(\eta_s)\,\mathrm ds\,.
\end{align*}
By stationarity and translation invariance, the expectation of the last integral is $2t\E|V|^2$. For unbounded $V$, we first truncate each component and then pass to the limit in $L^2$ by the martingale isometry.

For $0\le s\le S$, we set $\widehat X(s)=X((S-s)-)-X(S)$ with $X(0-)=X(0)$. Almost surely there is no jump at $S$. Under $\mathbf P$, conditionally on $\eta_S$, the reversed walk starts at the origin in the environment $\eta_S$ with rates $p_k^*$. Indeed, fix successive jumps $k_1,\ldots,k_N$ at times $0<t_1<\cdots<t_N<S$. With $x_0=0$ and $x_\ell=\sum_{j=1}^\ell k_j$, the conditional density of these jumps and no others on $[0,S]$ given $\eta_0$ is
$$
e^{-dS}\prod_{\ell=1}^N p_{k_\ell}(\tau_{x_{\ell-1}}\eta_0)
=e^{-dS}\prod_{\ell=1}^N p_{-k_\ell}^*(\tau_{x_\ell-x_N}\eta_S)\,.
$$
For each fixed sequence of jumps, the translation $\eta_0\mapsto\tau_{x_N}\eta_0$ preserves $\Pp$. In the joint law of $\eta_0$ and the jumps, we substitute $\eta_S=\tau_{x_N}\eta_0$ and replace $t_\ell$ by $S-t_\ell$. Reading the product in reverse order, we obtain the asserted conditional law.

Let $\widehat M^V$ be the compensated sum along $\widehat X$ and $B_V^*$ be $B_V$ with $p_k$ replaced by $p_k^*$. Each reversed jump contributes the negative of the original summand. With $\widehat M^V_{0-}=0$, we have almost surely for all $0\le t\le S$
$$
\widehat M_S^V-\widehat M_{(S-t)-}^V
=-A_t-\int_0^t B_V^*(\eta_s)\,\mathrm ds\,.
$$
The left limit at $S-t$ ensures that we include the reversed jump at $S-t$ when $X$ jumps at $t$. Since $p_k+p_k^*=1$, we have $B_V+B_V^*=-\nabla^*V$. Adding the two increments, we obtain
\begin{align}
\label{fb}
\int_0^t\nabla^*V(\eta_s)\,\mathrm ds
=M_t^V+\widehat M_S^V-\widehat M_{(S-t)-}^V\,.
\end{align}
Both predictable quadratic variations at $S$ are bounded by $\int_0^S a(V)(\eta_s)\,\mathrm ds$. Bounding the backward increment by $2\sup_{s\le S}|\widehat M_s^V|$ in absolute value and applying Doob's inequality, we obtain~\eqref{curmax}.

For~\eqref{curtail}, we adapt the exponential martingale argument of Freedman~\cite{Freedman}. For either martingale $M$ we have $|\Delta M|\le b$. For $|z|\le b$ and $\lambda>0$ with $\lambda b<3$, we have
$$
e^{\lambda z}-1-\lambda z
\le\frac{\lambda^2 z^2}{2(1-\lambda b/3)}\,.
$$
Applying the jump formula and using that $\langle M\rangle$ is the compensator of the sum of squared jumps, we find that the process
$$
\exp\left(\lambda M_t-\frac{\lambda^2}{2(1-\lambda b/3)}\langle M\rangle_t\right)
$$
has nonpositive drift. By localization and Fatou's lemma, it is a nonnegative supermartingale. Applying the maximal inequality to the exponentials for $M$ and $-M$ with $\lambda=y/(v+by/3)$, we obtain for $y>0$
$$
\mathbf P\left(\sup_{t\le S}|M_t|>y\,,\ \langle M\rangle_S\le v\right)
\le2\exp\left(-\frac{y^2}{2(v+by/3)}\right)\,.
$$
Taking $y=x/2$ for $M^V$ and $y=x/4$ for $\widehat M^V$ in~\eqref{fb}, we obtain~\eqref{curtail}.

\subsubsection{A resolvent estimate}
For $f\in L^2(\Pp)$ with $\E f=0$ and $S>0$, we have
\begin{align}
\label{maxadd}
\mathbf E\sup_{t\le S}\left|\int_0^t f(\eta_s)\,\mathrm ds\right|^2
\le CS\langle f,(S^{-1}+H)^{-1}f\rangle\,.
\end{align}
Indeed, for $h=(S^{-1}+H)^{-1}f$ we have $f=S^{-1}h+\tfrac12\nabla^*\nabla h$. Applying Jensen's inequality and stationarity to the first term and~\eqref{curmax} to the second, we obtain
$$
\mathbf E\sup_{t\le S}\left|\int_0^t f(\eta_s)\,\mathrm ds\right|^2
\le C\big(\|h\|_2^2+S\|\nabla h\|_2^2\big)
\le CS\langle f,h\rangle\,.
$$
Here we used $S\langle f,h\rangle=\|h\|_2^2+\tfrac12 S\|\nabla h\|_2^2$.

\subsubsection{The martingale part of the corrected walk}
For this calculation we allow the general jump rates of Section~\ref{sec:ds}. For $u_R\in L^2(\Pp;\R^d)$, we set
\begin{align}
\label{mart}
M_R(t)=X(t)+u_R(\eta_t)-u_R(\eta_0)-\int_0^t(\varphi+Gu_R)(\eta_s)\,\mathrm ds\,.
\end{align}
For $\Pp$-almost every $\omega$, the process $(M_R(t))_{t\ge0}$ is a square-integrable martingale under $P_\omega$. For $p\in\R^d$, its predictable quadratic variation in direction $p$ is
\begin{align}
\label{martbr}
\langle p\cdot M_R\rangle_t
=\int_0^t\sum_{k\in\mathscr E}p_k(\eta_s)
\big(p\cdot[k+u_R(\tau_k\eta_s)-u_R(\eta_s)]\big)^2\,\mathrm ds\,.
\end{align}
At a jump by $k$ at time $s$, the increment of the corrected walk is $k+u_R(\tau_k\eta_{s-})-u_R(\eta_{s-})$. Summing these increments against the rates, we obtain the drift $\varphi+Gu_R$ by~\eqref{Ggen}. By stationarity, boundedness of the rates and translation invariance, we have
$$
\mathbf E\int_0^t\sum_{k\in\mathscr E}p_k(\eta_s)
|k+u_R(\tau_k\eta_s)-u_R(\eta_s)|^2\,\mathrm ds
\le Ct(1+\E|u_R|^2)\,.
$$
For $\Pp$-almost every $\omega$, the conditional expectation of this integral is finite at all positive integer times and hence for every $t\ge0$. Compensating the jumps under $P_\omega$, we obtain~\eqref{mart} and~\eqref{martbr}. The same argument applies with the independent shift in the initial $\sigma$-algebra.

\subsubsection{Functions of the shift and finitely many line orientations}
We return to the walk in~\eqref{rates}. For $D\ge R$, let $f\in L^2(\Pp)$ depend only on the uniform shift $\theta$ of period $R$ and the random variables $\omega(z,i)$ with $1\le i\le d_{\rm fix}$, $z\in\mathcal U_i$ and $|z|_\infty\le2D$. In particular, we may take $f=b_R^{[D]}$ in~\eqref{eq:local.approx}. For $S>0$, we claim that
\begin{align}
\label{finav}
\mathbf E\sup_{t\le S}\left|\int_0^t(f-\E f)(\eta_s)\,\mathrm ds\right|^2
\le CSD^2\big[1+\log(1+S/D^2)\big]\E f^2\,.
\end{align}
We decompose $f-\E f=f_0+f_1$, where
$$
f_0=f-\E[f\mid\theta]\,,\quad f_1=\E[f\mid\theta]-\E f\,.
$$
Since $e^{-tH}f_1$ depends only on $\theta$ and $\E[f_0\mid\theta]=0$, we have $\langle f_0,e^{-tH}f_1\rangle=0$. On mean-zero functions of $\theta$, the eigenvalues of $H$ are
$$
\sum_{j=1}^3(1-\cos(2\pi k_j/R))\ge cR^{-2}
\quad\text{for }k\in\{0,\ldots,R-1\}^3\setminus\{0\}\,.
$$
Thus $\langle f_1,(S^{-1}+H)^{-1}f_1\rangle\le CR^2\E f^2$.

Recall that $\pi_i x=x-x_ie_i$. When $|\pi_i x|_\infty>4D$ for every $i\le d_{\rm fix}$, the functions $f_0$ and $\tau_x f_0$ depend on disjoint sets of line orientations conditionally on $\theta$. Since both conditional means vanish, $\langle f_0,\tau_x f_0\rangle=0$. Applying the Cauchy--Schwarz inequality for the remaining $x$, we obtain
$$
|\langle f_0,\tau_x f_0\rangle|
\le\E f^2\sum_{i\le d_{\rm fix}}\one_{\{|\pi_i x|_\infty\le4D\}}\,.
$$
Let $p_t(n)$ be the probability that a simple symmetric random walk on $\Z$, starting at zero and jumping to each neighbor at rate $1/2$, is at $n$ at time $t$. Since $-H=\tfrac12\sum_{j=1}^3(\tau_{e_j}+\tau_{-e_j}-2I)$, we have for $h\in L^2(\Pp)$
\begin{align}
\label{eq:symmetric.translations}
e^{-tH}h&=\sum_{x\in\Z^3}\left(\prod_{j=1}^3 p_t(x_j)\right)\tau_xh\,,\notag\\
p_t(n)&=\frac1{2\pi}\int_{-\pi}^\pi e^{-t(1-\cos\xi)}e^{-\mathrm i n\xi}\,\mathrm d\xi
\le C(1+t)^{-1/2}\,.
\end{align}
In the second line we applied Fourier inversion and used $1-\cos\xi\ge c\xi^2$ for $|\xi|\le\pi$. For each $i$, the sum over $|\pi_i x|_\infty\le4D$ of the probabilities in~\eqref{eq:symmetric.translations} is $(\sum_{|n|\le4D}p_t(n))^2$. Thus we obtain
\begin{align*}
\langle f_0,e^{-tH}f_0\rangle
&\le C\min\{1,D^2/(1+t)\}\E f^2\,,\\
\langle f_0,(S^{-1}+H)^{-1}f_0\rangle
&=\int_0^\infty e^{-t/S}\langle f_0,e^{-tH}f_0\rangle\,\mathrm dt\\
&\le CD^2[1+\log(1+S/D^2)]\E f^2\,.
\end{align*}
For the last inequality we used $\min\{1,D^2/(1+t)\}\le2D^2/(D^2+t)$ and split the integral at $S$. Combining the two bounds in~\eqref{maxadd} and using $R\le D$, we obtain~\eqref{finav}.

\subsubsection{The low-frequency part of the drift}
For $v_i=P_R\phi_i$ and $S\ge1$, we have
\begin{align}
\label{v8}
\mathbf E\sup_{t\le S}\left|\int_0^t v_i(\eta_s)\,\mathrm ds\right|^8
\le CS^4\big[1+\log(1+S/R^2)\big]^4\,.
\end{align}
For $i>d_{\rm fix}$ we have $v_i=0$. For $i\le d_{\rm fix}$, the Fourier multiplier of $H$ on the transverse torus is $\lambda_i(\xi)=\sum_{j\ne i}(1-\cos\xi_j)$. For $h=(S^{-1}+H)^{-1}v_i$, applying Parseval's identity and using $\lambda_i(\xi)\asymp|\xi|^2$, we obtain
\begin{align}
\label{eq:low.resolvent}
\E h^2&=\int_{|\xi|\le R^{-1}}\frac{1}{(S^{-1}+\lambda_i(\xi))^2}\frac{\mathrm d\xi}{(2\pi)^2}
\le CS\,,\notag\\
\E|\nabla h|^2&=\int_{|\xi|\le R^{-1}}\frac{2\lambda_i(\xi)}{(S^{-1}+\lambda_i(\xi))^2}
\frac{\mathrm d\xi}{(2\pi)^2}
\le C\log(1+S/R^2)\,.
\end{align}
Applying~\eqref{signmom} to the linear forms $h$ and $\nabla_j h$ and using~\eqref{eq:low.resolvent}, we obtain $\E|h|^8\le CS^4$ and $\E|\nabla h|^8\le C[\log(1+S/R^2)]^4$.

For $V\in L^8(\Pp;\R^3)$ and either martingale $M$ in~\eqref{fb}, we claim that
$$
\mathbf E\sup_{t\le S}|M_t|^8\le CS^4\E|V|^8\,.
$$
We first take $V$ bounded and $M=M^V$. Since the number of jumps on $[0,S]$ has a Poisson distribution, all moments of $M^*=\sup_{t\le S}|M_t|$ are finite. For $x,y\in\R$, we have
$$
|(x+y)^8-x^8-8x^7y|\le C(|x|^6y^2+|y|^8)\,.
$$
Applying Doob's inequality to $M$ and the jump formula to $M^8$, then compensating the jumps with the predictable factor $|M_{s-}|^6$ in the quadratic term, we obtain
\begin{align*}
\mathbf E(M^*)^8
&\le C\mathbf E|M_S|^8\\
&\le C\mathbf E\int_0^S\big[|M_{s-}|^6 a(V)(\eta_s)+a(V)(\eta_s)^4\big]\,\mathrm ds\\
&\le\tfrac12\mathbf E(M^*)^8+C(S^4+S)\E|V|^8\,.
\end{align*}
In the last line we bounded $|M_{s-}|$ by $M^*$ and applied Young's inequality together with
$$
\mathbf E\left(\int_0^S a(V)(\eta_s)\,\mathrm ds\right)^4
\le S^4\E[a(V)^4]\le CS^4\E|V|^8\,.
$$
For $\widehat M^V$ we repeat the calculation with the reversed rates $p_k^*$. For $V\in L^8$, we truncate each component and apply Fatou's lemma. Almost surely the walk visits only finitely many sites on $[0,S]$, so the truncated sums and compensators converge uniformly.

Writing $v_i=S^{-1}h+\tfrac12\nabla^*\nabla h$ and applying Jensen's inequality to the first term and~\eqref{fb} with $V=\nabla h$ to the second, we obtain
$$
\mathbf E\sup_{t\le S}\left|\int_0^t v_i(\eta_s)\,\mathrm ds\right|^8
\le C\E|h|^8+CS^4\E|\nabla h|^8\,.
$$
Substituting the bounds on the eighth moments of $h$ and $\nabla h$, we obtain~\eqref{v8}.

\subsubsection{A criterion for quenched convergence}
To treat the three cases of Theorem~\ref{main} together, we set
$$
(\gamma,\sigma^2)=
\begin{cases}
(1,1/\pi)&\text{when }d_{\rm fix}=1\,,\\
\left(2/3,(3/(2\pi))^{2/3}\right)&\text{when }d_{\rm fix}=2\,,\\
\left(1/2,\sqrt{2/\pi}\right)&\text{when }d_{\rm fix}=3\,.
\end{cases}
$$
For $T>1$, we write
\begin{align}
\label{eq:walk.normalization}
a_T&=\sqrt{T(\log T)^\gamma}\,,\quad
\Lambda_T=\diag(a_T^{-1}I_{d_{\rm fix}},T^{-1/2}I_{3-d_{\rm fix}})\,,\notag\\
\Sigma&=\diag(\sigma^2 I_{d_{\rm fix}},I_{3-d_{\rm fix}})\,.
\end{align}
Fix $A>0$. For all sufficiently large $T$, we set
\begin{align}
\label{eq:time.cutoff}
R=R(T)=2^{\lfloor\log_2(\sqrt T(\log T)^{-A})\rfloor}\,,\quad
T_n=2^n\,,\quad R_n=R(T_n)\,.
\end{align}
When $d_{\rm fix}\in\{2,3\}$, we take mutually independent uniform shifts, one for each dyadic length, independent of $(\omega,X)$. We include the shifts in the initial $\sigma$-algebra. Under $P_\omega$ we condition only on the orientations and average over the shifts. In expressions involving $R$, we include the shift at length $R$ in $\eta_t$. When $d_{\rm fix}=1$, there is no shift.

For each $R$, let $u_R$ be square-integrable with $u_{R,j}=0$ for $j>d_{\rm fix}$. By~\eqref{linesv} and~\eqref{envgen}, we have $\varphi=\phi$ and $G=G_1$ in~\eqref{mart}. We write
$$
\widetilde M_T(t)=\Lambda_T M_{R(T)}(Tt)\,,\quad
\langle\widetilde M_T\rangle_t
=\big(\langle\widetilde M_{T,i},\widetilde M_{T,j}\rangle_t\big)_{1\le i,j\le3}\,.
$$
For the quenched convergence, we will verify the following estimates for all positive integers $m,L$ and every $\eps>0$. The sums start at a sufficiently large $n$.
\begin{align}
\label{errsum}
&\sum_n\mathbf P\left(\sup_{t\le m}\left|\int_0^{T_nt}(\phi+Gu_{R_n})(\eta_s)\,\mathrm ds\right|>\eps a_{T_n}\right)<\infty\,,\\
\label{spmax}
&\sum_n\mathbf P\left(\max_{|x|\le La_{T_n}+1}|u_{R_n}(\tau_x\eta_0)|>\eps a_{T_n}\right)<\infty\,,\\
\label{brsum}
&\sum_n\mathbf P\left(\sup_{t\le m}\|\langle\widetilde M_{T_n}\rangle_t-t\Sigma\|_{\rm op}>\eps\right)<\infty\,,\\
\label{jumps}
&\sum_n\mathbf E\sum_{0<s\le m}|\Delta\widetilde M_{T_n}(s)|^4<\infty\,.
\end{align}
For the annealed mean square displacement, we will also verify that, as $T\to\infty$,
\begin{align}
\label{eq:annealed.approx}
\frac{\mathbf E|X(T)-M_R(T)|^2}{a_T^2}\longrightarrow0\,,\quad
\mathbf E\langle\widetilde M_{T,i}\rangle_1\longrightarrow\sigma^2
\quad\text{for }1\le i\le d_{\rm fix}\,.
\end{align}

\begin{lemma}[Martingale approximation]\label{lem:walk.approx}
Assume~\eqref{errsum}--\eqref{jumps} and let $(B(t))_{t\ge0}$ be standard Brownian motion in $\R^3$. For $\Pp$-almost every $\omega$, we have under $P_\omega$
$$
\big(\Lambda_T X(Tt)\big)_{t\ge0}\stackrel{d}{\longrightarrow}
\big(\Sigma^{1/2}B(t)\big)_{t\ge0}
\quad\text{as }T\to\infty
$$
in $D([0,\infty),\R^3)$ with the Skorokhod $J_1$ topology. The same convergence holds under $\mathbf P$. If~\eqref{eq:annealed.approx} also holds, then the annealed mean square displacement satisfies
$$
\mathbf E|X(T)|^2\sim d_{\rm fix}\sigma^2 T(\log T)^\gamma
\quad\text{as }T\to\infty\,.
$$
\end{lemma}

\begin{proof}
\emph{Step 1. The quenched martingale limit.}
For fixed $m,L$ and $\eps$, let $E_n$ be any of the events in~\eqref{errsum}--\eqref{brsum}. By conditioning on $\omega$, we obtain
$$
\E\sum_n P_\omega(E_n)=\sum_n\mathbf P(E_n)<\infty\,,\quad
\E\sum_n E_\omega\sum_{0<s\le m}|\Delta\widetilde M_{T_n}(s)|^4<\infty\,.
$$
Taking the intersection over all positive integers $m,L$ and positive rational $\eps$, we obtain a set of environments of full $\Pp$-measure on which $P_\omega(E_n)\to0$ for each of the three events and
$$
E_\omega\sup_{0<s\le m}|\Delta\widetilde M_{T_n}(s)|^2
\le\left(E_\omega\sum_{0<s\le m}|\Delta\widetilde M_{T_n}(s)|^4\right)^{1/2}
\longrightarrow0\,.
$$
Since the dyadic lengths form a countable set, we may also assume that~\eqref{mart} and~\eqref{martbr} hold under $P_\omega$ for all $R$ under consideration. Fix such an environment. By~\eqref{martbr} and polarization, the predictable quadratic covariations are continuous. By~\eqref{brsum} and the preceding argument, they converge in $P_\omega$-probability, uniformly on compact time intervals, to the entries of $t\Sigma$. Applying Whitt's martingale functional central limit theorem~\cite[Theorem~2.1(ii)]{Whitt} to the square-integrable martingales $\widetilde M_{T_n}$ starting at zero, we obtain
$$
\big(\widetilde M_{T_n}(t)\big)_{t\ge0}\stackrel{d}{\longrightarrow}\big(\Sigma^{1/2}B(t)\big)_{t\ge0}\quad\text{under }P_\omega\,.
$$

\emph{Step 2. The corrector along the walk.}
We take $T=T_n$, $R=R_n$ and $\rho_{n,L}=\inf\{s\ge0:|X(s)|\ge La_T\}$. Since the jumps have length one, $|X(s)|\le La_T+1$ up to and including $\rho_{n,L}$. Outside the two events in~\eqref{errsum} and~\eqref{spmax}, by~\eqref{mart} we have
$$
\sup_{s\le Tm\wedge\rho_{n,L}}|X(s)-M_R(s)|\le3\eps a_T\,.
$$
If also $\rho_{n,L}\le Tm$, then $|M_R(\rho_{n,L})|\ge(L-3\eps)a_T$. Using $|M_R(Tt)|/a_T\le|\widetilde M_T(t)|$ for large $T$, we obtain for $L>3\eps$
\begin{align}
\label{exitbound}
\limsup_n P_\omega(\rho_{n,L}\le T_nm)
&\le\limsup_n P_\omega\left(\sup_{t\le m}|\widetilde M_{T_n}(t)|\ge L-3\eps\right)\notag\\
&\le\frac{4m\tr(\Sigma)}{(L-3\eps)^2}\,.
\end{align}
For the last inequality we applied the portmanteau theorem and Doob's inequality to the Brownian limit in Step~1. Indeed, the supremum on $[0,m]$ is continuous at continuous paths in the $J_1$ topology. Since the corrector and the drift vanish in the free directions, for fixed $L$ we have
$$
P_\omega\left(\sup_{t\le m}|\Lambda_T X(Tt)-\widetilde M_T(t)|>3\eps\right)
\le P_\omega(\rho_{n,L}\le Tm)+o(1)\,.
$$
Letting first $n\to\infty$ and then $L\to\infty$ in~\eqref{exitbound}, we obtain convergence of this supremum to zero in $P_\omega$-probability. Thus the rescaled walk has the same quenched limit as $\widetilde M_{T_n}$ along $T_n$.

\emph{Step 3. Passage from dyadic to arbitrary times.}
For $T_n\le T<T_{n+1}$, we set $r_T=T/T_n$. Along any sequence with $T\to\infty$ and $r_T\to r\in[1,2]$, by slow variation of $(\log T)^{\gamma/2}$ (see~\cite[Section~1.2]{BGT1987}) we have
$$
\frac{a_{T_n}}{a_T}=r_T^{-1/2}\left(\frac{\log T_n}{\log T}\right)^{\gamma/2}\longrightarrow r^{-1/2}\,,\quad
\Lambda_T\Lambda_{T_n}^{-1}\longrightarrow r^{-1/2}I_3\,.
$$
By~\eqref{eq:walk.normalization}, we have
$$
\Lambda_T X(Tt)=\Lambda_T\Lambda_{T_n}^{-1}\big(\Lambda_{T_n}X(T_nr_Tt)\big)\,.
$$
Convergence in the $J_1$ topology to a continuous path is uniform on compact intervals. Applying the continuous mapping theorem and Brownian scaling, we obtain along this sequence
$$
\big(\Lambda_T X(Tt)\big)_{t\ge0}
\stackrel{d}{\longrightarrow}
\big(r^{-1/2}\Sigma^{1/2}B(rt)\big)_{t\ge0}
\stackrel{d}{=}\big(\Sigma^{1/2}B(t)\big)_{t\ge0}\,.
$$
By compactness of $[1,2]$, we obtain the quenched convergence as $T\to\infty$. Applying dominated convergence to the quenched expectations of bounded continuous functions of the rescaled path, we obtain the annealed convergence.

\emph{Step 4. Annealed mean square displacement.}
Suppose that~\eqref{eq:annealed.approx} holds. For $j>d_{\rm fix}$, we have $M_{R,j}=X_j$ and $\langle X_j\rangle_T=T$ by Section~\ref{sec:lines}. By the martingale isometry, we obtain
$$
\frac{\mathbf E|M_R(T)|^2}{a_T^2}
=\sum_{i=1}^{d_{\rm fix}}\mathbf E\langle\widetilde M_{T,i}\rangle_1
+\frac{(3-d_{\rm fix})T}{a_T^2}
\longrightarrow d_{\rm fix}\sigma^2\,.
$$
By the triangle inequality in $L^2(\mathbf P)$ and the first limit in~\eqref{eq:annealed.approx}, we have
$$
\frac{\big|(\mathbf E|X(T)|^2)^{1/2}-(\mathbf E|M_R(T)|^2)^{1/2}\big|}{a_T}
\le\frac{(\mathbf E|X(T)-M_R(T)|^2)^{1/2}}{a_T}\longrightarrow0\,.
$$
Recalling that $a_T^2=T(\log T)^\gamma$, we obtain the asserted asymptotic formula.
\end{proof}

\subsubsection{Covariations with the free components and martingale jumps}
For $j,\ell>d_{\rm fix}$, we have $M_{R,j}=X_j$ and $\langle X_j,X_\ell\rangle_t=t\one_{\{j=\ell\}}$. When $i\le d_{\rm fix}<j$, only jumps by $\pm e_j$ contribute to $\langle M_{R,i},X_j\rangle_t$. By polarization in~\eqref{martbr}, we obtain
\begin{align}
\label{cross}
\langle M_{R,i},X_j\rangle_t
&=\tfrac12\int_0^t(\tau_{e_j}u_{R,i}-\tau_{-e_j}u_{R,i})(\eta_s)\,\mathrm ds
=\int_0^t\nabla^*V(\eta_s)\,\mathrm ds\,,\notag\\
V&=-\tfrac12(u_{R,i}+\tau_{e_j}u_{R,i})e_j\,.
\end{align}
Applying~\eqref{curmax} with $S=Tm$ and using $\E|V|^2\le\E u_{R,i}^2$, we obtain
\begin{align}
\label{eq:free.bound}
\mathbf E\sup_{t\le m}|\langle\widetilde M_{T,i},\widetilde M_{T,j}\rangle_t|^2
\le \frac{C_m}{a_T^2}\E u_{R,i}^2\,.
\end{align}
For jumps by $e_j$ and $-e_j$, the increments of $M_{R,i}$ are $\one_{\{i=j\}}+\nabla_j u_{R,i}$ and its negative translated by $-e_j$, respectively, evaluated just before the jump. Compensating the fourth powers and using stationarity, translation invariance and $p_{e_j}+p_{-e_j}\circ\tau_{e_j}=1$, we obtain
$$
\mathbf E\sum_{0<s\le Tm}|\Delta M_{R,i}(s)|^4
=Tm\sum_{j=1}^3\E|\one_{\{i=j\}}+\nabla_j u_{R,i}|^4\,.
$$
Using $u_{R,i}=0$ for $i>d_{\rm fix}$ and $|x|^4\le3\sum_i x_i^4$ for $x\in\R^3$, we obtain
\begin{align}
\label{eq:jumps.fourth}
\mathbf E\sum_{0<s\le m}|\Delta\widetilde M_T(s)|^4
\le C_m\left(\frac{T}{a_T^4}\sum_{i\le d_{\rm fix}}\sum_{j=1}^3
\E|\one_{\{i=j\}}+\nabla_j u_{R,i}|^4+\frac1T\right)\,.
\end{align}

\subsection{Quenched invariance principle with two or three oriented directions}\label{sec:two.three}

We take $d_{\rm fix}\in\{2,3\}$ and the corrector $u_R$ of Section~\ref{sec:original.generator}. To compute the predictable quadratic covariations in the oriented directions by polarization, we consider
$$
p\in\{e_i:1\le i\le d_{\rm fix}\}\cup\{e_i+e_j:1\le i<j\le d_{\rm fix}\}\,.
$$
We take $N=24$ in~\eqref{eq:local.approx} and choose $b>0$ sufficiently large for Propositions~\ref{local} and~\ref{orig}. We then fix $A>b+24$ in~\eqref{eq:time.cutoff}. With $a$ as in~\eqref{asym}, we take
$$
\bar s=\bar s_{R,*}(D_R)\,,\quad D=R\bar s^b\,,\quad
0<\beta<\min\{1/4,a/(2\gamma)\}\,.
$$
Since $\log R=\tfrac12\log T-A\log\log T+O(1)$, by~\eqref{asym} and~\eqref{eq:walk.normalization} we have
\begin{align}
\label{covlim}
\lim_{T\to\infty}\frac{\bar s}{(\log T)^\gamma}
&=\begin{cases}
\displaystyle\left(\frac{3}{2\pi}\right)^{2/3}&\text{when }d_{\rm fix}=2\,,\\[4pt]
\displaystyle\sqrt{\frac{2}{\pi}}&\text{when }d_{\rm fix}=3
\end{cases}
=\sigma^2\,.
\end{align}
In particular, for large $T$ we have
\begin{align}
\label{scales}
a_T^2\asymp T\bar s\,,\quad \delta_R\le C\bar s^{-\beta}\,,\quad
\frac{R^2}{T}\le C\bar s^{-3A}\,,\quad
\log(1+T/R^2)\le C\log\bar s\,.
\end{align}
Indeed, $\delta_R\le C\bar s^{-a/\gamma}$ and $R^2/T\asymp\bar s^{-2A/\gamma}$, with $a/\gamma>\beta$ and $2/\gamma\ge3$. When $T=T_n$, we have $\bar s\asymp n^\gamma$.

\begin{lemma}[Time integrals of the local densities]\label{occupation}
Let $1\le i\le d_{\rm fix}$ and $f_R\in\{g_R,d_R^p,a_{R,i}\}$. For each fixed $m\ge1$ and all sufficiently large $T$, we have
\begin{align}
\label{summav}
\mathbf P\left(\sup_{t\le m}\left|\int_0^{Tt}(f_R-\E f_R)(\eta_s)\,\mathrm ds\right|
>T\bar s^{-\beta}\right)\le C_m\bar s^{-12}\,.
\end{align}
\end{lemma}

\begin{proof}
For $f_R=g_R$ or $f_R=d_R^p$, we take $b_R,V_R$ as in~\eqref{localid}. For $f_R=a_{R,i}$, we take $b_R=a_{R,i}$ and $V_R=0$. In all three cases~\eqref{eq:local.approx} holds. Since $\E\nabla^*V_R=0$ and $\E b_R^{[D]}=\E b_R$, we have
$$
f_R-\E f_R=(b_R^{[D]}-\E b_R^{[D]})+\nabla^*V_R+(b_R-b_R^{[D]})\,.
$$
For the first two terms we apply~\eqref{finav} and~\eqref{curmax}, respectively, with $S=Tm$. For the last term, by stationarity we have
$$
\mathbf E\sup_{t\le m}\left|\int_0^{Tt}(b_R-b_R^{[D]})(\eta_s)\,\mathrm ds\right|
\le Tm\|b_R-b_R^{[D]}\|_1\,.
$$
Applying Markov's inequality to the three suprema with threshold $T\bar s^{-\beta}/3$ and using~\eqref{localid} and~\eqref{eq:local.approx}, we bound the probability in~\eqref{summav} by
$$
C_m\left[\frac{D^2}{T}\bar s^{6+2\beta}\big(1+\log(1+T/D^2)\big)
+\frac{R^2}{T}\bar s^{10+2\beta}+\bar s^{\beta-24}\right]\,.
$$
By~\eqref{scales}, we have $D^2/T\le C\bar s^{2b-3A}$ and $\log(1+T/D^2)\le C\log\bar s$. Since $A>b+24$ and $\beta<1/4$, we obtain~\eqref{summav}.
\end{proof}

\begin{proof}[Proof of Theorem~\ref{main} when $d_{\rm fix}\in\{2,3\}$]
\emph{Step 1. The drift of the corrected walk.}
Fix a positive integer $m$. Let $\mathcal G_T$ be the event that the supremum in~\eqref{summav} is at most $T\bar s^{-\beta}$ for all the choices of $f_R$, $i$ and $p$ above. By Lemma~\ref{occupation}, $\mathbf P(\mathcal G_T^c)\le C_m\bar s^{-12}$. By~\eqref{canon} and~\eqref{delta}, the matrix $\shom^{-1/2}\bar{\bmat}_R\shom^{-1/2}-I$ is positive semidefinite with trace $\delta_R$. Using~\eqref{localid} and $\shom p=\bar s p$, we obtain
$$
0\le\shom^{-1/2}\bar{\bmat}_R\shom^{-1/2}-I\le\delta_R I\,,\quad
0\le\tfrac12\E d_R^p-\bar s|p|^2\le\tfrac12\bar s\delta_R|p|^2\,.
$$
Combining these bounds with~\eqref{localid},~\eqref{cmom} and~\eqref{scales}, we obtain on $\mathcal G_T$
\begin{align}
\label{occup}
\int_0^{Tm}g_R(\eta_s)\,\mathrm ds&\le C_mT\bar s^{-\beta}\,,\quad
\int_0^{Tm}a_{R,i}(\eta_s)\,\mathrm ds\le C_mT\bar s^{1-\beta}\,,\notag\\
\int_0^{Tm}d_R^p(\eta_s)\,\mathrm ds&\le C_mT\bar s\,.
\end{align}

Fix $1\le i\le d_{\rm fix}$ and write $V=-r_i/2+c_i$, so that $\phi_i+Gu_{R,i}=v_i+\nabla^*V$ by~\eqref{equation}. Since $a(c_i)=a_{R,i}$ and $a(r_i)\le4\bar s g_R$ by~\eqref{rpoint}, we obtain from~\eqref{occup}
$$
\int_0^{Tm}a(V)(\eta_s)\,\mathrm ds\le C_mT\bar s^{1-\beta}\quad\text{on }\mathcal G_T\,.
$$
To apply~\eqref{curtail}, we truncate each component of $V$ at $K=a_T\bar s^{-\beta}$ by setting $V_j^{(K)}=V_j\one_{\{|V_j|\le K\}}$. Since $a(V^{(K)})\le a(V)$, by~\eqref{curtail} and~\eqref{scales} we obtain
\begin{align*}
&\mathbf P\left(\sup_{t\le m}\left|\int_0^{Tt}\nabla^*V^{(K)}(\eta_s)\,\mathrm ds\right|>\eps a_T\right)\\
&\quad\le C_m\bar s^{-12}
+4\exp\left(-\frac{\eps^2a_T^2}{C_m(T\bar s^{1-\beta}+\eps Ka_T)}\right)
\le C_m\bar s^{-12}+4e^{-c_{m,\eps}\bar s^\beta}\,.
\end{align*}
Using the fourth moment estimate following~\eqref{rpoint}, $|c_i|^4\le a_{R,i}^2$ and~\eqref{cmom}, we obtain
$$
\E|V|^4\le CR^2\bar s^6\,,\quad \E|V-V^{(K)}|^2\le K^{-2}\E|V|^4\le CR^2\bar s^6/K^2\,.
$$
Applying~\eqref{curmax} to $V-V^{(K)}$ and~\eqref{v8} to $v_i$, followed by Markov's inequality, we obtain
\begin{align*}
\mathbf P\left(\sup_{t\le m}\left|\int_0^{Tt}\nabla^*(V-V^{(K)})(\eta_s)\,\mathrm ds\right|>\eps a_T\right)
&\le C_{m,\eps}\frac{R^2}{T}\bar s^{4+2\beta}\,,\\
\mathbf P\left(\sup_{t\le m}\left|\int_0^{Tt}v_i(\eta_s)\,\mathrm ds\right|>\eps a_T\right)
&\le C_{m,\eps}\frac{(1+\log\bar s)^4}{\bar s^4}\,.
\end{align*}
By~\eqref{scales}, $(R^2/T)\bar s^{4+2\beta}\le C\bar s^{-12}$. When $T=T_n$, we have $\bar s\asymp n^\gamma$ with $\gamma\ge1/2$. Hence
$$
\sum_n\left(\bar s^{-12}+e^{-c\bar s^\beta}+\frac{(1+\log\bar s)^4}{\bar s^4}\right)
\le C\sum_n\left(n^{-6}+e^{-c'n^{\beta/2}}+\frac{(1+\log n)^4}{n^2}\right)<\infty\,.
$$
Summing over the oriented directions and using~\eqref{equation}, we obtain~\eqref{errsum}.

\emph{Step 2. Maximum of the corrector.}
Conditionally on the shift, the ball of radius $La_T+1$ centered at the origin meets at most $C_L(1+a_T/R)^3$ cubes. Applying~\eqref{maxmom} with $k=4$ on each cube and summing the probabilities, we obtain
\begin{align*}
\mathbf P\left(\max_{|x|\le La_T+1}|u_R(\tau_x\eta_0)|>\eps a_T\right)
&\le C_{L,\eps}(1+a_T/R)^3\frac{R^4\bar s^8}{a_T^4}\\
&\le C_{L,\eps}\frac R{\sqrt T}\bar s^{15/2}\,.
\end{align*}
By~\eqref{scales}, the last expression is at most $C_{L,\eps}\bar s^{(15-3A)/2}$. Since $A>24$ and $\bar s\asymp n^\gamma$ when $T=T_n$, we obtain~\eqref{spmax}.

\emph{Step 3. Predictable quadratic covariations and jumps.}
For each $p$ specified at the beginning of this subsection, by~\eqref{martbr} and~\eqref{qdef} we have
$$
\langle p\cdot\widetilde M_T\rangle_t=a_T^{-2}\int_0^{Tt}q_R^p(\eta_s)\,\mathrm ds\,.
$$
We estimate the three terms in~\eqref{bracket} separately. On $\mathcal G_T$, by the definition of this event and the bound on $\E d_R^p$ in Step~1, we have
\begin{align*}
\sup_{t\le m}\left|\frac1{2a_T^2}\int_0^{Tt}d_R^p(\eta_s)\,\mathrm ds
-\frac{T\bar s}{a_T^2}t|p|^2\right|
&\le C_m(\bar s^{-1-\beta}+\delta_R)\,.
\end{align*}
On the same event, applying the Cauchy--Schwarz inequality and~\eqref{occup}, we obtain
$$
\int_0^{Tm}|\eps_R|(\eta_s)\,\mathrm ds
\le C\left(\bar s\int_0^{Tm}g_R(\eta_s)\,\mathrm ds
\int_0^{Tm}d_R^p(\eta_s)\,\mathrm ds\right)^{1/2}
\le C_m T\bar s^{1-\beta/2}\,.
$$
For the divergence term, we take $V=-\tfrac12(\phi_jF_j^2)_{j=1}^3$. By~\eqref{bracket}, $\E|V|^2\le CR^2\bar s^6$. Applying~\eqref{curmax}, we obtain
$$
\mathbf E\sup_{t\le m}\left|a_T^{-2}\int_0^{Tt}\nabla^*V(\eta_s)\,\mathrm ds\right|^2
\le C_m\frac{R^2}{T}\bar s^4\,.
$$
After division by $a_T^2$, the contribution of $\eps_R$ on $\mathcal G_T$ is at most $C_m\bar s^{-\beta/2}$. Since $T\bar s/a_T^2\to\sigma^2$ by~\eqref{covlim}, combining the three bounds and applying Chebyshev's inequality, we obtain for all sufficiently large $T$
\begin{align*}
\mathbf P\left(\sup_{t\le m}\left|\langle p\cdot\widetilde M_T\rangle_t-t\sigma^2|p|^2\right|>\eps\right)
\le C_{m,\eps}\left(\bar s^{-12}+\frac{R^2}{T}\bar s^4\right)\,.
\end{align*}
By~\eqref{scales}, the right-hand side is summable along $T_n$. For $1\le i<j\le d_{\rm fix}$, taking $p=e_i,e_j,e_i+e_j$ and using
$$
2\langle\widetilde M_{T,i},\widetilde M_{T,j}\rangle
=\langle\widetilde M_{T,i}+\widetilde M_{T,j}\rangle
-\langle\widetilde M_{T,i}\rangle-\langle\widetilde M_{T,j}\rangle\,,
$$
we obtain summability in~\eqref{brsum} for every pair of oriented directions. When $d_{\rm fix}=2$, we also have $\langle\widetilde M_{T,3}\rangle_t=t$ and, by~\eqref{eq:free.bound} and~\eqref{cmom},
$$
\mathbf E\sup_{t\le m}|\langle\widetilde M_{T,i},\widetilde M_{T,3}\rangle_t|^2
\le C_m\frac{R^2}{T}\big(\bar s^{-1}+\delta_R\big)
\quad\text{for }i=1,2\,.
$$
By~\eqref{scales}, this bound is also summable along $T_n$. Applying Chebyshev's inequality to the mixed covariations and summing over the entries, we obtain~\eqref{brsum}. Finally, by~\eqref{eq:jumps.fourth} and~\eqref{bracket} with $p=e_i$, we have
$$
\mathbf E\sum_{0<s\le m}|\Delta\widetilde M_T(s)|^4
\le C_m\left(\frac{R^2}{T}\bar s^4+\frac1T\right)\,.
$$
Summing along $T_n$, we obtain~\eqref{jumps}.

\emph{Step 4. Annealed mean square displacement.}
For arbitrary $T$ and $1\le i\le d_{\rm fix}$, we take $V=-r_i/2+c_i$. By~\eqref{rpoint},~\eqref{localid} and~\eqref{cmom}, we have
$$
\E|V|^2\le C(\bar s\E g_R+\E a_{R,i})\le C(1+\bar s\delta_R)\,.
$$
Using~\eqref{mart},~\eqref{equation},~\eqref{curmax} and stationarity, we obtain
\begin{align*}
\frac{\mathbf E|X_i(T)-M_{R,i}(T)|^2}{a_T^2}
&\le\frac C{a_T^2}\left(\E u_{R,i}^2+T\E|V|^2+
\mathbf E\left|\int_0^T v_i(\eta_s)\,\mathrm ds\right|^2\right)\\
&\le C\left[\frac{R^2}{T}(\bar s^{-1}+\delta_R)
+\delta_R+\frac{1+\log(1+T/R^2)}{\bar s}\right]\longrightarrow0\,.
\end{align*}
For the second inequality we used~\eqref{cmom} and the bound on the eighth moment in~\eqref{v8}. Summing over $i$ and recalling that $M_{R,j}=X_j$ in every free direction, we obtain the first limit in~\eqref{eq:annealed.approx}.

Taking $p=e_i$ in~\eqref{bracket}, using $\E\nabla^*V=0$ for integrable stationary currents and applying the Cauchy--Schwarz inequality and~\eqref{localid}, we obtain
$$
\left|\E q_R^{e_i}-\tfrac12\E d_R^{e_i}\right|
\le C\big(\bar s\E g_R\,\E d_R^{e_i}\big)^{1/2}
\le C\bar s\sqrt{\delta_R}\,.
$$
By stationarity, the bound on $\E d_R^{e_i}$ in Step~1 and~\eqref{covlim}, we have
$$
\mathbf E\langle\widetilde M_{T,i}\rangle_1
=\frac{T\E q_R^{e_i}}{a_T^2}
=\frac{T\bar s}{a_T^2}\big(1+O(\sqrt{\delta_R})\big)
\longrightarrow\sigma^2\,.
$$
Applying Lemma~\ref{lem:walk.approx}, we obtain the assertions of Theorem~\ref{main} when $d_{\rm fix}\in\{2,3\}$.
\end{proof}

\subsection{Quenched invariance principle with one oriented direction}\label{sec:one.direction}

\begin{proof}[Proof of Theorem~\ref{main} when $d_{\rm fix}=1$]
\emph{Step 1. Construction of the corrector.}
We take $A=1$ in~\eqref{eq:time.cutoff}. Thus $a_T^2=T\log T$, $R^2/T\asymp(\log T)^{-2}$ and $\log R/\log T\to1/2$. Since $\tau_{e_1}\omega=\omega$ and $\phi_2=\phi_3=0$, by~\eqref{envgen} we have $G=-H$. To cancel the part $(I-P_R)\phi_1$ of the drift, we take $u_R=(u_{R,1},0,0)$ and define $u_{R,1}$ by its Fourier transform on the transverse torus,
$$
\widehat u_{R,1}(\xi)=
\begin{cases}
1/\lambda_1(\xi)&\text{when }|\xi|>R^{-1}\,,\\
0&\text{when }|\xi|\le R^{-1}\,,
\end{cases}
\quad\lambda_1(\xi)=2-\cos\xi_2-\cos\xi_3\,.
$$
Thus $u_{R,1}\in L^2(\Pp)$ and $\phi_1+Gu_{R,1}=P_R\phi_1=v_1$. By Parseval's identity, we have
\begin{align}
\label{onevar}
\E u_{R,1}^2&=\int_{|\xi|>R^{-1}}\frac1{\lambda_1(\xi)^2}\frac{\mathrm d\xi}{(2\pi)^2}
\le CR^2\,,\notag\\
\E|\nabla u_{R,1}|^2&=\int_{|\xi|>R^{-1}}\frac{2}{\lambda_1(\xi)}\frac{\mathrm d\xi}{(2\pi)^2}
=\frac2\pi\log R+O(1)\,.
\end{align}
Indeed, $2/\lambda_1(\xi)=4/|\xi|^2+O(1)$ near the origin. Integrating the leading term over $R^{-1}<|\xi|\le1$ with respect to $\mathrm d\xi/(2\pi)^2$, we obtain $(2/\pi)\log R$. Applying~\eqref{signmom} to each difference, we obtain $\E|\nabla u_{R,1}|^4\le C(1+\log R)^2$.

\emph{Step 2. Quadratic variation in the oriented direction.}
Since $\nabla_1u_{R,1}=0$ and the total jump rate along $e_1$ is one, by~\eqref{martbr} we have $\langle M_{R,1}\rangle_t=\int_0^t q_R(\eta_s)\,\mathrm ds$, where
\begin{align}
\label{eq:one.bracket}
q_R&=1+\tfrac12\sum_{j=2}^3\big[(\nabla_j u_{R,1})^2+(\nabla_j u_{R,1})^2\circ\tau_{-e_j}\big]\,,\notag\\
\E q_R&=1+\E|\nabla u_{R,1}|^2=\tfrac2\pi\log R+O(1)\,.
\end{align}

We estimate the time integral of $q_R-\E q_R$ by computing the spatial covariances of the squared differences in~\eqref{eq:one.bracket}. Fix $j\in\{2,3\}$ and write $Z=\nabla_j u_{R,1}=\sum_{z\in\mathcal U_1}a_z\omega(z,1)$. For $f=Z^2-\E Z^2$ and $y\in\mathcal U_1$, we have
$$
\langle f,\tau_y f\rangle
=2\left(\sum_z a_za_{z-y}\right)^2-2\sum_z a_z^2a_{z-y}^2\,.
$$
Indeed, since $\omega(z,1)^2=1$, only products of distinct random variables occur in $f$. By independence and centering, a term in $\E[f\,\tau_y f]$ vanishes unless the two pairs of indices agree up to order. We first expand finite sums and then pass to the limit in $L^4$ for $Z$ by~\eqref{signmom}. For $\xi\ne0$, by Step~1 we have
$$
|\widehat Z(\xi)|=\one_{\{|\xi|>R^{-1}\}}
\frac{|e^{\mathrm i\xi_j}-1|}{\lambda_1(\xi)}
\le C\one_{\{|\xi|>R^{-1}\}}|\xi|^{-1}\,.
$$
The sum $\sum_z a_za_{z-y}$ is the Fourier coefficient of $|\widehat Z|^2$ at $y$. Applying Parseval's identity and~\eqref{onevar}, we obtain
\begin{align*}
\sum_{y\in\mathcal U_1}|\langle f,\tau_y f\rangle|
&\le2\int_{\mathbb T^2}|\widehat Z(\xi)|^4\frac{\mathrm d\xi}{(2\pi)^2}
+2\left(\sum_z a_z^2\right)^2
\le CR^2\,.
\end{align*}
Since $\tau_{e_1}f=f$, using~\eqref{eq:symmetric.translations} and the preceding estimate, we obtain
$$
0\le\langle f,e^{-tH}f\rangle
=\sum_{y\in\mathcal U_1}p_t(y_2)p_t(y_3)\langle f,\tau_y f\rangle
\le CR^2/(1+t)\,.
$$
By translation invariance, the same bound holds for $\tau_{-e_j}f$. Integrating against $e^{-t/(Tm)}\,\mathrm dt$ and applying~\eqref{maxadd} to the four centered terms in~\eqref{eq:one.bracket}, we obtain
$$
\mathbf E\sup_{t\le m}\left|\int_0^{Tt}(q_R-\E q_R)(\eta_s)\,\mathrm ds\right|^2
\le C_mTR^2\log(1+T)\,.
$$
After division by $a_T^4$, the right-hand side is at most $C_m R^2/(T\log T)\le C_m(\log T)^{-3}$. By~\eqref{eq:one.bracket}, we have
$$
\frac{T\E q_R}{a_T^2}=\frac{(2/\pi)\log R+O(1)}{\log T}\longrightarrow\frac1\pi\,.
$$
For $j=2,3$, by~\eqref{eq:free.bound} and~\eqref{onevar} we have
$$
\mathbf E\sup_{t\le m}|\langle\widetilde M_{T,1},\widetilde M_{T,j}\rangle_t|^2
\le C_m\frac{R^2}{T\log T}\le C_m(\log T)^{-3}\,.
$$
For $j,\ell\in\{2,3\}$, we have $\langle\widetilde M_{T,j},\widetilde M_{T,\ell}\rangle_t=t\one_{\{j=\ell\}}$. Applying Chebyshev's inequality to the centered integral and the mixed covariations and using $\sum_n(\log T_n)^{-3}<\infty$, we obtain~\eqref{brsum}. By~\eqref{eq:jumps.fourth} and the fourth moment bound in Step~1, we have
$$
\mathbf E\sum_{0<s\le m}|\Delta\widetilde M_T(s)|^4
\le C_m\left(\frac{T(1+\log R)^2}{a_T^4}+\frac1T\right)\le C_m/T\,.
$$
Summing over $T=T_n$, we obtain~\eqref{jumps}.

\emph{Step 3. The drift and the maximum of the corrector.}
By Markov's inequality,~\eqref{v8} and $T/R^2\asymp(\log T)^2$, we have
$$
\mathbf P\left(\sup_{t\le m}\left|\int_0^{Tt}v_1(\eta_s)\,\mathrm ds\right|>\eps a_T\right)
\le C_{m,\eps}\frac{(1+\log\log T)^4}{(\log T)^4}\,.
$$
Since $u_{R,1}$ is invariant under $\tau_{e_1}$, there are at most $C_L(1+a_T)^2$ distinct translates in the ball of radius $La_T+1$. Applying the exponential moment bound in~\eqref{signmom} and using~\eqref{onevar}, we obtain by a union bound
\begin{align}
\label{onespmax}
\Pp\left(\max_{|x|\le La_T+1}|u_{R,1}(\tau_x\omega)|>\eps a_T\right)
\le C_L(1+a_T)^2\exp(-c\eps^2a_T^2/R^2)\,.
\end{align}
Since $a_T^2/R^2\asymp(\log T)^3$, the right-hand side of~\eqref{onespmax} is at most $C_L T\log T\exp(-c\eps^2(\log T)^3)$. Both bounds are summable along $T_n$, as required in~\eqref{errsum} and~\eqref{spmax}.

\emph{Step 4. Annealed mean square displacement.}
For arbitrary $T$ we have $M_{R,j}=X_j$ for $j=2,3$. Using~\eqref{mart}, stationarity,~\eqref{onevar} and~\eqref{v8}, we obtain
$$
\frac{\mathbf E|X(T)-M_R(T)|^2}{a_T^2}
\le C\left[\frac{R^2}{T\log T}+\frac{1+\log(1+T/R^2)}{\log T}\right]\longrightarrow0\,.
$$
By stationarity and Step~2, we also have
$$
\mathbf E\langle\widetilde M_{T,1}\rangle_1=\frac{T\E q_R}{a_T^2}\longrightarrow\frac1\pi\,.
$$
Thus~\eqref{eq:annealed.approx} holds with $\sigma^2=1/\pi$. We conclude by Lemma~\ref{lem:walk.approx}.
\end{proof}

\section*{Acknowledgement}
The author was partially supported by the Australian Research Council under grant ARC DP230102209.

\end{document}